\documentclass[12pt]{amsart}%
\usepackage{amsfonts}
\usepackage{amsmath}
\usepackage{amssymb}
\usepackage{graphicx}%
\providecommand{\U}[1]{\protect\rule{.1in}{.1in}}
\newtheorem{theorem}{Theorem}
\theoremstyle{plain}

\newtheorem{corollary}{Corollary}

\newtheorem{definition}{Definition}
\newtheorem{example}{Example}

\newtheorem{lemma}{Lemma}

\newtheorem{proposition}{Proposition}
\newtheorem{remark}{Remark}

\numberwithin{equation}{section}
\numberwithin{equation}{section}
\numberwithin{theorem}{section}
\numberwithin{lemma}{section}
\numberwithin{remark}{section}
\numberwithin{example}{section}
\numberwithin{proposition}{section}
\numberwithin{definition}{section}
\numberwithin{corollary}{section}
\begin{document}
\title[Operator $L^{2}$-systems]{Operator $L^{2}$-systems, nuclear morphisms and positive Pietsch
factorizations }
\author{Anar Dosi}
\address[Dosi=Dosiev]{ College of Mathematical Sciences, Harbin Engineering University,
Nangang District, Harbin, 150001, China}
\email{dosiev@yahoo.com, dosiev@hrbeu.edu.cn}
\date{December 23, 2026}

\begin{abstract}
In the paper we investigate the nuclear (in particular, separable) morphisms
of the operator (or function) Hilbert systems and their positive Pietsch
factorizations. The main result of the paper can be treated as an operator
order version of Pietsch factorization within the category of operator Hilbert
systems, which are the order-quantizations of spin factors. A straight use of
classical $L^{2}$-spaces over the (convex) state space of a spin factor in the
factorization problem results in the atomic measures having support in at most
two symmetric pure states. In particular, we obtain a positive 1-spin or
2-spin factorization of a finite rank morphism of operator Hilbert systems. In
the general case, we use the operator system sum of 2-spin factors taken over
all pure states as an operator $L^{2}$-system that solves the positive Pietsch
factorization problem for any nuclear morphism. Finally, we show that the
nuclear morphisms are min-max matrix positive or the entanglement breaking
maps, which may not be separable.

\end{abstract}
\maketitle

\section{\textbf{Introduction\label{Sec1}}}

A classical theorem of Pietsch \cite[Ch. 2]{AlP} asserts that every
$1$-summable map between Banach spaces is $L^{2}$-factorable, which in turn
implies that the composition of two $1$-summable maps is a nuclear operator. A
bounded linear operator of Banach spaces is said to be $1$-summable if it
transforms a weakly summable family to an absolutely summable one. For
operators between Hilbert spaces, the $1$-summable maps are exactly the
Hilbert--Schmidt operators. The $L^{2}$-factorization of Pietsch is given by
the Kadison representation of a Banach space in the space of all continuous
functions on the unit ball of its dual space equipped with the weak* topology,
and a Radon measure over the ball or its essential part (see below Subsection
\ref{subsecPF}).

A noncommutative treatment of the summable maps between operator spaces (or
noncommutative Banach spaces) began with Effros and Ruan \cite{ERp} (see also
\cite[Ch. 13]{ER}). They are matrix (or completely) $1$-summable maps of
operator spaces, and their factorization through ultraproducts is due to
Pisier \cite{PisU}. Noncommutative Pietsch-Kwapien theory within the category
of operator spaces was developed by Junge \cite{Ju} and Pisier \cite{PisU}.
The Hilbert space factorable maps between operator spaces were investigated in
\cite{PisF} by Pisier.

The present work is devoted to operator system treatment of Pietsch
factorization within the category of operator Hilbert systems. Our task is to
classify the nuclear morphisms of operator Hilbert systems with their positive
Pietsch type factorizations. It turns out every separable morphism of operator
Hilbert systems is a nuclear morphism automatically. Recall that a positive
map $T:V\rightarrow W$ of operator systems is called separable if $T=\sum
_{k}p_{k}\odot q_{k}$ for some positive functionals $q_{k}$ on $V$ and
positive elements $p_{k}$ from $W$, where $\left(  p_{k}\odot q_{k}\right)
x=q_{k}\left(  x\right)  p_{k}$ for all $x\in V$. The operator positivity and
separable morphisms of operator systems play a key role in many directions of
quantum information theory \cite{Hol}. The separable morphisms between the
matrix algebras are characterized as the entanglement breaking maps, which in
turn are precisely the max-matrix positive maps (or min-max matrix) positive
maps of the related operator systems. A separable channel is the max-matrix
positive map between finite-dimensional matrix algebras preserving the related
traces. These developments are mainly due to Paulsen, Todorov and Tomforde
\cite{PaulTT}. A possible classification of min-max-matrix positive maps
between operator systems is of great importance \cite[Problem 6.17]{PaulTT}.

The category of operator systems has an interesting subcategory of operator
Hilbert systems obtained as the order-quantizations of the spin factors.
Recall (see \cite{Top}) that a spin factor is a function system given by the
operator positivity of the JB algebra structure on a Hilbert space. They have
a number of surprising properties, say a decomposability property of a trace
invariant projection map onto a spin factor obtained in \cite{Stor} by
St\o rmer. In the finite dimensional case, the operator Hilbert systems were
introduced by Ng and Paulsen in \cite{NP}, and the general case was treated in
\cite{Dohs} (see also \cite{DSbM}), where these systems are shown to form a
natural subcategory of operator systems. In particular, the operator Hilbert
space $H_{o}$ of Pisier turns out to be an operator Hilbert system whose
matrix order-norm is equivalent to the original operator space norm of $H_{o}%
$, and the operator positivity of $H_{o}$ is self-dual \cite{Dohs}. Moreover,
$2$-spin factor $\ell^{2}\left(  2\right)  $ admits only one quantization in
the category of operator systems. The positive Pietsch type factorization was
obtained in \cite{Dohs} for unital positive maps $C\left(  X\right)
\rightarrow K$ from the commutative $C^{\ast}$-algebra $C\left(  X\right)  $
of all complex continuous functions on a compact topological space $X$ into a
spin factor $K$. We intend to obtain the Pietsch factorization for the
morphisms $H\rightarrow K$ of the spin factors and their min-max quantizations.

Recall that a spin factor is a unital Hilbert $\ast$-space $\left(
H,e\right)  $ with its unit hermitian vector $e$, and the $\sigma\left(
H,\overline{H}\right)  $-closed, unital (Lorentz) cone $\mathfrak{c}=\left\{
\zeta\in H_{h}:\left\Vert \zeta\right\Vert \leq\sqrt{2}\left(  \zeta,e\right)
\right\}  $, where $\sigma\left(  H,\overline{H}\right)  $ is the weak
topology obtained by means of the canonical duality $\left\langle \cdot
,\cdot\right\rangle $ of the pair $\left(  H,\overline{H}\right)  $ with the
conjugate space $\overline{H}$ to $H$. The state space $S\left(
\mathfrak{c}\right)  $ of the cone $\mathfrak{c}$ is obtained as the weak*
compact, convex, Bloch ball $\operatorname{ball}\overline{H_{h}^{e}}%
+\overline{e}$ in $\overline{H}$, where $H_{h}^{e}$ is the orthogonal
complement to $e$ in the hermitian part $H_{h}$ of $H$. Thus, every $s\in
S\left(  \mathfrak{c}\right)  $ is decomposed as $s=\overline{s_{0}}%
+\overline{e}$ with $s_{0}\in\operatorname{ball}H_{h}^{e}$, and it is a pure
state whenever $\left\Vert s_{0}\right\Vert =1$, that is, $s$ belongs to the
Bloch sphere. Moreover, the antipodal point $s_{\ast}=-\overline{s_{0}%
}+\overline{e}$ is again a state in $S\left(  \mathfrak{c}\right)  $. The spin
factor $\left(  H,\mathfrak{c}\right)  $ can be realized as a function system
in $C\left(  S\left(  \mathfrak{c}\right)  \right)  $ through the Kadison
$\ast$-representation $H\rightarrow C\left(  S\left(  \mathfrak{c}\right)
\right)  $, $\zeta\mapsto\zeta\left(  \cdot\right)  $, $\zeta\left(  s\right)
=\left\langle \zeta,s\right\rangle $, which in turn defines Kadison $L^{2}%
$-representation $\kappa:H\rightarrow L^{2}\left(  S\left(  \mathfrak{c}%
\right)  ,\mu\right)  $, $\kappa\left(  \zeta\right)  =\zeta\left(
\cdot\right)  $ for a given Radon measure $\mu$ on $S\left(  \mathfrak{c}%
\right)  $. But, the operator positivity of the new spin factor $L^{2}\left(
S\left(  \mathfrak{c}\right)  ,\mu\right)  $ is not compatible with the one
inherited from $H$. This is the first obstruction to positive Pietsch-type
factorization, one must restrict to a suitable class of measures on $S\left(
\mathfrak{c}\right)  $.

A unital positive map $T:\left(  H,e\right)  \rightarrow\left(  K,v\right)  $
of the spin factors with their unital cones $\mathfrak{c}$ and $\mathfrak{k}$,
respectively is given by a unital $K$-support $h=\left\{  h_{g}:g\in
G\right\}  \subseteq H_{h}$ (see Definition \ref{defHsH}), where $G$ is a
hermitian Hilbert basis for $K$ containing the unit $v$. Thus $h$ is a bounded
family such that $\left\{  h_{g}:g\neq v\right\}  \subseteq H_{h}^{u}$,
$h_{v}\in\mathfrak{c}$ with $\left(  h_{v},e\right)  =1$, and
\[
\sum_{g\neq v}\left(  \zeta,h_{g}\right)  ^{2}\leq\left(  \zeta,h_{v}\right)
^{2}\quad\text{holds for all\quad}\zeta\in\mathfrak{c}.
\]
In this case, $T:H\rightarrow K$ is acting by $T\zeta=\sum_{g}\left(
\zeta,h_{g}\right)  g$ and it is positive in the sense of $T\left(
\mathfrak{c}\right)  \subseteq\mathfrak{k}$. If $\sum_{g}\left\Vert
h_{g}\right\Vert ^{2}<\infty$ holds additionally, then we say that the
$K$-support $h$ is of type $2$.

A similar structure of a unital $K$-support can be seen if we replace the spin
factor $H$ by the commutative function system $C\left(  X\right)  $. Namely, a
unital positive map $T:C\left(  X\right)  \rightarrow K$, that is, $T\left(
1\right)  =v$ and $T\left(  C\left(  X\right)  _{+}\right)  \subseteq
\mathfrak{k}$ is given by a unital $K$-support $h$ on $X$ such that
$T\zeta=\sum_{g}\left(  \zeta,h_{g}\right)  g$ for all $\zeta\in C\left(
X\right)  $. In this case, $h=\left\{  h_{g}:g\in G\right\}  \subseteq
\operatorname{ball}L^{\infty}\left(  X,\mu\right)  $ with $h_{v}=1$ for a
certain probability measure $\mu$ on $X$ such that
\[
h_{g}\perp h_{v},\quad g\neq v\quad\text{and\quad}\sum_{g\neq v}\left(
\zeta,h_{g}\right)  ^{2}\leq\left(  \zeta,h_{v}\right)  ^{2}\quad
\text{in\quad}L^{2}\left(  X,\mu\right)  \text{\quad for all }\zeta\in
C\left(  X\right)  _{+}.
\]
It turns out that there is a bijection between the unital positive maps
$T:C\left(  X\right)  \rightarrow K$ and the unital $K$-supports $h$ on $X$.
In this case, $T$ is $1$-summable and has a positive $L^{2}$-factorization%
\[%
\begin{array}
[c]{c}%
\\
\\
C\left(  X\right)
\end{array}%
\begin{array}
[c]{ccc}
& L^{2}\left(  X,\mu\right)  & \\
\nearrow &  & \searrow^{S}\\
& \overset{T}{\longrightarrow} &
\end{array}%
\begin{array}
[c]{c}%
\\
\\
K
\end{array}
\]
for a unital positive map $S:L^{2}\left(  X,\mu\right)  \rightarrow K$ of the
spin factors, which is the Pietsch factorization mentioned above. Moreover,
the Hilbert-Schmidt positive factor $S$ corresponds to the unital $K$-support
$h$ of type $2$, that is, $\sum_{g}\left\Vert h_{g}\right\Vert _{2}^{2}%
<\infty$ in $L^{2}\left(  X,\mu\right)  $, which in turn results in the
nuclear morphism $T:C\left(  X\right)  \rightarrow K$. Thus all nuclear
morphisms $C\left(  X\right)  \rightarrow K$ are in bijection relation with
type $2$ supports $h$ on $X$, and they all have positive Hilbert-Schmidt
factors \cite{Dohs}. In this case, a morphism $C\left(  X\right)  \rightarrow
K$ is separable iff its support $k$ on $X$ is maximal, in the sense of
$\sum_{g\neq v}k_{g}^{2}\leq1$ in $L^{\infty}\left(  X,\mu\right)  $. Notice
also that all positive maps $C\left(  X\right)  \rightarrow K$ are indeed
min-max matrix positive maps $\left(  C\left(  X\right)  ,\min C\left(
X\right)  _{+}\right)  \rightarrow\left(  K,\max\mathfrak{k}\right)  $ of the
operator Hilbert systems. In particular, we obtain a min-max-matrix positive
(nuclear) map $C\left(  X\right)  \rightarrow K$, which is not separable.

In the present work we investigate the positive $L^{2}$-factorization problem
for a nuclear morphism $T:\left(  H,e\right)  \rightarrow\left(  K,v\right)  $
of (noncommutative) spin factors. In this noncommutative case, $X$ is replaced
by Bloch ball $S\left(  \mathfrak{c}\right)  $ of $H$, and the Kadison $L^{2}%
$-representation $\kappa:H\rightarrow L^{2}\left(  X,\mu\right)  $ is involved
for a probability measure $\mu$ on $X$ to obtain a positive factor
$S:L^{2}\left(  X,\mu\right)  \rightarrow K$ in the Pietsch factorization of
$T$. A reasonable solution to the problem with the use of classical $L^{2}%
$-spaces can be achieved if $\mu$ is a so called \textit{an exact measure on}
$X$ (see Definition \ref{defKad2}). Namely, a probability measure $\mu$ one
$X$ is said to be exact if $\kappa^{\ast}\left(  \mu\right)  =\overline{e}$ (a
unital measure), and $\kappa\left(  \mathfrak{c}\right)  $ is dense in
$\operatorname{im}\left(  P\right)  \cap L^{2}\left(  X,\mu\right)  _{+}$,
where $P$ is the projection onto the closure of $\kappa\left(  H\right)  $ in
$L^{2}\left(  X,\mu\right)  $, and $L^{2}\left(  X,\mu\right)  _{+}$ is the
unital cone of the spin factor $L^{2}\left(  X,\mu\right)  $. In this case,
$\dim\kappa\left(  H\right)  <\infty$ holds automatically, and $T=S\kappa$
with a positive factor $S:L^{2}\left(  X,\mu\right)  \rightarrow K$ (see
Theorem \ref{propMXO1}). If $\mu$ has a finite (linearly independent) support
(see Proposition \ref{propEM3}), then its support can consist of at most two
(pure) states, that is, $\mu$ is either the point mass $\delta_{e}$ or
$\mu_{s}=2^{-1}\delta_{s}+2^{-1}\delta_{s_{\ast}}$ for a pure state
$s\in\partial X$ with its symmetric opposite $s_{\ast}$. These atomic exact
measures solve the factorization problem for the finite-rank, nuclear
morphisms $T=v\odot\overline{e}$ and $T=y\odot\overline{s_{0}}+v\odot
\overline{e}$ for $y\in K_{h}$ with $\left\vert y\right\vert \leq v$. Based on
this result, it is reasonable to define a nuclear morphism $T:H\rightarrow K$
in the general case to be a pointwise sum
\[
T=\sum_{s\in\Omega}y_{s}\odot\overline{s_{0}}+v\odot\overline{e}\text{,\quad
}\left\vert y_{s}\right\vert \leq v_{s}\text{,\quad}\sum_{s}v_{s}=v
\]
for some $\Omega\subseteq\partial X$, $\left\{  y_{s}:s\in\Omega\right\}
\subseteq K_{h}$ (see Definition \ref{defNuc1}). In this case, $T$ is a
unital, positive, nuclear operator with $\left\Vert T\right\Vert _{1}\leq
7\sum_{s}\left\Vert v_{s}\right\Vert <\infty$. Moreover, $T+w\odot\overline
{e}$ is a separable morphism for some $w\in\mathfrak{k}$ (see Proposition
\ref{propNucMor}). In particular, every separable morphism is nuclear. To get
a positive Pietsch type factorization of a nuclear morphism, we introduce an
operator $L^{2}$-system as a noncommutative version of $L^{2}\left(
X,\mu\right)  $ in the category of operator systems, since classical $L^{2}%
$-spaces are inadequate here.

We fix a family $\left\{  \ell^{2}\left(  2\right)  _{s}:s\in\Omega\right\}  $
of some copies of $2$-spin factors, and put $L^{\infty}\left(  \Omega\right)
=%
{\textstyle\bigoplus\limits_{s\in\Omega}^{\infty}}
\ell^{2}\left(  2\right)  _{s}$ to be the operator system sum. The operator
system $L^{\infty}\left(  \Omega\right)  $ as a Banach space has the predual
$L^{1}\left(  \Omega\right)  =%
{\textstyle\bigoplus\limits_{s\in\Omega}^{1}}
\ell^{2}\left(  2\right)  _{s}$ to be the $1$-sum of the copies of $\ell
^{2}\left(  2\right)  $. The $\ast$-inclusion $L^{1}\left(  \Omega\right)
\subseteq L^{\infty}\left(  \Omega\right)  $ allows to equip $L^{1}\left(
\Omega\right)  $ with the quantum cone $M\left(  L^{1}\left(  \Omega\right)
\right)  _{+}=M\left(  L^{1}\left(  \Omega\right)  \right)  _{h}\cap M\left(
L^{\infty}\left(  \Omega\right)  \right)  _{+}$ induced from $L^{\infty
}\left(  \Omega\right)  $. Notice that $L^{1}\left(  \Omega\right)  \subseteq
L^{\infty}\left(  \Omega\right)  $ is a non-unital (unless $\Omega$ is
finite), $\ast$-subspace, and there is a canonical embedding $L^{1}\left(
\Omega\right)  \hookrightarrow L^{\infty}\left(  \Omega\right)  ^{\ast}$ of
$L^{1}\left(  \Omega\right)  $ into its second dual $L^{1}\left(
\Omega\right)  ^{\ast\ast}$. The quantum positivity on $L^{\infty}\left(
\Omega\right)  ^{\ast}$ is given by the quantum polar $M\left(  L^{\infty
}\left(  \Omega\right)  \right)  _{+}^{\boxdot}$ of the unital, quantum cone
$M\left(  L^{\infty}\left(  \Omega\right)  \right)  _{+}$ with respect to the
dual $\ast$-pair $\left(  L^{\infty}\left(  \Omega\right)  ,L^{\infty}\left(
\Omega\right)  ^{\ast}\right)  $. It is proved (see Corollary \ref{corL1L})
that
\[
M\left(  L^{1}\left(  \Omega\right)  \right)  _{+}^{-w^{\ast}}=M\left(
L^{\infty}\left(  \Omega\right)  ^{\ast}\right)  _{+},
\]
where $M\left(  L^{1}\left(  \Omega\right)  \right)  _{+}^{-^{w^{\ast}}}$ is
the quantum weak* closure in $M\left(  L^{\infty}\left(  \Omega\right)
^{\ast}\right)  $. Based on this duality result, we prove the
(co)representation theorems for the $\min\mathfrak{c}$ and $\max\mathfrak{c}$
quantizations of the unital, cone $\mathfrak{c}$ of a spin factor $\left(
H,e\right)  $. Namely, the direct sum $\kappa_{\Omega}=%
{\textstyle\bigoplus\limits_{s\in\Omega}^{\infty}}
\kappa_{s}$ of the Kadison $\ell^{2}\left(  2\right)  $-representations
$\kappa_{s}$ taken over an essential subset $\Omega\subseteq\partial X$ of the
Bloch sphere allows to prove (see Theorems \ref{thHSl2}, \ref{thmaxT}) that
\[
\kappa_{\Omega}:\left(  H,\min\mathfrak{c}\right)  \hookrightarrow L^{\infty
}\left(  \Omega\right)  \text{,\quad}\kappa_{\Omega}^{\left(  \infty\right)
}\left(  \min\mathfrak{c}\right)  =M\left(  \operatorname{im}\kappa_{\Omega
}\right)  \cap M\left(  L^{\infty}\left(  \Omega\right)  \right)  _{+}%
\]
is a matrix isometric and matrix order isomorphism onto its range. Moreover,
\[
\kappa_{\Omega}^{\ast}:L^{1}\left(  \Omega\right)  \twoheadrightarrow\left(
\overline{H},\max\overline{\mathfrak{c}}\right)  ,\quad\left(  \kappa_{\Omega
}^{\ast}\right)  ^{\left(  \infty\right)  }\left(  M\left(  L^{1}\left(
\Omega\right)  \right)  _{+}\right)  ^{-}=\max\overline{\mathfrak{c}}%
\]
is a quotient map, where the closure stands for the quantum weak* closure on
$\overline{H}$.

Finally, our central result (Theorem \ref{thD}) asserts that a unital,
positive map $T:\left(  H,e\right)  \rightarrow\left(  K,v\right)  $ of the
spin factors admits the following positive factorization%
\[%
\begin{array}
[c]{c}%
\\
\\
\left(  H,\min\mathfrak{c}\right)
\end{array}%
\begin{array}
[c]{ccc}
& L^{\infty}\left(  \Omega\right)  & \\
^{\kappa_{\Omega}}\nearrow &  & \searrow^{S}\\
& \overset{T}{\longrightarrow} &
\end{array}%
\begin{array}
[c]{c}%
\\
\\
\left(  K,\max\mathfrak{k}\right)
\end{array}
\]
for a subset $\Omega\subseteq\partial X$ and a matrix positive operator
$S:L^{\infty}\left(  \Omega\right)  \rightarrow\left(  K,\max\mathfrak{k}%
\right)  $ if and only if $T$ is a nuclear morphism. In particular, $T$ is a
min-max matrix positive map, which is not necessarily separable. Moreover, $T$
is separable if and only if so is its positive factor $S$. That is a
noncommutative order factorization of Pietsch for a nuclear morphism of spin factors.

\textbf{Acknowledgment. }The author thanks Chi-Keung Ng and Yu-Shu Jia for
useful discussions of some details of the present paper.

\section{\textbf{Preliminaries}\label{secPr}}

In this section we provide paper with preliminaries. Some additional
supporting material is reflected in the Appendix Section \ref{secApp}.

\subsection{The basic notations}

All considered vector spaces are assumed to be complex. The abelian $C^{\ast}%
$-algebra of all complex continuous functions on a compact, Hausdorff,
topological space $X$ is denoted by $C\left(  X\right)  $ with its uniform
norm $\left\Vert h\right\Vert _{\infty}=\sup\left\vert h\left(  X\right)
\right\vert $, $h\in C\left(  X\right)  $. The normed dual $C\left(  X\right)
^{\ast}$ to $C\left(  X\right)  $ is the Banach space $\mathcal{M}\left(
X\right)  $ of all Radon charges on $X$, which is a vector $\ast$-space with
the involution $\mu\mapsto\mu^{\ast}$, $\left\langle h,\mu^{\ast}\right\rangle
=\left\langle h^{\ast},\mu\right\rangle ^{\ast}$ for all $h\in C\left(
X\right)  $. The real vector space of all hermitian charges is denoted by
$\mathcal{M}\left(  X\right)  _{h}$, which is ordered by the cone
$\mathcal{M}\left(  X\right)  _{+}$ of all positive measures on $X$. The space
of all probability measures on $X$ is denoted by $\mathcal{P}\left(  X\right)
$, which is a $w^{\ast}$-compact, convex, subset of $\mathcal{M}\left(
X\right)  $. Notice that $\mathcal{P}\left(  X\right)  $ is the $w^{\ast}%
$-closure of the convex hull of its extremal boundary $\partial\mathcal{P}%
\left(  X\right)  $ which consists of Dirac measures $\delta_{t}$, $t\in X$
thanks to Krein-Milman theorem.

The conjugate vector space $\overline{V}$ to a vector space $V$ is denoted by
$\overline{V}$, whose vectors are denoted by $\overline{\zeta}$, $\zeta\in V$.
Thus $\lambda\overline{\zeta}=\overline{\lambda^{\ast}\zeta}$ for all
$\zeta,\eta\in V$ and $\lambda\in\mathbb{C}$. If $V=H$ is a Hilbert space then
$\overline{H}$ is a Hilbert space with the scalar product $\left(
\overline{\zeta},\overline{\eta}\right)  =\left(  \zeta,\eta\right)  ^{\ast}$
(the complex conjugate) for all $\zeta,\eta\in H$ and $\lambda\in\mathbb{C}$.
In this case, the canonical map $\psi:\overline{H}\rightarrow H^{\ast}$,
$\psi\left(  \overline{\eta}\right)  =\left(  \cdot,\eta\right)  $ is an
isometric isomorphism, and $\left(  H,\overline{H}\right)  $ is a dual pair
with the duality $\left\langle \zeta,\overline{\eta}\right\rangle =\left(
\zeta,\eta\right)  $, $\zeta,\eta\in H$.

The vector space of all bounded linear operators $U\rightarrow V$ between the
normed spaces $U$ and $V$ is denoted by $\mathcal{B}\left(  U,V\right)  $,
which in turn is a normed space equipped with the operator norm. If $H$ and
$K$ are Hilbert spaces, then $\mathcal{B}^{2}\left(  H,K\right)  $ is the
space of all Hilbert-Schmidt operators from $H$ to $K$ equipped with the
Hilbert-Schmidt norm $\left\Vert \cdot\right\Vert _{2}$. The space of all
nuclear operators $H\rightarrow K$ with the nuclear norm $\left\Vert
\cdot\right\Vert _{1}$ is denoted by $\mathcal{B}^{1}\left(  H,K\right)  $.

The vector space of all $m\times n$-matrices $v=\left[  v_{ij}\right]  _{i,j}$
over a vector space $V$ is denoted by $M_{m,n}\left(  V\right)  $, and we set
$M_{m}\left(  V\right)  =M_{m,m}\left(  V\right)  $ and $M_{m,n}%
=M_{m,n}\left(  \mathbb{C}\right)  $. Further, $M\left(  V\right)  $
(respectively, $M$) denotes the vector space of all infinite (respectively,
scalar) matrices over $V$ with only finitely many non-zero entries. Thus
$M\left(  V\right)  =\bigcup_{n}M_{n}\left(  V\right)  $ is the union of an
upward directed family of its subspaces $M_{n}\left(  V\right)  $ up to the
canonical identifications. A linear mapping $\varphi:V\rightarrow Y$ admits
the canonical linear extensions $\varphi^{\left(  n\right)  }:M_{n}\left(
V\right)  \rightarrow M_{n}\left(  Y\right)  $ (respectively, $\varphi
^{\left(  \infty\right)  }:M\left(  V\right)  \rightarrow M\left(  Y\right)
$) over all matrix spaces defined as $\varphi^{\left(  n\right)  }\left(
\left[  v_{ij}\right]  _{i,j}\right)  =\left[  \varphi\left(  v_{ij}\right)
\right]  _{i,j}$ (respectively, $\varphi^{\left(  \infty\right)  }%
|M_{n}\left(  V\right)  =\varphi^{\left(  n\right)  }$). Notice that
$\varphi^{\left(  \infty\right)  }$ preserves the standard matrix operations
to be the direct sum and the $M$-bimodule operations.

\subsection{Quantum duality\label{subsecQD}}

A quantum set $\mathfrak{B}$\textit{ }on\textit{ }a vector space $V$ is
defined as a family $\mathfrak{B}=\left(  \mathfrak{B}_{n}\right)  $ of
subsets $\mathfrak{B}_{n}\subseteq M_{n}\left(  V\right)  $, $n\geq1$. We also
write $\mathfrak{B}\cap M_{n}\left(  V\right)  $ instead of $\mathfrak{B}_{n}%
$. The inclusion $\mathfrak{B\subseteq C}$ for the quantum sets $\mathfrak{B}$
and $\mathfrak{C}$ on $V$ is given by a family of inclusions $\mathfrak{B}%
_{n}\subseteq\mathfrak{C}_{n}$, $n\geq1$. In particular, we write
$\mathfrak{B}\subseteq M\left(  V\right)  $. In a similar way, all
set-theoretic operations and basic algebraic operations can be defined over
all quantum sets on $V$. A subset $\mathfrak{b}\subseteq V$ is identified with
a quantum set on $V$ such that $\mathfrak{b}_{1}=\mathfrak{b}$ and
$\mathfrak{b}_{n}=\left\{  0\right\}  $, $n>1$. The Minkowski functional of an
absorbent (in $M\left(  V\right)  $), absolutely matrix convex set (see
\cite{EW}) is called a matrix seminorm\textit{ }on $V$. A quantum topology
$\mathfrak{t}$ on $V$ is defined as a polynormed (or locally convex) topology
in $M\left(  V\right)  $ given by a separating family of matrix seminorms on
$V$, and the vector space $V$ equipped with a quantum topology on $M\left(
V\right)  $ is called \textit{a quantum space. }It inherits the polynormed
topology $\mathfrak{t}|M_{n}\left(  V\right)  $ on each $M_{n}\left(
V\right)  $ such that $\mathfrak{t}|M_{n}\left(  V\right)  =\left(
\mathfrak{t}|V\right)  ^{n^{2}}$ \cite{DNew} (see also \cite{Djfa}), where
$\left(  \mathfrak{t}|V\right)  ^{n^{2}}$ is the direct product topology in
$V^{n^{2}}$. A morphism $\varphi:V\rightarrow W$ of the quantum spaces is a
matrix continuous linear mapping, that is, $\varphi^{\left(  \infty\right)
}:M\left(  V\right)  \rightarrow M\left(  W\right)  $ is a continuous linear
mapping of the related polynormed spaces.

Let $\left(  V,W\right)  $ be a dual pair of vector spaces with the pairing
$\left\langle \cdot,\cdot\right\rangle :V\times W\rightarrow\mathbb{C}$. The
pairing defines a quantum (or matrix) pairing
\[
\left\langle \left\langle \cdot,\cdot\right\rangle \right\rangle :M\left(
V\right)  \times M\left(  W\right)  \rightarrow M,\quad\left\langle
\left\langle v,w\right\rangle \right\rangle =\left[  \left\langle
v_{ik},w_{jl}\right\rangle \right]  _{\left(  i,j\right)  ,\left(  k,l\right)
}.
\]
Notice that $\left\langle \left\langle v,w\right\rangle \right\rangle \in
M_{mn}$ whenever $v\in M_{m}\left(  V\right)  $, $w\in M_{n}\left(  W\right)
$. If $\mathfrak{B}\subseteq M\left(  V\right)  $ is a quantum set, then its
absolute, quantum polar on $W$ is given by
\[
\mathfrak{B}^{\odot}=\left\{  w\in M\left(  W\right)  :\sup\left\Vert
\left\langle \left\langle \mathfrak{B},w\right\rangle \right\rangle
\right\Vert \leq1\right\}
\]
to be an absolutely matrix convex set on $W$. In this case, $\mathfrak{B}%
^{\odot}\cap W=\mathfrak{B}_{1}^{\circ}$ is the absolute polar of
$\mathfrak{B}_{1}\subseteq V$. In a similar way, we have the absolute quantum
polar $\mathcal{S}^{\odot}$ in $M\left(  V\right)  $ of a quantum set
$\mathcal{S}$ on $W$.

A polynormed topology $t$ in $V$ compatible with the duality (see \cite[Ch.
4]{Sh}) can be quantized to a quantum topology $\mathfrak{t}$ in $M\left(
V\right)  $ so that $t=\mathfrak{t}|V$. If $t=\left\{  \mathfrak{b}\right\}  $
is a neighborhood filter base, then $\min t=\left\{  \left(  \mathfrak{b}%
^{\circ}\right)  ^{\odot}\right\}  $ and $\max t=\left\{  \mathfrak{b}%
^{\odot\odot}\right\}  $ are $\min$ and $\max$ quantizations of $t$ in the
sense of $\min t\subseteq\mathfrak{t\subseteq}\max t$ for every quantization
$\mathfrak{t}$ of $t$ \cite{EW}. A quantum space whose quantum topology is
given by a matrix norm is a called an operator (or quantum normed) space.

The absolute polars $\left\{  \left\{  w\right\}  ^{\odot}:w\in M\left(
W\right)  \right\}  $ of singletons from $M\left(  W\right)  $ (a quantum
bornology on $W$) define a weak quantum topology $\mathfrak{s}\left(
V,W\right)  $ on $V$, which is a quantization of the weak topology
$\sigma\left(  V,W\right)  $ of the dual pair (see \cite[4.4.2, 4.4.3]{Sh} and
\cite{DTrans}). One can easily see that $\mathfrak{s}\left(  V,W\right)  $ has
the defining family of matrix seminorms $p_{w}\left(  v\right)  =\left\Vert
\left\langle \left\langle v,w\right\rangle \right\rangle \right\Vert $, $w\in
M\left(  W\right)  $.

The following assertion was proved in \cite{DInt} (see also \cite{DNew}).

\begin{theorem}
\label{tdos}The weak topology $\sigma\left(  V,W\right)  $ admits only one
quantization $\mathfrak{s}\left(  V,W\right)  $ called \textit{the weak
quantum topology of the dual pair }$\left(  V,W\right)  $. Thus $\min
\sigma\left(  V,W\right)  =\max\sigma\left(  V,W\right)  =\mathfrak{s}\left(
V,W\right)  $,
\end{theorem}

\begin{corollary}
\label{corconj1}Let $\left(  V_{i},W_{i}\right)  $, $i=1,2$ be dual pairs, and
let $\varphi:V_{1}\rightarrow V_{2}$ be a weakly continuous linear map. Then
$\varphi$ is weakly matrix continuous map, that is,
\[
\varphi^{\left(  \infty\right)  }:\left(  M\left(  V_{1}\right)
,\mathfrak{s}\left(  V_{1},W_{1}\right)  \right)  \rightarrow\left(  M\left(
V_{2}\right)  ,\mathfrak{s}\left(  V_{2},W_{2}\right)  \right)
\]
is continuous.
\end{corollary}

\begin{proof}
Since $\varphi:\left(  V_{1},\sigma\left(  V_{1},W_{1}\right)  \right)
\rightarrow\left(  V_{2},\sigma\left(  V_{2},W_{2}\right)  \right)  $ is
continuous, it follows that $\varphi^{\ast}\left(  W_{2}\right)  \subseteq
W_{1}$ and $\left\langle \varphi\left(  v_{1}\right)  ,w_{2}\right\rangle
=\left\langle v_{1},\varphi^{\ast}\left(  w_{2}\right)  \right\rangle $ for
all $v\in V_{1}$ and $w_{2}\in W_{2}$, where $\varphi^{\ast}$ is the algebraic
dual map to $\varphi$. Moreover, we have $\left\langle \left\langle
\varphi^{\left(  \infty\right)  }\left(  v_{1}\right)  ,w_{2}\right\rangle
\right\rangle =\left\langle \left\langle v_{1},\left(  \varphi^{\ast}\right)
^{\left(  \infty\right)  }\left(  w_{2}\right)  \right\rangle \right\rangle $
for all $v\in M\left(  V_{1}\right)  $ and $w_{2}\in M\left(  W_{2}\right)  $.
It follows that
\[
p_{w_{2}}\left(  \varphi^{\left(  \infty\right)  }\left(  v_{1}\right)
\right)  =\left\Vert \left\langle \left\langle \varphi^{\left(  \infty\right)
}\left(  v_{1}\right)  ,w_{2}\right\rangle \right\rangle \right\Vert
=\left\Vert \left\langle \left\langle v_{1},\left(  \varphi^{\ast}\right)
^{\left(  \infty\right)  }\left(  w_{2}\right)  \right\rangle \right\rangle
\right\Vert =p_{w_{1}}\left(  v_{1}\right)  ,
\]
where $w_{1}=\left(  \varphi^{\ast}\right)  ^{\left(  \infty\right)  }\left(
w_{2}\right)  \in M\left(  W_{1}\right)  $, that is, $\left\{  w_{1}\right\}
^{\odot}\subseteq\left(  \varphi^{\left(  \infty\right)  }\right)
^{-1}\left(  \left\{  w_{2}\right\}  ^{\odot}\right)  $. It remains to use
Theorem \ref{tdos}.
\end{proof}

\subsection{Quantum cones\label{subsecInv}}

Recall that an involution on a vector space $\mathcal{X}$ is given by a
conjugate linear (or $\ast$-linear) mapping $x\mapsto x^{\ast}$ on
$\mathcal{X}$ such that $x^{\ast\ast}=x$ for all $x\in\mathcal{X}$. A vector
space equipped with an involution is called a vector $\ast$-space. The real
subspace of all hermitian elements in $\mathcal{X}$ is denoted by
$\mathcal{X}_{h}$. A dual pair $\left(  \mathcal{X},\mathcal{Y}\right)  $ with
$\sigma\left(  \mathcal{X},\mathcal{Y}\right)  $-continuous involution on
$\mathcal{X}$ is called \textit{a dual }$\ast$\textit{-pair}. In this case,
$\mathcal{Y}$ possesses the involution $y\mapsto y^{\ast}$, $\left\langle
x,y^{\ast}\right\rangle =\left\langle x^{\ast},y\right\rangle ^{\ast}$.

The involution on $\mathcal{X}$ is extended up to an involution on $M\left(
\mathcal{X}\right)  $ with $x^{\ast}=\left[  x_{ji}^{\ast}\right]  _{i,j}\in
M_{n}\left(  \mathcal{X}\right)  $ whenever $x\in M_{n}\left(  \mathcal{X}%
\right)  $. Thus $M\left(  \mathcal{X}\right)  $ is a vector $\ast$-space with
$\left\langle \left\langle x,y^{\ast}\right\rangle \right\rangle =\left\langle
\left\langle x^{\ast},y\right\rangle \right\rangle ^{\ast}$ for all $x\in
M\left(  \mathcal{X}\right)  $ and $y\in M\left(  \mathcal{Y}\right)  $ (see
\cite[Lemma 4.1]{Dhjm}), and $M\left(  \mathcal{X}\right)  _{h}=\left\{  x\in
M\left(  \mathcal{X}\right)  :x^{\ast}=x\right\}  $ is a real subspace of
$M\left(  \mathcal{X}\right)  $. A hermitian quantum set on $\mathcal{X}$ is
defined as a quantum subset of $M\left(  \mathcal{X}\right)  _{h}$. A
hermitian quantum set $\mathfrak{C}$ over $\mathcal{X}$ is said to be
\textit{a quantum cone on} $\mathcal{X}$ if $\mathfrak{C+C\subseteq C}$ and
$a^{\ast}\mathfrak{C}a\subseteq\mathfrak{C}$ for all $a\in M$. If
$\mathfrak{C\cap}-\mathfrak{C=}\left\{  0\right\}  $ holds additionally, we
say that $\mathfrak{C}$ is \textit{a separated quantum cone on} $\mathcal{X}$.
Taking into account that any intersection of quantum cones is a quantum cone,
we have the quantum cone $\mathfrak{U}^{c}$ generated by a hermitian quantum
set\textit{ }$\mathfrak{U}$ on $\mathcal{X}$.

The positive quantum polar $\mathfrak{A}^{\boxdot}$ in $M\left(
\mathcal{Y}\right)  $ of a hermitian quantum set $\mathfrak{A}$ on
$\mathcal{X}$ with respect to a dual $\ast$-pair $\left(  \mathcal{X}%
,\mathcal{Y}\right)  $ is defined as the following quantum set
\[
\mathfrak{A}^{\boxdot}=\left\{  y\in M\left(  \mathcal{Y}\right)
_{h}:\left\langle \left\langle \mathfrak{A},y\right\rangle \right\rangle
\geq0\right\}  .
\]
It turns out to be an $\mathfrak{s}\left(  \mathcal{Y},\mathcal{X}\right)
$-closed quantum cone on $\mathcal{Y}$.

The following bipolar theorem for the quantum cones was proved in \cite{Dhjm}
(see also \cite{Dfaa}).

\begin{theorem}
\label{t1}Let $\left(  \mathcal{X},\mathcal{Y}\right)  $ be a dual $\ast$-pair
and let $\mathfrak{C}$ be a quantum cone on $\mathcal{X}$. Then $\mathfrak{C}%
^{-}\mathfrak{=C}^{\boxdot\boxdot}$, where $\mathfrak{C}^{-}$ is the
$\mathfrak{s}\left(  \mathcal{X},\mathcal{Y}\right)  $-closure of
$\mathfrak{C}$ in $M\left(  \mathcal{X}\right)  $.
\end{theorem}

In particular, we have the bipolar property for an ordinary cone in
$\mathcal{X}$. Let $\left(  \mathcal{X}_{1},\mathcal{Y}_{1}\right)  $ and
$\left(  \mathcal{X}_{2},\mathcal{Y}_{2}\right)  $ be dual $\ast$-pairs, and
let $\varphi:\mathcal{X}_{1}\rightarrow\mathcal{X}_{2}$ be a weakly continuous
$\ast$-linear mapping. Then $\varphi^{\ast}\left(  \mathcal{Y}_{2}\right)
\subseteq\mathcal{Y}_{1}$ and $\varphi$ is weakly matrix continuous by
Corollary \ref{corconj1}. Actually, both $\varphi^{\left(  \infty\right)  }$
and $\left(  \varphi^{\ast}\right)  ^{\left(  \infty\right)  }$ are $\ast
$-linear maps. If $\varphi^{\left(  \infty\right)  }\left(  \mathfrak{C}%
_{1}\right)  \subseteq\mathfrak{C}_{2}$ for some quantum sets $\mathfrak{C}%
_{1}$ and $\mathfrak{C}_{2}$ on $\mathcal{X}_{1}$ and $\mathcal{X}_{2}$,
respectively, then $\left(  \varphi^{\ast}\right)  ^{\left(  \infty\right)
}\left(  \mathfrak{C}_{2}^{\boxdot}\right)  \subseteq\mathfrak{C}_{1}%
^{\boxdot}$. In a similar way, if $\left(  \varphi^{\ast}\right)  ^{\left(
\infty\right)  }\left(  \mathfrak{K}_{2}\right)  \subseteq\mathfrak{K}_{1}$
for quantum sets $\mathfrak{K}_{1}$ and $\mathfrak{K}_{2}$ on $\mathcal{Y}%
_{1}$ and $\mathcal{Y}_{2}$, respectively, then $\varphi^{\left(
\infty\right)  }\left(  \mathfrak{K}_{1}^{\boxdot}\right)  \subseteq
\mathfrak{K}_{2}^{\boxdot}$ (see \cite{DSbM} for the details).

\subsection{\textbf{Unital Bipolar Theorem\label{subsecUQC}}}

Let $\mathcal{X}$ be a vector $\ast$-space with its fixed hermitian element
$e$. We say that $\left(  \mathcal{X},e\right)  $ or just $\mathcal{X}$ is
\textit{a unital space. }The quantum set $\left(  \left\{  e_{n}\right\}
\right)  $ on $\mathcal{X}$ is denoted by $\mathfrak{e}$, where $e_{n}%
=e^{\oplus n}\in M_{n}\left(  \mathcal{X}\right)  _{h}$. Recall that a quantum
cone $\mathfrak{C}$ on the unital space $\left(  \mathcal{X},e\right)  $ is
said to be \textit{a unital quantum cone }if $\mathfrak{C-e}$ is absorbent in
$M\left(  \mathcal{X}\right)  _{h}$. The quantum set $\cap_{r>0}r\left(
\mathfrak{C-}\mathcal{\mathfrak{e}}\right)  $ is called the algebraic closure
of $\mathfrak{C}$ and it is denoted by $\mathfrak{C}^{-}$. Note that
$\mathfrak{C\subseteq C}^{-}$ whenever $\mathfrak{e\subseteq C}$. We say that
$\mathfrak{C}$ is \textit{a closed }(\textit{or an Archimedean})\textit{
quantum cone }if it coincides with its algebraic closure, that is,
$\mathfrak{C=C}^{-}$. Notice that $\mathfrak{C}^{-}$ is smaller than any
(polynormed) topological closure of $\mathfrak{C}$ (see \cite{Dhjm} for the
details) \ In a similar way, a cone $\mathfrak{c}$ in $\mathcal{X}$ is said to
be unital if $\mathfrak{c}-e$ is absorbent in $\mathcal{X}_{h}$, and it is
closed if $\mathfrak{c}^{-}=\mathfrak{c}$, where $\mathfrak{c}^{-}=\cap
_{r>0}r\left(  \mathfrak{c-}e\right)  $ is the algebraic closure of
$\mathfrak{c}$. In particular, $\mathcal{X}_{h}=\mathfrak{c-c}$ and
$e\in\mathfrak{c}$.

Now let $\mathcal{X}$ be a unital vector $\ast$-space with its unit $e$ and
let $\left(  \mathcal{X},\mathcal{Y}\right)  $ be a dual $\ast$-pair. Consider
the following quantum subset $M\left(  \mathcal{Y}\right)  _{e}=\left\{  y\in
M\left(  \mathcal{Y}\right)  _{h}:\left\langle \left\langle e,y\right\rangle
\right\rangle =I\right\}  \ $in $M\left(  \mathcal{Y}\right)  _{h}$, which is
$\mathfrak{s}\left(  \mathcal{Y},\mathcal{X}\right)  $-closed and matrix
additive set. The following unital bipolar theorem was proved in
\cite{DCcones}.

\begin{theorem}
\label{tUBP}Let $\left(  \mathcal{X},\mathcal{Y}\right)  $ be a dual $\ast
$-pair with the unital space $\mathcal{X}$, and let $\mathfrak{C}$ be a unital
quantum cone on $\mathcal{X}$. Then $\mathfrak{C}^{-}=\left(  \mathfrak{C}%
^{\boxdot}\cap M\left(  \mathcal{Y}\right)  _{e}\right)  ^{\boxdot}$.
\end{theorem}

The $\mathfrak{s}\left(  \mathcal{Y},\mathcal{X}\right)  $-closed quantum set
$\mathfrak{C}^{\boxdot}\cap M\left(  \mathcal{Y}\right)  _{e}$ from Theorem
\ref{tUBP} is called \textit{the matricial state space of }$\mathfrak{C}$, and
it is denoted by $\mathcal{S}\left(  \mathfrak{C}\right)  $. Notice that
$\mathcal{S}\left(  \mathfrak{C}\right)  $ is a matrix additive subset of
$M\left(  \mathcal{Y}\right)  _{h}$. Actually, it is a matrix convex set.
Namely, $a\mathcal{S}\left(  \mathfrak{C}\right)  a^{\ast}\subseteq
\mathcal{S}\left(  \mathfrak{C}\right)  $ whenever $aa^{\ast}=I$. Indeed,
$\left\langle \left\langle x,aya^{\ast}\right\rangle \right\rangle =\left(
I\otimes a\right)  \left\langle \left\langle x,y\right\rangle \right\rangle
\left(  I\otimes a^{\ast}\right)  \geq0$ for all $x\in\mathfrak{C}$ and
$y\in\mathcal{S}\left(  \mathfrak{C}\right)  $. Moreover, $\left\langle
\left\langle e,aya^{\ast}\right\rangle \right\rangle =a\left\langle
\left\langle e,y\right\rangle \right\rangle a^{\ast}=aa^{\ast}=I$.

Finally, recall that a state of a unital cone $\mathfrak{c}$ in $\mathcal{X}$
is a unital, $\mathfrak{c}$-positive linear functional $\sigma:\mathcal{X}%
\rightarrow\mathbb{C}$, that is, $\sigma\left(  e\right)  =1$ and
$\sigma\left(  \mathfrak{c}\right)  \geq0$. The convex set of all states of
$\mathfrak{c}$ is denoted by $S\left(  \mathfrak{c}\right)  $. If
$\mathfrak{c}$ is a separated, (algebraically) closed, unital cone, then
$\left\Vert x\right\Vert _{e}=\sup\left\vert S\left(  \mathfrak{c}\right)
\left(  x\right)  \right\vert $, $x\in\mathcal{X}$ is an order $\ast$-norm on
$\mathcal{X}$ in the sense of $\left\Vert x^{\ast}\right\Vert _{e}=\left\Vert
x\right\Vert _{e}$, $x\in X$, and $\left\Vert x\right\Vert _{e}=\inf\left\{
r>0:-re\leq x\leq re\right\}  $ for all $x\in\mathcal{X}_{h}$ (see \cite{PT}).
Put $\mathcal{Y}$ to be the normed dual of $\mathcal{X}$ equipped with the
norm $\left\Vert \cdot\right\Vert _{e}$. Then $\left(  \mathcal{X}%
,\mathcal{Y}\right)  $ is a dual $\ast$-pair, $S\left(  \mathfrak{c}\right)
\subseteq\mathcal{Y}$, and $\mathfrak{c}=S\left(  \mathfrak{c}\right)
^{\boxdot}\cap\mathcal{X}$ \cite{PT}.

The unital quantum cone $S\left(  \mathfrak{c}\right)  ^{\boxdot}$ (with
respect to $\left(  \mathcal{X},\mathcal{Y}\right)  $) is called the minimal
quantization $\min\mathfrak{c}$ of the cone $\mathfrak{c}$, whereas
$\mathfrak{c}^{\boxdot\boxdot}$ is the maximal quantization $\max\mathfrak{c}$
of the cone $\mathfrak{c}$ (see \cite{DSbM}). Thus for every separated,
closed, unital quantum cone $\mathfrak{C}$ with $\mathfrak{c=C\cap}%
\mathcal{X}$ we have $\max\mathfrak{c\subseteq C\subseteq}\min\mathfrak{c}$.
Notice that $\max\mathfrak{c}$ is the $\mathfrak{s}\left(  \mathcal{X}%
,\mathcal{Y}\right)  $-closure of the unital quantum cone $\mathfrak{c}^{c}$
generated by $\mathfrak{c}$.

\section{Operator positivity of Hilbert $\ast$-spaces and nuclear morphisms}

In this section, we introduce the Hilbert $\ast$-spaces with their unital
cones, and the nuclear morphisms of spin factors as the main objects of our
investigation. We also review some key properties of the operator Hilbert
spaces and their morphisms from \cite{Dohs}.

\subsection{Hilbert $\ast$-spaces\label{subsecHSS}}

Let $H$ be a Hilbert space. By an involution on $H$ we mean an involution
compatible with its scalar product, that is, $\left(  \zeta^{\ast},\eta^{\ast
}\right)  =\left(  \zeta,\eta\right)  ^{\ast}$ for all $\zeta,\eta\in H$. In
the case of $H=\ell^{2}\left(  F\right)  $, the mapping $\zeta\mapsto
\zeta^{\ast}$ with $\zeta^{\ast}=\sum_{f\in F}\zeta_{f}^{\ast}f$ for
$\zeta=\sum_{f\in F}\zeta_{f}f$ is an involution on $H$, where $\zeta
_{f}=\left(  \zeta,f\right)  $, $f\in F$. A Hilbert space with an involution
is called \textit{a Hilbert }$\ast$\textit{-space}. The real vector space
$H_{h}$ turns out to be a real Hilbert space, for $\left(  \zeta_{,}%
\eta\right)  \in\mathbb{R}$ whenever $\zeta,\eta\in H_{h}$. Notice that
$\left(  H,\overline{H}\right)  $ is a dual $\ast$-pair (see Subsection
\ref{subsecInv}), for $\left\langle \zeta^{\ast},\overline{\eta}\right\rangle
=\left(  \zeta^{\ast},\eta\right)  =\left(  \zeta,\eta^{\ast}\right)  ^{\ast
}=\left\langle \zeta,\overline{\eta^{\ast}}\right\rangle ^{\ast}$, $\zeta
,\eta\in H$, which means that the involution is weakly continuous. In
particular, $\overline{H}$ possesses the involution $\overline{\eta}%
\mapsto\overline{\eta}^{\ast}$, $\left\langle \zeta,\overline{\eta}^{\ast
}\right\rangle =\left\langle \zeta^{\ast},\overline{\eta}\right\rangle ^{\ast
}$. Thus $\left\langle \zeta,\overline{\eta}^{\ast}\right\rangle =\left\langle
\zeta,\overline{\eta^{\ast}}\right\rangle $ holds for all $\zeta,\eta\in H$,
which in turn implies that $\overline{\eta}^{\ast}=\overline{\eta^{\ast}}$. In
particular, $\left(  \overline{\zeta}^{\ast},\overline{\eta}^{\ast}\right)
=\left(  \overline{\zeta^{\ast}},\overline{\eta^{\ast}}\right)  =\left(
\zeta^{\ast},\eta^{\ast}\right)  ^{\ast}=\left(  \zeta,\eta\right)  =\left(
\overline{\zeta},\overline{\eta}\right)  ^{\ast}$, $\zeta,\eta\in H$, which
means that $\overline{H}$ is a Hilbert $\ast$-space as well.

\subsection{The unital cone $\mathfrak{c}$ of a spin factor $\left(
H,e\right)  $ and the symmetry map\label{subsecUc}}

Let $\left(  H,e\right)  $ be a unital Hilbert $\ast$-space with its fixed
hermitian unit vector $e$, and let $\left(  H,\overline{H}\right)  $ be the
related dual $\ast$-pair. We define the following closed (or $\sigma\left(
H,\overline{H}\right)  $-closed) cone
\[
\mathfrak{c=}\left\{  \zeta\in H_{h}:\left\Vert \zeta\right\Vert \leq\sqrt
{2}\left(  \zeta,e\right)  \right\}
\]
in $H$. Note that $e\in\mathfrak{c}$, and $\left(  \zeta,e\right)  \geq0$
whenever $\zeta\in\mathfrak{c}$. Fix a hermitian Hilbert basis $F$ for $H$
containing $e$, and put $H_{h}^{e}=H_{h}\cap\left\{  e\right\}  ^{\bot}$. If
$\zeta\in H_{h}$ then $\zeta=\zeta_{0}+\left(  \zeta,e\right)  e$ with
$\zeta_{0}=\sum_{f\neq e}\left(  \zeta,f\right)  f\in H_{h}^{e}$. Since
$\left\Vert \zeta\right\Vert ^{2}=\left\Vert \zeta_{0}\right\Vert ^{2}+\left(
\zeta,e\right)  ^{2}$, we conclude that $\zeta\in\mathfrak{c}$ iff $\left\Vert
\zeta_{0}\right\Vert \leq\left(  \zeta,e\right)  $. Thus $\zeta=\zeta
_{0}+re\in\mathfrak{c}$ whenever $r\geq\left\Vert \zeta_{0}\right\Vert $, and
$\mathfrak{c}$ defines the positivity of the spin factor $H$ (see \cite{Top}).

It turns out that $\mathfrak{c}$ is a separated, unital cone in $H$ (see
Subsection \ref{subsecUQC}), that is, $\mathfrak{c\cap-c=}\left\{  0\right\}
$ and $\mathfrak{c}-e$ is an absorbent set in $H_{h}$. In particular,
$H_{h}=\mathfrak{c-c}$, and the cone $\mathfrak{c}$ defines the partial order
in $H_{h}$ such that $\zeta\leq\eta$, $\zeta,\eta\in H_{h}$ whenever
$\eta-\zeta\in\mathfrak{c}$. The convex set of all states of $\mathfrak{c}$ is
denoted by $S\left(  \mathfrak{c}\right)  $. In this case, $S\left(
\mathfrak{c}\right)  \subseteq\overline{H}$ and $S\left(  \mathfrak{c}\right)
=\operatorname{ball}\left(  \overline{H_{h}^{e}}\right)  +\overline{e}$ is the
Bloch ball (see \cite{Dohs}). Moreover, the order $\ast$-norm $\left\Vert
\zeta\right\Vert _{e}=\sup\left\vert \left\langle \zeta,S\left(
\mathfrak{c}\right)  \right\rangle \right\vert $, $\zeta\in H$ on $H$ is
equivalent to the original norm of the Hilbert space $H$ (see \cite{Dohs}).
Actually,
\begin{equation}
\left\Vert \zeta\right\Vert \leq3\left\Vert \zeta\right\Vert _{e},\quad
\zeta\in H_{h},\quad\text{and\quad}\left\Vert \zeta\right\Vert _{e}%
\leq2\left\Vert \zeta\right\Vert ,\quad\zeta\in H. \label{ens}%
\end{equation}
In particular, we have $\left\Vert \zeta\right\Vert \leq\left\Vert
\operatorname{Re}\zeta\right\Vert +\left\Vert \operatorname{Im}\zeta
\right\Vert \leq6\left\Vert \zeta\right\Vert _{e}$ for all $\zeta\in H$. If
$\eta\geq0$ in $H$ (or $\eta\in\mathfrak{c}$) and $\zeta\in H_{h}$ with
$-\eta\leq\zeta\leq\eta$ in $H$, then we write $\left\vert \zeta\right\vert
\leq\eta$. It is worth to notice that the ordered $\ast$-space $H$ is not a
lattice, thereby $\left\vert \zeta\right\vert $ does not stand for the
absolute value of $\zeta$ in $H_{h}$ but that is just a notation.

By symmetry we have the cone $\overline{\mathfrak{c}}=\left\{  \overline
{\zeta}\in\overline{H}_{h}:\left\Vert \overline{\zeta}\right\Vert \leq\sqrt
{2}\left(  \overline{\zeta},\overline{e}\right)  \right\}  $ in $\left(
\overline{H},\overline{e}\right)  $, and $S\left(  \overline{\mathfrak{c}%
}\right)  =\operatorname{ball}\left(  H_{h}^{e}\right)  +e$. Note that
$S\left(  \overline{\mathfrak{c}}\right)  \subseteq\mathfrak{c}$ and $S\left(
\mathfrak{c}\right)  \subseteq\overline{\mathfrak{c}}$. In particular,
$\mathfrak{c}=\mathbb{R}_{+}S\left(  \overline{\mathfrak{c}}\right)  $ and
$\overline{\mathfrak{c}}=\mathbb{R}_{+}S\left(  \mathfrak{c}\right)  $.
Moreover,
\begin{equation}
\left(  \max\overline{\mathfrak{c}}\right)  ^{\boxdot}=\min\mathfrak{c\quad
}\text{and\quad}\left(  \min\overline{\mathfrak{c}}\right)  ^{\boxdot}%
=\max\mathfrak{c} \label{mmd}%
\end{equation}
hold with the respect to the matrix duality corresponding to the dual $\ast
$-pair $\left(  H,\overline{H}\right)  $ \cite{Dohs} (see Subsection
\ref{subsecUQC})

\begin{lemma}
\label{lemASP}Let $\left(  H,e\right)  $ be a unital Hilbert $\ast$-space with
its unital cone $\mathfrak{c}$, and let $\left\{  \zeta_{\iota}\right\}  $ be
a family in $\mathfrak{c}$. Then $\left\{  \zeta_{\iota}\right\}  $ is
summable in $H$ iff it is absolutely summable.
\end{lemma}

\begin{proof}
An absolutely summable family is summable in every normed space. Conversely,
if $\left\{  \zeta_{\iota}\right\}  $ is summable to $\zeta$ in $H$, then
$\left(  \zeta,e\right)  =\sum_{\iota}\left(  \zeta_{\iota},e\right)  \geq0$
and $\sum_{\iota}\left\Vert \zeta_{\iota}\right\Vert \leq\sqrt{2}\sum_{\iota
}\left(  \zeta_{\iota},e\right)  <\infty$, that is, $\left\{  \zeta_{\iota
}\right\}  $ is absolutely summable.
\end{proof}

Notice that the extremal boundary $\partial S\left(  \mathfrak{c}\right)  $ of
the state space $S\left(  \mathfrak{c}\right)  $ is reduced to its topological
boundary. Indeed, since we deal with the case of a Hilbert space, it follows
that
\[
\partial S\left(  \mathfrak{c}\right)  =\partial\left(  \operatorname{ball}%
\left(  \overline{H_{h}^{e}}\right)  +\overline{e}\right)  =\partial
\operatorname{ball}\left(  \overline{H_{h}^{e}}\right)  +\overline{e}=\left\{
\overline{s_{0}}+\overline{e}:\left\Vert s_{0}\right\Vert =1\right\}
\]
is the Bloch sphere. Using the Krein-Milman Theorem, we deduce that $S\left(
\mathfrak{c}\right)  $ is the $\sigma\left(  \overline{H},H\right)  $-closure
of the convex hull $\operatorname{co}\left(  \partial S\left(  \mathfrak{c}%
\right)  \right)  $. Moreover, $\partial S\left(  \mathfrak{c}\right)  $ being
a shifted sphere in the Hilbert space $\overline{H}$ possesses the following
\textit{symmetry map}. If $s=\overline{s_{0}}+\overline{e}\in S\left(
\mathfrak{c}\right)  $ with $\left\Vert s_{0}\right\Vert \leq1$, then
$s_{\ast}=-\overline{s_{0}}+\overline{e}$ defines another state from $S\left(
\mathfrak{c}\right)  $, which is symmetric to $s$. If $s\in\partial S\left(
\mathfrak{c}\right)  $ (or $\left\Vert s_{0}\right\Vert =1$) is a pure state
then so is $s_{\ast}$, that is, $s_{\ast}\in\partial S\left(  \mathfrak{c}%
\right)  $ holds too. Thus the symmetry map $S\left(  \mathfrak{c}\right)
\rightarrow S\left(  \mathfrak{c}\right)  $, $s\mapsto s_{\ast}$ is a
homeomorphic involution that leaves invariant $\partial S\left(
\mathfrak{c}\right)  $. In the case of $\dim H=1$, the symmetry map is just
the identity map. A nonempty subset $\Omega\subseteq\partial S\left(
\mathfrak{c}\right)  $ is said to be \textit{an essential subset }if
$\Omega_{\ast}=\Omega$ and $\operatorname{co}\left(  \Omega\right)
^{-}=S\left(  \mathfrak{c}\right)  $ (see Appendix Subsection \ref{subsecPF}).
So is the set $\Omega=\partial S\left(  \mathfrak{c}\right)  $. Since
$\min\mathfrak{c}=S\left(  \mathfrak{c}\right)  ^{\boxdot}$ and
$\operatorname{co}\left(  \Omega\right)  ^{-}=S\left(  \mathfrak{c}\right)  $,
it follows that $\min\mathfrak{c}=\Omega^{\boxdot}$ whenever $\Omega$ is an
essential subset of $\partial S\left(  \mathfrak{c}\right)  $.

\subsection{The unital cone $L^{2}\left(  X,\mu\right)  _{+}$%
\label{subsecL1XM}}

Let $X$ be a compact topological space with $\mu\in\mathcal{P}\left(
X\right)  $, and consider the Hilbert $\ast$-space $H=L^{2}\left(
X,\mu\right)  $ with the canonical map $\iota:C\left(  X\right)  \rightarrow
L^{2}\left(  X,\mu\right)  $. Put $\iota\left(  1\right)  =u$. Note that
$\iota$ a linear $\ast$-map with $\left\Vert \iota\right\Vert =\mu\left(
X\right)  ^{1/2}=1$. Recall that each element $\eta^{\sim}\in L^{2}\left(
X,\mu\right)  $ being an equivalence class has a Borel representative $\eta$.
We use the same notation $\eta$ for the class $\eta^{\sim}$ either. Notice
that $u$ is a unit (hermitian) vector in $L^{2}\left(  X,\mu\right)  $, and
$\left(  L^{2}\left(  X,\mu\right)  ,u\right)  $ is a unital Hilbert $\ast
$-space. The related cone $\mathfrak{c}$ consists of those real-valued Borel
functions $\eta$ on $X$ such that $\eta=\eta_{0}+ru$ with $\eta_{0}\perp u$,
$r=\left(  \eta,u\right)  =\int\eta d\mu\geq0$ and $\int\eta_{0}\left(
t\right)  ^{2}d\mu\leq r^{2}$ (see Subsection \ref{subsecUc}). We use the
notation $L^{2}\left(  X,\mu\right)  _{+}$ instead of $\mathfrak{c}$. The
Hilbert space $L^{2}\left(  X,\mu\right)  $ possesses another conventional
cone lifted from the cone $C\left(  X\right)  _{+}$, that is, a hermitian
class $\eta^{\sim}\in L^{2}\left(  X,\mu\right)  $ is positive iff
$\eta\left(  t\right)  \geq0$ for $\mu$-almost all $t\in X$. That positivity
makes $L^{2}\left(  X,\mu\right)  $ to be a Dedekind complete vector lattice.
These cones are essentially distinct. A real-valued Borel representative from
$L^{2}\left(  X,\mu\right)  _{+}$ could take negative values on a subset of a
positive measure. But if $v\in C\left(  X\right)  _{h}$ with its orthogonal
expansion $v=v_{0}+ru$ in $L^{2}\left(  X,\mu\right)  $ satisfies conditions
$\pm v_{0}+ru\geq0$ in $C\left(  X\right)  $, then $v\in L^{2}\left(
X,\mu\right)  _{+}$. Thus the canonical, unital $\ast$-linear mapping
$\iota:C\left(  X\right)  \rightarrow L^{2}\left(  X,\mu\right)  $ is not
positive once we regard $L^{2}\left(  X,\mu\right)  $ as a spin factor.

\begin{proposition}
\label{propL2P}Let $A\subseteq X$ be a $\mu$-measurable subset with
$\mu\left(  A\right)  >0$. Then $\chi_{A}\in L^{2}\left(  X,\mu\right)  _{+}$
iff $\mu\left(  A\right)  \geq1/2$, where $\chi_{A}$ is the characteristic
function of $A$.
\end{proposition}

\begin{proof}
First notice that $\left(  \chi_{A},u\right)  =\mu\left(  A\right)  $ and
$\chi_{A}-\mu\left(  A\right)  u\in L^{2}\left(  X,\mu\right)  _{h}^{u}$. Thus
$\chi_{A}=\left(  \chi_{A}-\mu\left(  A\right)  u\right)  +\mu\left(
A\right)  u$ is the orthogonal decomposition of $\chi_{A}$ in $L^{2}\left(
X,\mu\right)  $. It follows that $\chi_{A}\in L^{2}\left(  X,\mu\right)  _{+}$
iff $\left\Vert \chi_{A}-\mu\left(  A\right)  u\right\Vert _{2}\leq\mu\left(
A\right)  $. But
\begin{align*}
\left\Vert \chi_{A}-\mu\left(  A\right)  u\right\Vert _{2}^{2}  &
=\int\left(  \chi_{A}\left(  t\right)  -\mu\left(  A\right)  \right)  ^{2}%
d\mu=\int_{A}\left(  \chi_{A}\left(  t\right)  -\mu\left(  A\right)  \right)
^{2}d\mu+\int_{X\backslash A}\left(  \chi_{A}\left(  t\right)  -\mu\left(
A\right)  \right)  ^{2}d\mu\\
&  =\left(  1-\mu\left(  A\right)  \right)  ^{2}\mu\left(  A\right)
+\mu\left(  A\right)  ^{2}\mu\left(  X\backslash A\right)  =\left(
1-\mu\left(  A\right)  \right)  \mu\left(  A\right)  .
\end{align*}
Thus $\left(  1-\mu\left(  A\right)  \right)  \mu\left(  A\right)  \leq
\mu\left(  A\right)  ^{2}$ iff $\mu\left(  A\right)  \geq1/2$.
\end{proof}

\subsection{Kadison $\ast$-representation $H\rightarrow C\left(  S\left(
\mathfrak{c}\right)  \right)  $ and its dual\label{subsecHCS}}

Let $\left(  H,e\right)  $ be a unital Hilbert $\ast$-space with its hermitian
basis $F$ containing $e$, and the unital cone $\mathfrak{c}$. Put $X=S\left(
\mathfrak{c}\right)  $ to be the state space of $\mathfrak{c}$ equipped with
the weak$^{\ast}$ topology $\sigma\left(  \overline{H},H\right)  $, which is a
convex, compact, topological space. The Kadison $\ast$-representation of $H$
on $X$ is given by%
\[
\kappa:H\rightarrow C\left(  X\right)  ,\quad\kappa\left(  \zeta\right)
=\zeta\left(  \cdot\right)  \text{\quad with \quad}\zeta\left(  t\right)
=\left\langle \zeta,t\right\rangle ,\quad t\in X.
\]
Since $X\subseteq\overline{H}_{h}$, it follows that $\zeta^{\ast}\left(
t\right)  =\left\langle \zeta^{\ast},t\right\rangle =\left\langle
\zeta,t^{\ast}\right\rangle ^{\ast}=\left\langle \zeta,t\right\rangle ^{\ast
}=\zeta\left(  t\right)  ^{\ast}$, $t\in X$. Thus $\kappa\left(  \zeta^{\ast
}\right)  =\zeta\left(  \cdot\right)  ^{\ast}$, $\kappa\left(  e\right)
=e\left(  \cdot\right)  =1$, which means that $\kappa$ is a unital $\ast$-representation.

\begin{lemma}
\label{lemKad1}The Kadison $\ast$-representation $\kappa:H\rightarrow C\left(
X\right)  $ is an order isomorphism onto its range. In particular, $H$ is a
complete function system on $X$.
\end{lemma}

\begin{proof}
If $\zeta\left(  \cdot\right)  =0$ then $\left\langle \zeta,\overline
{\mathfrak{c}}\right\rangle =\left\langle \zeta,\mathbb{R}_{+}S\left(
\mathfrak{c}\right)  \right\rangle =\mathbb{R}_{+}\left\langle \zeta
,X\right\rangle =\left\{  0\right\}  $, and $\left\langle \zeta,\overline
{H}_{h}\right\rangle =\left\langle \zeta,\overline{\mathfrak{c}}\right\rangle
-\left\langle \zeta,\overline{\mathfrak{c}}\right\rangle =\left\{  0\right\}
$ (see Subsection \ref{subsecUc}). It follows that $\left\langle
\zeta,\overline{H}\right\rangle =\left\langle \zeta,\overline{H}%
_{h}\right\rangle +i\left\langle \zeta,\overline{H}_{h}\right\rangle =\left\{
0\right\}  $, that is, $\zeta=0$. Moreover, $\zeta\in\mathfrak{c}$ iff
$\left\langle \zeta,S\left(  \mathfrak{c}\right)  \right\rangle \geq0$ thanks
to the Unital Bipolar Theorem \ref{tUBP}. Thus $\zeta\in\mathfrak{c}$ iff
$\zeta\left(  \cdot\right)  \in C\left(  X\right)  _{+}$. Moreover,
$\left\Vert \zeta\left(  \cdot\right)  \right\Vert _{\infty}=\sup\left\vert
\zeta\left(  X\right)  \right\vert =\sup\left\vert \left\langle \zeta,S\left(
\mathfrak{c}\right)  \right\rangle \right\vert =\left\Vert \zeta\right\Vert
_{e}$ for all $\zeta\in H$, that is, the uniform norm from $C\left(  X\right)
$ induces the order $\ast$-norm on $H$ through the $\ast$-representation
$\kappa$. But, the order $\ast$-norm $\left\Vert \cdot\right\Vert _{e}$ on $H$
is equivalent to the original norm of $H$ (see Subsection \ref{subsecUc}).
Thus the unital $\ast$-representation $\kappa:H\rightarrow C\left(  X\right)
$ is an order isomorphism onto its range, which means that $H$ is realized as
a closed (or complete) function system in $C\left(  X\right)  $.
\end{proof}

Thus $H$ can either be treated as a spin factor or as a function system once
we neglect its quantization.

\begin{corollary}
\label{coryz}Let $\zeta\in H_{h}$, $\eta\in\mathfrak{c}$ with $\left\vert
\zeta\right\vert \leq\eta$ in $H$. If $\lambda,r\in\mathbb{R}$ with
$\left\vert \lambda\right\vert \leq r$, then $\left\vert \lambda
\zeta\right\vert \leq r\eta$ holds in $H$. In this case, $\left\Vert
\zeta\right\Vert \leq6\left\Vert \eta\right\Vert $.
\end{corollary}

\begin{proof}
Based on Lemma \ref{lemKad1}, we conclude that $\left\vert \zeta\right\vert
\leq\eta$ holds (see Subsection \ref{subsecUc}) in $H$ iff $\left\vert
\left\langle \zeta,t\right\rangle \right\vert \leq\left\langle \eta
,t\right\rangle $ for all $t\in X$. In particular, if $\left\vert
\lambda\right\vert \leq r$ for some real $\lambda$, then $\left\vert
\left\langle \lambda\zeta,t\right\rangle \right\vert =\left\vert
\lambda\right\vert \left\vert \left\langle \zeta,t\right\rangle \right\vert
\leq\left\vert \lambda\right\vert \left\langle \eta,t\right\rangle
\leq\left\langle r\eta,t\right\rangle $, $t\in X$, which means that
$\left\vert \lambda\zeta\right\vert \leq r\eta$. Moreover, using (\ref{ens}),
we obtain that
\[
\left\Vert \zeta\right\Vert \leq3\left\Vert \zeta\right\Vert _{e}%
=3\sup\left\vert \left\langle \zeta,X\right\rangle \right\vert \leq
3\sup\left\langle \eta,X\right\rangle =3\left\Vert \eta\right\Vert _{e}%
\leq6\left\Vert \eta\right\Vert ,
\]
that is, $\left\Vert \zeta\right\Vert \leq6\left\Vert \eta\right\Vert $.
\end{proof}

The closed subspace in $\mathcal{M}\left(  X\right)  $ of all atomic charges
on $X$ is denoted by $\ell^{1}\left(  X\right)  $. Thus $\mu\in\ell^{1}\left(
X\right)  $ iff $\mu=\sum_{t\in S}c_{t}\delta_{t}$ for a subset $S\subseteq X$
with $\sum_{t\in S}\left\vert c_{t}\right\vert =\left\Vert \mu\right\Vert
<\infty$. Note that $X=S\left(  \mathfrak{c}\right)  =\operatorname{ball}%
\overline{H}_{h}^{e}+\overline{e}$ (see Subsection \ref{subsecUc}). Thus, an
element of $X$ is written as $\overline{s}=\overline{s_{0}}+\overline{e}$ with
$s_{0}\in\operatorname{ball}H_{h}^{e}$. For the convenience we skip the bars
for the elements of $X$, and we just write $s=\overline{s_{0}}+\overline{e}\in
X$ instead of $\overline{s}$. In particular, $e=\overline{e}\in X$.

\begin{corollary}
\label{corKad1}The dual mapping
\[
\kappa^{\ast}:\mathcal{M}\left(  X\right)  \rightarrow\overline{H},\quad
\kappa^{\ast}\left(  \mu\right)  =\mu\cdot\kappa
\]
to the Kadison $\ast$-representation $\kappa:H\rightarrow C\left(  X\right)  $
is a positive, exact (order) quotient, linear $\ast$-mapping such that
\[
\kappa^{\ast}\left(  \ell^{1}\left(  X\right)  \right)  =\overline{H}%
,\quad\kappa^{\ast}\left(  \operatorname{ball}\mathcal{M}\left(  X\right)
\right)  =\operatorname{ball}\left(  \overline{H},\left\Vert \cdot\right\Vert
_{e}^{\ast}\right)  \quad\text{and\quad}\ker\left(  \kappa^{\ast}\right)
=H^{\perp},
\]
where $\left\Vert \cdot\right\Vert _{e}^{\ast}$ is the dual norm to
$\left\Vert \cdot\right\Vert _{e}$ on $\overline{H}$, and $H^{\perp}$ is the
polar of $\kappa\left(  H\right)  $ in $C\left(  X\right)  ^{\ast}$. In
particular, $\kappa^{\ast}\left(  \mathcal{P}\left(  X\right)  \right)
=\kappa^{\ast}\left(  \partial\mathcal{P}\left(  X\right)  \right)  =S\left(
\mathfrak{c}\right)  $.
\end{corollary}

\begin{proof}
Since $\kappa:H\rightarrow C\left(  X\right)  $ is an order isomorphism (see
Lemma \ref{lemKad1}) and it is isometry once $H$ is equipped with the order
$\ast$-norm $\left\Vert \cdot\right\Vert _{e}$, it follows that $\kappa^{\ast
}$ is an exact quotient mapping (see below Remark \ref{remEqX}) with
$\ker\left(  \kappa^{\ast}\right)  =H^{\perp}$. Note that
\[
\left\langle \zeta,\kappa^{\ast}\left(  \mu^{\ast}\right)  \right\rangle
=\left\langle \kappa\left(  \zeta\right)  ,\mu^{\ast}\right\rangle
=\left\langle \zeta\left(  \cdot\right)  ^{\ast},\mu\right\rangle ^{\ast
}=\left\langle \kappa\left(  \zeta^{\ast}\right)  ,\mu\right\rangle ^{\ast
}=\left\langle \zeta^{\ast},\kappa^{\ast}\left(  \mu\right)  \right\rangle
^{\ast}=\left\langle \zeta,\kappa^{\ast}\left(  \mu\right)  ^{\ast
}\right\rangle
\]
for all $\zeta\in H$, that is, $\kappa^{\ast}\left(  \mu^{\ast}\right)
=\kappa^{\ast}\left(  \mu\right)  ^{\ast}$ for all $\mu\in\mathcal{M}\left(
X\right)  $. It means that $\kappa^{\ast}$ is linear $\ast$-map.

Now take $\mu\in\mathcal{M}\left(  X\right)  _{+}$ and $\zeta\in\mathfrak{c}$.
By Lemma \ref{lemKad1}, $\kappa\left(  \zeta\right)  =\zeta\left(
\cdot\right)  \geq0$ in $C\left(  X\right)  $, and $\left\langle \zeta
,\kappa^{\ast}\left(  \mu\right)  \right\rangle =\left\langle \zeta\left(
\cdot\right)  ,\mu\right\rangle \geq0$, that is, $\left\langle \mathfrak{c}%
,\kappa^{\ast}\left(  \mu\right)  \right\rangle \geq0$. Hence $\kappa^{\ast
}\left(  \mu\right)  \in\mathbb{R}_{+}S\left(  \mathfrak{c}\right)  $ or
$\kappa^{\ast}\left(  \mu\right)  \in\overline{\mathfrak{c}}$ (see Subsection
\ref{subsecUc}). Thus $\kappa^{\ast}$ is a positive mapping in the sense of
$\kappa^{\ast}\left(  \mathcal{M}\left(  X\right)  _{+}\right)  \subseteq
\overline{\mathfrak{c}}$. If $\mu\in\mathcal{P}\left(  X\right)  $ then
$\left\langle e,\kappa^{\ast}\left(  \mu\right)  \right\rangle =\left\langle
1,\mu\right\rangle =1$ or $\kappa^{\ast}\left(  \mu\right)  \in S\left(
\mathfrak{c}\right)  $, that is, $\kappa^{\ast}\left(  \mathcal{P}\left(
X\right)  \right)  \subseteq S\left(  \mathfrak{c}\right)  $.

Finally, take $\mu=\sum_{t\in S}c_{t}\delta_{t}\in\ell^{1}\left(  X\right)  $
for a subset $S\subseteq X$ with $\sum_{t\in S}\left\vert c_{t}\right\vert
=\left\Vert \mu\right\Vert <\infty$. Since $\sum_{t\in S}\left\Vert
c_{t}t\right\Vert \leq\sqrt{2}\left\Vert \mu\right\Vert <\infty$, it follows
that $\overline{\eta}=\sum_{t\in S}c_{t}t$ defines an element of $\overline
{H}$ with $\left\Vert \overline{\eta}\right\Vert \leq\sqrt{2}\left\Vert
\mu\right\Vert $ and
\[
\left\langle \zeta,\kappa^{\ast}\left(  \mu\right)  \right\rangle
=\left\langle \zeta\left(  \cdot\right)  ,\mu\right\rangle =\sum_{t\in S}%
c_{t}\left\langle \zeta\left(  \cdot\right)  ,\delta_{t}\right\rangle
=\sum_{t\in S}c_{t}\zeta\left(  t\right)  =\sum_{t\in S}c_{t}\left\langle
\zeta,t\right\rangle =\left\langle \zeta,\overline{\eta}\right\rangle
\]
for all $\zeta\in H$. Hence
\begin{equation}
\kappa^{\ast}\left(  \sum_{t\in S}c_{t}\delta_{t}\right)  =\sum_{t\in S}%
c_{t}t, \label{Atom11}%
\end{equation}
which means that $\kappa^{\ast}\left(  \ell^{1}\left(  X\right)  \right)
=\overline{H}$. Recall that $\overline{H}$ is the linear span of $X$.
Moreover, $t=\kappa^{\ast}\left(  \delta_{t}\right)  $, $t\in S\left(
\mathfrak{c}\right)  $ by (\ref{Atom11}), that is, $S\left(  \mathfrak{c}%
\right)  \subseteq\kappa^{\ast}\left(  \partial\mathcal{P}\left(  X\right)
\right)  $. Whence $\kappa^{\ast}\left(  \mathcal{P}\left(  X\right)  \right)
=\kappa^{\ast}\left(  \partial\mathcal{P}\left(  X\right)  \right)  =S\left(
\mathfrak{c}\right)  $.
\end{proof}

\begin{remark}
\label{remEqX}Notice that $\operatorname{ball}\left\Vert \cdot\right\Vert
_{e}$ is given by the absolute polar $X^{\circ}$ of the state space $X$ with
respect to the duality $\left(  H,\overline{H}\right)  $, and
$\operatorname{ball}\left\Vert \cdot\right\Vert _{e}\sim\operatorname{ball}H$
by (\ref{ens}). It follows that $\operatorname{ball}\left\Vert \cdot
\right\Vert _{e}^{\ast}=\left(  \operatorname{ball}\left\Vert \cdot\right\Vert
_{e}\right)  ^{\circ}=X^{\circ\circ}=\operatorname{abc}\left(  X\right)  ^{-}%
$, where $\operatorname{abc}\left(  X\right)  $ is the absolutely convex hull
of $X$. In particular, $\operatorname{abc}\left(  X\right)  ^{-}%
=\operatorname{ball}\left\Vert \cdot\right\Vert _{e}^{\ast}\sim\left(
\operatorname{ball}H\right)  ^{\circ}=\operatorname{ball}\overline{H}$, which
means that $\left\Vert \cdot\right\Vert _{e}^{\ast}$ is equivalent to the norm
of $\overline{H}$.
\end{remark}

Further, notice that $X$ is identified with the subset $\partial
\mathcal{P}\left(  X\right)  =\left\{  \delta_{t}:t\in X\right\}
\subseteq\ell^{1}\left(  X\right)  $ along with the weak$^{\ast}$ continuous
mapping $X\rightarrow\mathcal{M}\left(  X\right)  $, $t\mapsto\delta_{t}$.
Notice that $\left\vert \left\langle \varphi,\delta_{t}\right\rangle
\right\vert =\left\vert \varphi\left(  t\right)  \right\vert $ for all
$\varphi\in C\left(  X\right)  $ and $t\in X$. Thus $\partial\mathcal{P}%
\left(  X\right)  $ is a $w^{\ast}$-compact subset of $\ell^{1}\left(
X\right)  $ being a homeomorphic copy of $X$. If $\delta_{s}=\delta_{t}$ over
$H$, then $s$ and $t$ are the same state of the cone $\mathfrak{c}$, that is,
$s=t$ in $X$. Based on Corollary \ref{corKad1}, we conclude that $\kappa
^{\ast}:\partial\mathcal{P}\left(  X\right)  \rightarrow X$ is a weak$^{\ast}$
continuous bijection of the compact spaces being the inverse of the mapping
$X\rightarrow\partial\mathcal{P}\left(  X\right)  $, $t\mapsto\delta_{t}$.

\begin{lemma}
\label{lemDL11}For each $\mu\in\mathcal{M}\left(  X\right)  $ there are points
$s,t\in X$, $c_{s},c_{t},c_{e}\in\mathbb{C}$ and $\nu\in H^{\perp}$ such that
\[
\mu=c_{s}\delta_{s}+c_{t}\delta_{t}+c_{e}\delta_{e}+\nu.
\]
If $\mu\in\mathcal{M}\left(  X\right)  _{h}$ then $\mu=c_{s}\delta_{s}%
+c_{e}\delta_{e}+\nu$ for some $s\in X$, $c_{s},c_{e}\in\mathbb{R}$ and
$\nu\in H^{\perp}\cap\mathcal{M}\left(  X\right)  _{h}$. If $\mu\in
\mathcal{P}\left(  X\right)  $ then $\mu=\delta_{s}+\nu$ for some $s\in X$ and
$\nu\in H^{\perp}\cap\mathcal{M}\left(  X\right)  _{h}$.
\end{lemma}

\begin{proof}
Put $\overline{\eta}=\kappa^{\ast}\left(  \mu\right)  $ and first assume that
$\overline{\eta}\in\overline{H}_{h}$. Taking into account that $\overline
{H}_{h}=\mathbb{R}_{+}S\left(  \mathfrak{c}\right)  -\mathbb{R}_{+}S\left(
\mathfrak{c}\right)  $, we deduce that $\overline{\eta}=c_{s}s-c_{t}t$ for
some $c_{s},c_{t}\in\mathbb{R}_{+}$ and $s,t\in S\left(  \mathfrak{c}\right)
$. It follows that $\overline{\eta}=\kappa^{\ast}\left(  c_{s}\delta_{s}%
-c_{t}\delta_{t}\right)  $ thanks to Corollary \ref{corKad1} (see
(\ref{Atom11})). Actually,
\[
\overline{\eta}=\overline{\eta_{0}}+r\overline{e}=\left\Vert \eta
_{0}\right\Vert \left(  \left\Vert \eta_{0}\right\Vert ^{-1}\overline{\eta
_{0}}+\overline{e}\right)  +\left(  r-\left\Vert \eta_{0}\right\Vert \right)
\overline{e}=\kappa^{\ast}\left(  \left\Vert \eta_{0}\right\Vert \delta
_{s}+\left(  r-\left\Vert \eta_{0}\right\Vert \right)  \delta_{e}\right)  ,
\]
where $s$ represents the point $\left\Vert \eta_{0}\right\Vert ^{-1}%
\overline{\eta_{0}}+\overline{e}$ from $X$. Thus $\mu=c_{s}\delta_{s}%
+c_{e}\delta_{e}+\nu$ for some $s\in X$, $c_{s},c_{e}\in\mathbb{R}$ and
$\nu\in H^{\perp}$. Taking into account that $\left\{  \mu,\delta_{s}%
,\delta_{e}\right\}  \subseteq\mathcal{M}\left(  X\right)  _{h}$, we conclude
that $\nu\in H^{\perp}\cap\mathcal{M}\left(  X\right)  _{h}$.

In the case of any $\overline{\eta}\in\overline{H}$ we have
\[
\overline{\eta}=\operatorname{Re}\overline{\eta}+i\operatorname{Im}%
\overline{\eta}=\kappa^{\ast}\left(  c_{s}\delta_{s}+c_{t}\delta_{t}%
+c_{e}\delta_{e}\right)
\]
for some $s,t\in X$ and $c_{s},c_{t},c_{e}\in\mathbb{C}$. Thus $\mu
=c_{s}\delta_{s}+c_{t}\delta_{t}+c_{e}\delta_{e}+\nu$ for some $\nu\in
H^{\perp}$. In the case of $\mu\in\mathcal{P}\left(  X\right)  $ we have
$\kappa^{\ast}\left(  \mu\right)  =s\in X$ by Corollary \ref{corKad1}, and
$\mu=\delta_{s}+\nu$ with $\nu\in H^{\perp}$ (see (\ref{Atom11})).
\end{proof}

Put $\widetilde{X}=\left(  \kappa^{\ast}\right)  ^{-1}\left(  X\right)  $ to
be a $w^{\ast}$-closed subset of $\mathcal{M}\left(  X\right)  $, which
contains $\partial\mathcal{P}\left(  X\right)  $. We say that $\widetilde{X}$
is \textit{the measured state space of the cone} $\mathfrak{c}$. Taking into
account that $\kappa^{\ast}$ is a linear $\ast$-map, we conclude that
$\widetilde{X}$ is a self-adjoint subset of $\mathcal{M}\left(  X\right)  $ in
the sense of $\widetilde{X}^{\ast}=\widetilde{X}$, and $\widetilde{X}\cap
H^{\perp}=\varnothing$. Thus $\widetilde{X}$ is a $w^{\ast}$-closed, convex,
$\ast$-subset of $\mathcal{M}\left(  X\right)  $ disjoint with $H^{\perp}$.

\begin{corollary}
\label{corDL1}The measured state space $\widetilde{X}$ of the unital cone
$\mathfrak{c}$ is the disjoint union of all $\delta_{s}+H^{\perp}$, that is,
$\widetilde{X}=\sqcup\left\{  \delta_{s}+H^{\perp}:s\in S\left(
\mathfrak{c}\right)  \right\}  $. In particular, $\mathcal{P}\left(  X\right)
=\widetilde{X}\cap\mathcal{M}\left(  X\right)  _{+}$.
\end{corollary}

\begin{proof}
If $\delta_{s}-\delta_{t}\in H^{\perp}$ for some $s,t\in X$ then $s=t$ as we
have just confirmed above. Therefore $\cup\left\{  \delta_{s}+H^{\perp}:s\in
S\left(  \mathfrak{c}\right)  \right\}  $ is a disjoint union, which is
$\widetilde{X}$. Moreover, $\mathcal{P}\left(  X\right)  \subseteq
\widetilde{X}\cap\mathcal{M}\left(  X\right)  _{+}$ thanks to Lemma
\ref{lemDL11}. Conversely, if $\mu=\delta_{s}+\nu\in\mathcal{M}\left(
X\right)  _{+}$ with $\nu\in H^{\perp}$, then $\int d\mu=\left\langle e\left(
\cdot\right)  ,\mu\right\rangle =\left\langle e\left(  \cdot\right)
,\delta_{s}\right\rangle +\left\langle e\left(  \cdot\right)  ,\nu
\right\rangle =e\left(  s\right)  =1$, for $e\left(  \cdot\right)  \in H$ and
$\left\langle e\left(  \cdot\right)  ,\nu\right\rangle =0$. Whence $\mu
\in\mathcal{P}\left(  X\right)  $.
\end{proof}

Finally, notice that $\operatorname{Re}\mu\in\widetilde{X}$ whenever $\mu
\in\widetilde{X}$. Indeed, by Corollary \ref{corDL1}, we have $\mu=\delta
_{s}+\nu$ for some $\nu\in H^{\perp}$. Then $\operatorname{Re}\mu=\delta
_{s}+\operatorname{Re}\nu$. But $H^{\perp}$ is a $\ast$-subspace of
$\mathcal{M}\left(  X\right)  $, therefore $\operatorname{Re}\nu\in H^{\perp}%
$, and $\operatorname{Re}\mu\in\widetilde{X}$. Note also that
$\operatorname{Im}\mu=\operatorname{Im}\nu$ being an element of $H^{\perp}$
stays out of $\widetilde{X}$. Similarly, in the general case the positive part
$\mu_{+}$ of a hermitian $\mu\in\widetilde{X}$ could stay out of
$\widetilde{X}$.

\subsection{Operator Hilbert system $\ell^{2}\left(  2\right)  $%
\label{subsecll2}}

Now consider the case of two-dimensional Hilbert $\ast$-space $\ell_{2}\left(
2\right)  $ (or $\mathbb{C}^{2}$) with its unit vector $e=\left(  1/\sqrt
{2},1/\sqrt{2}\right)  $, that is, $\ell_{2}\left(  2\right)  $ is $2$-spin
factor. Then $F=\left\{  f,e\right\}  $ with $f=\left(  1/\sqrt{2},-1/\sqrt
{2}\right)  $ is a hermitian Hilbert basis for $\ell_{2}\left(  2\right)  $
containing $e$. In particular, we have $\ell_{2}\left(  2\right)
^{e}=\mathbb{C}f$, and
\[
\ell_{2}\left(  2\right)  _{+}=\left\{  \lambda f+re:\lambda,r\in
\mathbb{R},\left\vert \lambda\right\vert \leq r\right\}
\]
is the unital cone $\mathfrak{c}$ of $2$-spin factor $\ell_{2}\left(
2\right)  $. The state space $S\left(  \ell_{2}\left(  2\right)  _{+}\right)
$ of $\ell_{2}\left(  2\right)  _{+}$ is the compact interval $\left\{
\lambda\overline{f}+\overline{e}:\lambda\in\mathbb{R},\left\vert
\lambda\right\vert \leq1\right\}  $ in $\mathbb{R}^{2}$ with $\partial
S\left(  \ell_{2}\left(  2\right)  _{+}\right)  =\left\{  \pm\overline
{f}+\overline{e}\right\}  $. Notice that $\partial S\left(  \ell_{2}\left(
2\right)  _{+}\right)  $ consists of the symmetric points (see Subsection
\ref{subsecUc}).

Since $\ell^{2}\left(  2\right)  =\mathbb{C}f\oplus\mathbb{C}e$, it follows
that every $\zeta\in M_{n}\left(  \ell^{2}\left(  2\right)  \right)  $ has the
following decomposition $\zeta=\left[  \zeta_{ij}\right]  _{i,j}=\left[
b_{ij}f+a_{ij}e\right]  _{i,j}=bf^{\oplus n}+ae^{\oplus n}$ for the unique
scalar matrices $b,a\in M_{n}$. In particular, $\zeta\in M_{n}\left(  \ell
^{2}\left(  2\right)  \right)  _{h}$ iff $b$ and $a$ are the hermitian scalar
matrices from $M_{n}$. Let us define the following hermitian quantum set
$M\left(  \ell^{2}\left(  2\right)  \right)  _{+}=\left(  M_{n}\left(
\ell^{2}\left(  2\right)  \right)  _{+}\right)  $ on $\ell^{2}\left(
2\right)  $ such that
\[
M_{n}\left(  \ell^{2}\left(  2\right)  \right)  _{+}=\left\{  bf^{\oplus
n}+ae^{\oplus n}:\left\vert b\right\vert \leq a\right\}  ,\quad n\in
\mathbb{N}\text{,}%
\]
where $\left\vert b\right\vert \leq a$ means (as above) that $a\geq0$ and
$-a\leq b\leq a$. One of the key results of \cite{Dohs} asserts that $\ell
^{2}\left(  2\right)  $ admits only one quantization. For the convenience of a
reader, we provide its independent proof below.

\begin{proposition}
\label{propl2U}The hermitian quantum set $M\left(  \ell^{2}\left(  2\right)
\right)  _{+}$ on $\ell^{2}\left(  2\right)  $ is a separable, unital, quantum
cone such that
\[
\min\ell^{2}\left(  2\right)  _{+}=\max\ell^{2}\left(  2\right)  _{+}=M\left(
\ell^{2}\left(  2\right)  \right)  _{+}.
\]
Moreover, $M\left(  \ell^{2}\left(  2\right)  \right)  _{+}$ has the
self-duality property in the sense of
\[
M\left(  \ell^{2}\left(  2\right)  \right)  _{+}^{\boxdot}=M\left(
\overline{\ell^{2}\left(  2\right)  }\right)  _{+}%
\]
with respect to the dual $\ast$-pair $\left(  \ell^{2}\left(  2\right)
,\overline{\ell^{2}\left(  2\right)  }\right)  $ of the Hilbert $\ast$-space
$\ell^{2}\left(  2\right)  $.
\end{proposition}

\begin{proof}
First notice that (see Subsection \ref{subsecUc})
\[
\min\ell^{2}\left(  2\right)  _{+}=S\left(  \ell_{2}\left(  2\right)
_{+}\right)  ^{\boxdot}=\partial S\left(  \ell_{2}\left(  2\right)
_{+}\right)  ^{\boxdot}=\left\{  \pm\overline{f}+\overline{e}\right\}
^{\boxdot}.
\]
Take $\zeta\in M_{n}\left(  \ell^{2}\left(  2\right)  \right)  _{h}\cap
\min\ell^{2}\left(  2\right)  _{+}$ with its expansion $\zeta=bf^{\oplus
n}+ae^{\oplus n}$. Then
\[
\pm b+a=\left\langle \left\langle bf^{\oplus n}+ae^{\oplus n},\pm\overline
{f}+\overline{e}\right\rangle \right\rangle =\left\langle \left\langle
\zeta,\partial S\left(  \ell_{2}\left(  2\right)  _{+}\right)  \right\rangle
\right\rangle \geq0,
\]
which means that $\left\vert b\right\vert \leq a$ or $\zeta\in M_{n}\left(
\ell^{2}\left(  2\right)  \right)  _{+}$. Hence $\min\ell^{2}\left(  2\right)
_{+}=M\left(  \ell^{2}\left(  2\right)  \right)  _{+}$ and $M\left(  \ell
^{2}\left(  2\right)  \right)  _{+}$ turns out to be a separable, unital,
quantum cone.

Further, if $\zeta=bf^{\oplus n}+ae^{\oplus n}\in M_{n}\left(  \ell^{2}\left(
2\right)  \right)  _{+}$ with $\left\vert b\right\vert \leq a$, then
\begin{align*}
\zeta &  =2^{-1}\left(  a-b\right)  \left(  -f+e\right)  ^{\oplus n}%
+2^{-1}\left(  a+b\right)  \left(  f+e\right)  ^{\oplus n}\\
&  =2^{-1}\left(  a-b\right)  ^{1/2}\left(  -f+e\right)  ^{\oplus n}\left(
a-b\right)  ^{1/2}+2^{-1}\left(  a+b\right)  ^{1/2}\left(  f+e\right)
^{\oplus n}\left(  a+b\right)  ^{1/2}.
\end{align*}
Taking into account that $\pm f+e\in\ell^{2}\left(  2\right)  _{+}$, we deduce
that $\zeta\in\ell^{2}\left(  2\right)  _{+}^{c}$, where $\ell^{2}\left(
2\right)  _{+}^{c}$ is the quantum cone in $M\left(  \ell^{2}\left(  2\right)
\right)  $ generated by the unital cone $\ell^{2}\left(  2\right)  _{+}$.
Thus
\[
M\left(  \ell^{2}\left(  2\right)  \right)  _{+}\subseteq\ell^{2}\left(
2\right)  _{+}^{c}\subseteq\max\ell^{2}\left(  2\right)  _{+}\subseteq\min
\ell^{2}\left(  2\right)  _{+},
\]
that is, the equalities for the quantum cones hold.

Finally, let us prove the self-duality property of the quantum cone $M\left(
\ell^{2}\left(  2\right)  \right)  _{+}$. Take $\zeta=bf^{\oplus n}+ae^{\oplus
n}\in M_{n}\left(  \ell^{2}\left(  2\right)  \right)  _{+}$ with $\left\vert
b\right\vert \leq a$, and $\eta=\beta f^{\oplus m}+\alpha e^{\oplus m}\in
M_{m}\left(  \ell^{2}\left(  2\right)  \right)  _{+}$ with $\left\vert
\beta\right\vert \leq\alpha$. Notice that the conditions $\left\vert
b\right\vert \leq a$ and $\left\vert \beta\right\vert \leq\alpha$ are in turn
equivalent to the positivity conditions
\[
c=\left[
\begin{array}
[c]{cc}%
a & b\\
b & a
\end{array}
\right]  \geq0\text{ in }M_{2n}\text{, \quad and \quad}\gamma=\left[
\begin{array}
[c]{cc}%
\alpha & \beta\\
\beta & \alpha
\end{array}
\right]  \geq0\text{ in }M_{2m}\text{,}%
\]
respectively. Using their tensor Schur product, we obtain that
\[
\left[
\begin{array}
[c]{cc}%
a\otimes\alpha & b\otimes\beta\\
b\otimes\beta & a\otimes\alpha
\end{array}
\right]  \geq0\text{ in }M_{n+m}\text{.}%
\]
Indeed, one needs to consider the canonical projection $p=p_{1}\oplus
0\oplus0\oplus p_{4}$ over $\left(  \mathbb{C}^{n}\oplus\mathbb{C}^{n}\right)
\otimes\left(  \mathbb{C}^{m}\oplus\mathbb{C}^{m}\right)  $ onto the first and
last summands of $\mathbb{C}^{n}\otimes\mathbb{C}^{m}$, and use the positivity
of the matrix $p\left(  c\otimes\gamma\right)  p$. In particular, we have
$\left\vert b\otimes\beta\right\vert \leq a\otimes\alpha$. It follows that
$\left\langle \left\langle \zeta,\overline{\eta}\right\rangle \right\rangle
=b\otimes\beta+a\otimes\alpha\geq0$, that is, $\overline{\eta}\in M\left(
\ell^{2}\left(  2\right)  \right)  _{+}^{\boxdot}$. Thus $M\left(
\overline{\ell^{2}\left(  2\right)  }\right)  _{+}\subseteq M\left(  \ell
^{2}\left(  2\right)  \right)  _{+}^{\boxdot}$ and the quantum polar $M\left(
\ell^{2}\left(  2\right)  \right)  _{+}^{\boxdot}$ turns out to be a
separated, unital, quantum cone, that is, it is a quantization of
$\overline{\ell^{2}\left(  2\right)  }_{+}$. Using again the uniqueness
property just proven above for the unital cone $\overline{\ell^{2}\left(
2\right)  }_{+}$, we conclude that $M\left(  \overline{\ell^{2}\left(
2\right)  }\right)  _{+}=M\left(  \ell^{2}\left(  2\right)  \right)
_{+}^{\boxdot}$.
\end{proof}

The matricial state space $\mathcal{S}\left(  M\left(  \ell^{2}\left(
2\right)  \right)  _{+}\right)  $ (see Subsection \ref{subsecUQC}) of the
quantum cone $M\left(  \overline{\ell^{2}\left(  2\right)  }\right)  _{+}$ can
also be described directly.

\begin{corollary}
\label{corll2o}The equality $\mathcal{S}\left(  M\left(  \ell^{2}\left(
2\right)  \right)  _{+}\right)  =\overline{M\left(  \ell^{2}\left(  2\right)
\right)  _{h}^{e}\cap\operatorname{ball}\left\Vert \cdot\right\Vert _{o}%
}+\overline{\mathfrak{e}}$ holds, where $\left\Vert \zeta\right\Vert
_{o}=\left\Vert \left\langle \left\langle \zeta,\overline{\zeta}\right\rangle
\right\rangle \right\Vert ^{1/2}$, $\zeta\in M\left(  \ell^{2}\left(
2\right)  \right)  $ is the operator space norm of the operator Hilbert space
$\ell^{2}\left(  2\right)  $.
\end{corollary}

\begin{proof}
Using Proposition \ref{propl2U}, we deduce that
\[
\mathcal{S}\left(  M\left(  \ell^{2}\left(  2\right)  \right)  _{+}\right)
=M\left(  \ell^{2}\left(  2\right)  \right)  _{+}^{\boxdot}\cap M\left(
\ell^{2}\left(  2\right)  \right)  _{e}=M\left(  \overline{\ell^{2}\left(
2\right)  }\right)  _{+}\cap M\left(  \overline{\ell^{2}\left(  2\right)
}\right)  _{e}%
\]
Thus, we have $\overline{\eta}=\beta\overline{f}^{\oplus m}+\alpha\overline
{e}^{\oplus m}\in\mathcal{S}\left(  M\left(  \ell^{2}\left(  2\right)
\right)  _{+}\right)  $ iff $\left\vert \beta\right\vert \leq\alpha
=\left\langle \left\langle e,\overline{\eta}\right\rangle \right\rangle =I$.
The latter in turn is equivalent to $\left\Vert \beta\overline{f}^{\oplus
m}\right\Vert _{o}=\left\Vert \beta\otimes\beta\right\Vert ^{1/2}=\left\Vert
\beta\right\Vert \leq1$.
\end{proof}

In particular, the quantum order $\ast$-norm $\left\Vert \cdot\right\Vert
_{e}$ of operator Hilbert system $\ell^{2}\left(  2\right)  $ given by the
absolute quantum polar $\mathcal{S}\left(  M\left(  \ell^{2}\left(  2\right)
\right)  _{+}\right)  ^{\odot}$ (see Subsection \ref{subsecQD}) is equivalent
to $\left\Vert \cdot\right\Vert _{o}$. Notice also that the min-topology of
$M\left(  \ell^{2}\left(  2\right)  \right)  $ of the unital cone $\ell
^{2}\left(  2\right)  _{+}$ is given by the absolute quantum polar $S\left(
\ell^{2}\left(  2\right)  _{+}\right)  ^{\odot}$ of the state space $S\left(
\ell^{2}\left(  2\right)  _{+}\right)  $. In particular, for every
$\zeta=bf^{\oplus n}+ae^{\oplus n}\in M_{n}\left(  \ell^{2}\left(  2\right)
\right)  $, we have
\begin{align*}
\left\Vert \zeta\right\Vert _{\min}  &  =\sup\left\Vert \left\langle
\left\langle \zeta,S\left(  \ell^{2}\left(  2\right)  _{+}\right)
\right\rangle \right\rangle \right\Vert =\sup\left\Vert \left\langle
\left\langle \zeta,\partial S\left(  \ell^{2}\left(  2\right)  _{+}\right)
\right\rangle \right\rangle \right\Vert =\max\left\Vert \left\langle
\left\langle \zeta,\pm\overline{f}+\overline{e}\right\rangle \right\rangle
\right\Vert \\
&  =\max\left\Vert a\pm b\right\Vert ,
\end{align*}
that is, $\left\Vert bf^{\oplus n}+ae^{\oplus n}\right\Vert _{\min}%
=\max\left\{  \left\Vert a-b\right\Vert ,\left\Vert a+b\right\Vert \right\}
$, $n\in\mathbb{N}$.

\subsection{Nuclear morphisms of spin factors\label{subsecPM11}}

Now let $\left(  H,e\right)  $ and $\left(  K,v\right)  $ be spin factors (or
function Hilbert systems) with their unital cones $\mathfrak{c}$ and
$\mathfrak{k}$, respectively, and let $G$ be a hermitian Hilbert basis for
$K$, which contains $v$.

\begin{definition}
\label{defHsH}A bounded family $h=\left\{  h_{g}:g\in G\right\}  \subseteq
H_{h}$ is said to be \textit{a }$K$\textit{-support }(or $K$-\textit{frame}%
)\textit{ in} $\left(  H,e\right)  $ if
\[
h_{v}\in\mathfrak{c}\quad\text{and\quad}\sum_{g\neq v}\left(  \zeta
,h_{g}\right)  ^{2}\leq\left(  \zeta,h_{v}\right)  ^{2}\quad\text{for
all\quad}\zeta\in\mathfrak{c}.
\]
If $\left\{  h_{g}:g\neq v\right\}  \subseteq H_{h}^{u}$ and $\left(
h_{v},e\right)  =1$, then we say that $h$ is \textit{a unital }$K$%
-\textit{support. }If additionally $\sum_{g}\left\Vert h_{g}\right\Vert
^{p}<\infty$ holds, then we say that $h$ is \textit{of type }$p$, where
$p=1,2$.
\end{definition}

Notice $h_{g}=h_{g}^{e}+r_{g}e$ with $h_{g}^{e}\in H_{h}^{e}$, $r_{g}%
\in\mathbb{R}$, and $h_{v}=h_{v}^{e}+r_{v}e\in\mathfrak{c}$ with $r_{v}\geq0$
and $\left\Vert h_{v}^{e}\right\Vert \leq r_{v}$. Since the cones
$\mathfrak{c}$ and $\overline{\mathfrak{c}}$ are in the canonical duality, we
deduce that $\left(  \mathfrak{c},h_{v}\right)  =\left\langle \mathfrak{c}%
,\overline{h_{v}}\right\rangle \geq0$ (see Subsection \ref{subsecUc}). Note
also that $\sum_{g\neq v}r_{g}^{2}=\sum_{g\neq v}\left(  e,h_{g}\right)
^{2}\leq\left(  e,h_{v}\right)  ^{2}=r_{v}^{2}$, for $e\in\mathfrak{c}$. Thus,
$h$ is a unital $H$-support iff $r_{v}=1$ and $r_{g}=0$ for all $g\neq v$ (see
Definition \ref{defHsH}).

\begin{remark}
\label{remUHS}Let $h=\left\{  h_{g}:g\in G\right\}  \subseteq H_{h}$ be a
bounded family with $h_{v}\in\operatorname{ball}H_{h}^{e}+e$ and $h_{g}\perp
e$, $g\neq v$. Then $h$ is a unital $H$-support iff
\[
\sum_{g\neq v}\left(  \zeta_{0},h_{g}\right)  ^{2}\leq\left(  \left(
\zeta_{0},h_{v}\right)  +\left\Vert \zeta_{0}\right\Vert \right)  ^{2}%
\quad\text{for all }\quad\zeta_{0}\in H_{h}^{e}.
\]
Indeed, since $\zeta=\zeta_{0}+\left\Vert \zeta_{0}\right\Vert v\in
\mathfrak{c}$ for every $\zeta_{0}\in H_{h}^{e}$, it follows that $\sum_{g\neq
v}\left(  \zeta_{0},h_{g}\right)  ^{2}=\sum_{g\neq v}\left(  \zeta
,h_{g}\right)  ^{2}\leq\left(  \zeta,h_{v}\right)  ^{2}=\left(  \left(
\zeta_{0},h_{v}\right)  +\left\Vert \zeta_{0}\right\Vert \right)  ^{2}$. Note
also that $\left(  \zeta_{0},h_{v}\right)  =0$ whenever $h_{v}=e$.
\end{remark}

A $K$-support $h$ in $H$ defines the following linear operator
\[
T_{h}:H\rightarrow K,\quad T_{h}\zeta=\sum_{g}\left(  \zeta,h_{g}\right)  g,
\]
which is positive in the sense of $T_{h}\left(  \mathfrak{c}\right)
\subseteq\mathfrak{k}$. In particular, $T_{h}$ is a linear $\ast$-map. Note
that $\left\vert \left(  T_{h}\zeta,v\right)  \right\vert =\left\vert \left(
\zeta,h_{v}\right)  \right\vert \leq\sup\left\Vert h\right\Vert $ for all
$\zeta\in\operatorname{ball}H$. It follows that
\begin{align*}
\left\Vert T_{h}\zeta\right\Vert  &  \leq\left\Vert T_{h}\zeta_{0}\right\Vert
+\left\vert \left(  \zeta,e\right)  \right\vert \left\Vert T_{h}e\right\Vert
\leq\left\Vert T_{h}\zeta_{0}\right\Vert +\left\Vert T_{h}e\right\Vert
\leq\left\Vert T_{h}\left(  \zeta_{0}+e\right)  \right\Vert +2\left\Vert
T_{h}e\right\Vert \\
&  \leq\sqrt{2}\left(  T_{h}\left(  \zeta_{0}+e\right)  ,v\right)  +2\sqrt
{2}\left(  T_{h}e,v\right)  =\sqrt{2}\left(  T_{h}\left(  \zeta_{0}+3e\right)
,v\right)  \leq4\sqrt{2}\sup\left\Vert h\right\Vert
\end{align*}
for all $\zeta=\zeta_{0}+\left(  \zeta,e\right)  e\in\operatorname{ball}H_{h}%
$. For $\zeta\in\operatorname{ball}H$ we derive that $\left\Vert T_{h}%
\zeta\right\Vert \leq\left\Vert T_{h}\operatorname{Re}\zeta\right\Vert
+\left\Vert T_{h}\operatorname{Im}\zeta\right\Vert \leq8\sqrt{2}\sup\left\Vert
h\right\Vert $, that is, $T_{h}\in\mathcal{B}\left(  H,K\right)  $ with
$\left\Vert T_{h}\right\Vert \leq8\sqrt{2}\sup\left\Vert h\right\Vert $.

\begin{remark}
\label{remHSop}Let $h$ be a $K$-support in $H$. Then $T_{h}\in\mathcal{B}%
^{2}\left(  H,K\right)  $ iff $h$ is of type $2$. Indeed, take a Hilbert basis
$F$ for $H$. Since $T_{h}\zeta=\sum_{g}\left(  \zeta,h_{g}\right)  g$,
$\zeta\in H$, we deduce that%
\[
\sum_{g}\left\Vert h_{g}\right\Vert ^{2}=\sum_{g}\sum_{f}\left\vert \left(
h_{g},f\right)  \right\vert ^{2}=\sum_{f}\sum_{g}\left\vert \left(
f,h_{g}\right)  \right\vert ^{2}=\sum_{f}\left\Vert Tf\right\Vert
^{2}=\left\Vert T\right\Vert _{2}^{2}.
\]
If $h$ is of type $1$ then $T_{h}\in\mathcal{B}^{1}\left(  H,K\right)  $,
$\left\Vert T\right\Vert _{1}\leq\sum_{g}\left\Vert g\right\Vert \left\Vert
h_{g}\right\Vert \leq\sum_{g}\left\Vert h_{g}\right\Vert <\infty$.
\end{remark}

The following assertion describes all positive maps between spin factors in
terms of the (unital) supports.

\begin{proposition}
\label{propKom1}If $T:\left(  H,e\right)  \rightarrow\left(  K,v\right)  $ is
a (unital) positive mapping then $T=T_{h}$ for a certain (unital) $K$-support
$h$ in $H$. Moreover, every separable morphism of spin factors is a nuclear operator.
\end{proposition}

\begin{proof}
The fact that a positive map $T$ is given by a $K$-support $h$ was shown in
\cite{Dohs}.

Now assume that $T$ is a separable morphism, that $T=\sum_{k}\zeta_{k}%
\odot\overline{\eta_{k}}$ for some $\left\{  \zeta_{k}\right\}  \subseteq
\mathfrak{k}$ and positive functionals $\left\{  \overline{\eta_{k}}\right\}
$ on $H$ (see Section \ref{Sec1}). Prove that $\sum_{k}\left\Vert \zeta
_{k}\right\Vert \left\Vert \overline{\eta_{k}}\right\Vert <\infty$. First, we
can assume that $\left\{  \overline{\eta_{k}}\right\}  \subseteq S\left(
\mathfrak{c}\right)  $. Indeed, since $\eta_{k}=\eta_{k0}+\varepsilon_{k}e$,
$\left\{  \eta_{k0}\right\}  \subseteq H_{h}^{e}$, $\left\Vert \eta
_{k0}\right\Vert \leq\varepsilon_{k}$, $k\in\mathbb{N}$, it follows that
$\left\{  \varepsilon_{k}^{-1}\eta_{k0}\right\}  \subseteq\operatorname{ball}%
H_{h}^{e}$ and $s_{k}=\overline{\varepsilon_{k}^{-1}\eta_{k0}}+\overline{e}$,
$k\in\mathbb{N}$ are the states of the cone $\mathfrak{c}$. Then $T=\sum
_{k}\varepsilon_{k}\zeta_{k}\odot s_{k}$ with positive $\left\{
\varepsilon_{k}\zeta_{k}\right\}  \subseteq\mathfrak{c}$ and $\left\{
s_{k}\right\}  \subseteq S\left(  \mathfrak{c}\right)  $.

Thus $T=\sum_{k}\zeta_{k}\odot\overline{\eta_{k}}$ for some $\left\{
\zeta_{k}\right\}  \subseteq\mathfrak{k}$ and $\left\{  \overline{\eta_{k}%
}\right\}  \subseteq S\left(  \mathfrak{c}\right)  $. Then $Te=\sum_{k}\left(
e,\eta_{k}\right)  \zeta_{k}=\sum_{k}\zeta_{k}$, that is, $\left\{  \zeta
_{k}\right\}  $ is a summable family in $\mathfrak{k}$. By Lemma \ref{lemASP},
the family $\left\{  \zeta_{k}\right\}  $ is absolutely summable. In
particular, we have $\sum_{k}\left\Vert \zeta_{k}\right\Vert \left\Vert
\overline{\eta_{k}}\right\Vert \leq\sqrt{2}\sum_{k}\left\Vert \zeta
_{k}\right\Vert <\infty$. Whence $T$ is a nuclear operator.
\end{proof}

One can choose a hermitian Hilbert basis $F$ in $H$ (instead of $K$)
containing the unit $e$ to find out a representation of a positive map
$T:\left(  H,e\right)  \rightarrow\left(  K,v\right)  $. Namely, if
$\zeta=\sum_{f}\left(  \zeta,f\right)  f\in H$, then $T\zeta=\sum_{f\neq
e}\left(  \zeta,f\right)  y_{f}+\left(  \zeta,e\right)  w$ with $y_{f}=Tf\in
K_{h}$ and $w\in\mathfrak{k}$ (which is $v$ in the unital case). Thus
\begin{equation}
T=\sum_{f\neq e}y_{f}\odot\overline{f}+w\odot\overline{e}\text{,\quad
}\left\vert \sum_{f\neq e}\lambda_{f}y_{f}\right\vert \leq w\text{ whenever
}\left\{  \lambda_{f}\right\}  \subseteq\mathbb{R}\text{, }\sum_{f\neq
e}\lambda_{f}^{2}\leq1. \label{Tpos}%
\end{equation}
In the case of $H=\ell^{2}\left(  2\right)  $ with its hermitian basis
$F=\left\{  f,e\right\}  $ (see Subsection \ref{subsecll2}), a positive map
$T:\left(  H,e\right)  \rightarrow\left(  K,v\right)  $ has the following key property.

\begin{proposition}
\label{propll2K}Let $\left(  K,v\right)  $ be a spin factor, and let
$T:\ell^{2}\left(  2\right)  \rightarrow K$ be a linear $\ast$-map. Then $T$
is positive iff $T=y\odot\overline{f}+w\odot\overline{e}$ for some $y\in
K_{h}$, $w\in\mathfrak{k}$ with $\left\vert y\right\vert \leq w$. In this
case, $T:\ell^{2}\left(  2\right)  \rightarrow\left(  K,\max\mathfrak{k}%
\right)  $ is matrix positive.
\end{proposition}

\begin{proof}
Put $y=T\left(  f\right)  $ and $w=T\left(  e\right)  $. If $\zeta\in\ell
^{2}\left(  2\right)  $ then $T\zeta=\left(  \zeta,f\right)  y+\left(
\zeta,e\right)  w$, that is, $T=y\odot\overline{f}+w\odot\overline{e}$. Taking
into account that $e\pm f\in\ell^{2}\left(  2\right)  _{+}$, we conclude that
$w\pm y=T\left(  e\pm f\right)  \geq0$ in $K$, that is, $\left\vert
y\right\vert \leq w$ holds whenever $T$ is positive.

Conversely, assume that $\left\vert y\right\vert \leq w$ holds in $K$. If
$\zeta\in\ell^{2}\left(  2\right)  _{+}$ then $\zeta=\lambda f+re$ with
$\lambda,r\in\mathbb{R}$ and $\left\vert \lambda\right\vert \leq r$. By
Corollary \ref{coryz}, we deduce that $\left\vert \lambda y\right\vert \leq
rw$ holds in $K$ too. It follows that $T\zeta=\lambda y+rw\geq0$ in $K$, that
is, $T$ is positive.

Finally, prove that a positive map $T$ defines a matrix positive map
$T:\ell^{2}\left(  2\right)  \rightarrow\left(  K,\max\mathfrak{k}\right)  $.
Indeed, taking into account $T\left(  \ell^{2}\left(  2\right)  _{+}\right)
\subseteq\mathfrak{k}$, we deduce the inclusion $T^{\left(  \infty\right)
}\left(  \ell^{2}\left(  2\right)  _{+}^{c}\right)  \subseteq\mathfrak{k}^{c}$
for the quantum cones generated by $\ell^{2}\left(  2\right)  _{+}$ and
$\mathfrak{k}$ (see Subsection \ref{subsecUQC}), respectively. But $\max
\ell^{2}\left(  2\right)  _{+}$ is the $\mathfrak{s}\left(  \ell^{2}\left(
2\right)  ,\overline{\ell^{2}\left(  2\right)  }\right)  $-closure of
$\ell^{2}\left(  2\right)  _{+}^{c}$, whereas $\max\mathfrak{k=k}%
^{\boxdot\boxdot}$ turns out to be the $\mathfrak{s}\left(  K,\overline
{K}\right)  $-closure of $\mathfrak{k}^{c}$ (see Theorem \ref{t1}). Using
Proposition \ref{propl2U} and Corollary \ref{corconj1}, we derive that
\begin{align*}
T^{\left(  \infty\right)  }\left(  M\left(  \ell^{2}\left(  2\right)  \right)
_{+}\right)   &  =T^{\left(  \infty\right)  }\left(  \max\ell^{2}\left(
2\right)  _{+}\right)  =T^{\left(  \infty\right)  }\left(  \left(  \ell
^{2}\left(  2\right)  _{+}^{c}\right)  ^{-}\right) \\
&  \subseteq T^{\left(  \infty\right)  }\left(  \ell^{2}\left(  2\right)
_{+}^{c}\right)  ^{-}\subseteq\left(  \mathfrak{k}^{c}\right)  ^{-}%
=\max\mathfrak{k}\text{,}%
\end{align*}
that is, $T:\ell^{2}\left(  2\right)  \rightarrow\left(  K,\max\mathfrak{k}%
\right)  $ is matrix positive.
\end{proof}

In particular, $T:\left(  \ell^{2}\left(  2\right)  ,e\right)  \rightarrow
\left(  K,v\right)  $ is a unital, positive map iff $T=y\odot\overline
{f}+v\odot\overline{e}$ with $\left\vert y\right\vert \leq v$, which in turn
is a nuclear morphism in the following sense.

\begin{definition}
\label{defNuc1}A linear operator $T:\left(  H,e\right)  \rightarrow\left(
K,v\right)  $ between spin factors is said to be a nuclear morphism if
\[
T=\sum_{f\in\Omega}y_{f}\odot\overline{f}+v\odot\overline{e}%
\]
for some $\Omega\subseteq H_{h}^{e}$, $\left\Vert \Omega\right\Vert =1$,
$\left\{  y_{f}:f\in\Omega\right\}  \subseteq K_{h}$ with $\left\vert
y_{f}\right\vert \leq v_{f}$ and $\sum_{f}v_{f}=v$.
\end{definition}

Notice that $Te=\sum_{f\in\Omega}\left(  e,f\right)  y_{f}+\left(  e,e\right)
v=v$, that is, $T$ is a unital, linear $\ast$-map. Based on Corollary
\ref{coryz} and Lemma \ref{lemASP}, we obtain that $\sum_{f\in\Omega
}\left\Vert y_{f}\right\Vert \left\Vert \overline{f}\right\Vert \leq
6\sum_{f\in\Omega}\left\Vert v_{f}\right\Vert <\infty$. It follows that $T$ is
a nuclear operator, that is, $T\in\mathcal{B}^{1}\left(  H,K\right)  $. Since
$\left\vert \sum_{f\neq e}\lambda_{f}y_{f}\right\vert \leq\sum_{f\neq e}%
v_{f}=v$ (see Corollary \ref{coryz}) holds for every $\left\{  \lambda
_{f}\right\}  \subseteq\operatorname{ball}\mathbb{R}$, it follows that $T$ is
positive (see (\ref{Tpos})). By Proposition \ref{propKom1}, $T$ is given by a
unital $K$-support $h$ in $H$.

\begin{lemma}
\label{lemNuc1}Let $T:\left(  H,e\right)  \rightarrow\left(  K,v\right)  $ be
a unital, linear $\ast$-map, and let $G$ be a hermitian Hilbert basis for $K$
containing $v$. Then $T$ is a nuclear morphism if and only if its unital
$K$-support is given by a family $h=\left\{  h_{g}:g\in G\right\}  $ such that
$h_{g}=\sum_{f\in\Omega}\left(  g,y_{f}\right)  f$, $g\neq v$ and $h_{v}%
=\sum_{f\in\Omega}\left(  v,y_{f}\right)  f+e$ for some $\Omega\subseteq
H_{h}^{e}$, $\left\Vert \Omega\right\Vert =1$, $\left\{  y_{f}:f\in
\Omega\right\}  \subseteq K_{h}$ with $\left\vert y_{f}\right\vert \leq v_{f}$
and $\sum_{f}v_{f}=v$.
\end{lemma}

\begin{proof}
Based on Proposition \ref{propKom1}, one needs to calculate the unital
$K$-support of a nuclear morphism $T$. Namely, using Definition \ref{defNuc1},
we have
\begin{align*}
\left(  T\zeta,g\right)   &  =\sum_{f\in\Omega}\left(  \zeta,f\right)  \left(
y_{f},g\right)  +\left(  \zeta,e\right)  \left(  v_{f},g\right)  =\left(
\zeta,\sum_{f\in\Omega}\left(  g,y_{f}\right)  f+\left(  g,v_{f}\right)
e\right) \\
&  =\left(  \zeta,\sum_{f\in\Omega}\left(  g,y_{f}\right)  f+\left(
g,v\right)  e\right)  ,
\end{align*}
which means that $h_{g}=\sum_{f\in\Omega}\left(  g,y_{f}\right)  f+\left(
g,v\right)  e$. If $g\neq v$ then $h_{g}=\sum_{f\in\Omega}\left(
g,y_{f}\right)  f$, whereas $h_{v}=\sum_{f\in\Omega}\left(  v,y_{f}\right)
f+e$.
\end{proof}

\begin{remark}
Let us notify that the direct verification that the family $h$ from Lemma
\ref{lemNuc1} is a unital $K$-support of a unital, linear $\ast$-map is not so
straightforward. Every unital, positive map $T:\ell^{2}\left(  2\right)
\rightarrow K$ is a nuclear morphism thanks to Proposition \ref{propll2K}.
\end{remark}

A simple example of a nuclear morphism is given by the one-rank operator
$T=v\odot\overline{e}$, whose support is given by $h_{g}=0$, $g\neq v$ and
$h_{v}=e$. In this case, $T$ is called \textit{a trivial nuclear morphism}.

\begin{lemma}
\label{lemNuc12}Let $T:\ell^{2}\left(  m+1\right)  \rightarrow\left(
K,v\right)  $, $T=\sum_{k=1}^{m}y_{k}\odot\overline{f_{k}}+v\odot\overline{e}$
be a unital, positive map. Then $T=mN-\left(  m-1\right)  \left(
v\odot\overline{e}\right)  $ is a linear combination of the nuclear morphisms
$N$ and $v\odot\overline{e}$.
\end{lemma}

\begin{proof}
By assumption, we have $T=\sum_{k=1}^{m}y_{k}\odot\overline{f_{k}}%
+v\odot\overline{e}$, where $F=\left\{  f_{k},e:1\leq k\leq m\right\}  $ is a
hermitian basis for $\ell^{2}\left(  m+1\right)  $, and $\left\{
y_{k}\right\}  \subseteq K_{h}$ with the property that $\left\vert \sum
_{k}\lambda_{k}y_{k}\right\vert \leq v$, $\left\{  \lambda_{k}\right\}
\subseteq\mathbb{R}$, $\sum_{k}\lambda_{k}^{2}\leq1$ (see (\ref{Tpos})). Since
$\left\vert y_{k}\right\vert \leq v$, it follows that $\left\vert m^{-1}%
y_{k}\right\vert \leq v_{k}$\ (see Corollary \ref{coryz}) with $v_{k}=m^{-1}v$
and $\sum_{k}v_{k}=v$. By Definition \ref{defNuc1}, $N=\sum_{k}m^{-1}%
y_{k}\odot\overline{f_{k}}+v\odot\overline{e}$ is a nuclear morphism. It
remains to notice that $mN=T+\left(  m-1\right)  v\odot\overline{e}$.
\end{proof}

In the general case, a unital positive morphism $T=\sum_{n\geq1}y_{n}%
\odot\overline{f_{n}}+v\odot\overline{e}$ given by a countable family
$\left\{  y_{n}\right\}  \subseteq K_{h}$ (see (\ref{Tpos})) can be converted
into a nuclear one $N=\sum_{n\geq1}2^{-n}y_{n}\odot\overline{f_{n}}%
+v\odot\overline{e}$, for $\left\vert 2^{-n}y_{n}\right\vert \leq2^{-n}%
v=v_{n}$ with $\sum v_{n}=v$.

\begin{remark}
\label{remIndex}The index set $\Omega$ from $H_{h}^{e}$ in Definition
\ref{defNuc1} can be replaced by a subset of $\partial S\left(  \mathfrak{c}%
\right)  $. Namely, notice that $\overline{\Omega}+\overline{e}\subseteq
\partial S\left(  \mathfrak{c}\right)  $ and $f=s_{0}$ whenever $s=\overline
{f}+\overline{e}$, $f\in\Omega$. Hence a nuclear morphism can be written in
the form
\[
T=\sum_{s\in\Omega}y_{s}\odot\overline{s_{0}}+v\odot\overline{e}\text{ \quad
with \quad}\Omega\subseteq\partial S\left(  \mathfrak{c}\right)  \text{,
\quad}\left\vert y_{s}\right\vert \leq v_{s}\text{ \quad and \quad}\sum
_{s\in\Omega}v_{s}=v.
\]
Moreover, $T=S_{1}-S_{2}$ for the separable morphisms
\[
S_{1}=\sum_{s\in\Omega}\left(  y_{s}+v_{s}\right)  \odot s+\left(
v-\sum_{s\in\Omega}y_{s}\right)  \odot\overline{e}\text{\quad and\quad}%
S_{2}=\sum_{s\in\Omega}v_{s}\odot s
\]
with $\left\{  v_{s}\pm y_{s}\right\}  \subseteq\mathfrak{k}$, $v-\sum
_{s\in\Omega}y_{s}=\sum_{s\in\Omega}\left(  v_{s}-y_{s}\right)  \in
\mathfrak{k}$, and $\max\left\{  \left\Vert S_{1}\right\Vert _{1},\left\Vert
S_{2}\right\Vert _{1}\right\}  \leq14\sqrt{2}\sum_{s\in\Omega}\left\Vert
v_{s}\right\Vert $.
\end{remark}

The following statement clarifies that difference expansion from Remark
\ref{remIndex} in terms of the symmetry map $s\mapsto s_{\ast}$ of $\partial
S\left(  \mathfrak{c}\right)  $ (see Subsection \ref{subsecUc}).

\begin{proposition}
\label{propNucMor}A unital linear map $T:\left(  H,e\right)  \rightarrow
\left(  K,v\right)  $ is a nuclear morphism iff
\[
T+w\odot\overline{e}=\sum_{s\in\Omega}p_{s}\odot s+q_{s}\odot s_{\ast}%
\]
for some $\left\{  w,p_{s},q_{s}\right\}  \subseteq\mathfrak{k}$ and
$\Omega\subseteq\partial S\left(  \mathfrak{c}\right)  $ such that $p_{s}%
\leq2q_{s}$ and $\sum_{s}q_{s}=v$.
\end{proposition}

\begin{proof}
First assume that $T$ is a nuclear morphism, that is, $T=\sum_{s\in\Omega
}y_{s}\odot\overline{s_{0}}+v\odot\overline{e}$ with $\Omega\subseteq\partial
S\left(  \mathfrak{c}\right)  $, $\left\vert y_{s}\right\vert \leq v_{s}$ and
$\sum_{s\in\Omega}v_{s}=v$ (see Remark \ref{remIndex}). Then
\begin{align*}
T  &  =\sum_{s\in\Omega}\left(  y_{s}+v_{s}\right)  \odot\overline{s_{0}}%
+\sum_{s\in\Omega}v_{s}\odot-\overline{s_{0}}+v\odot\overline{e}\\
&  =\sum_{s\in\Omega}p_{s}\odot s+\sum_{s\in\Omega}v_{s}\odot s_{\ast}%
+v\odot\overline{e}-\sum_{s\in\Omega}p_{s}\odot\overline{e}-\sum_{s\in\Omega
}v_{s}\odot\overline{e}\\
&  =\sum_{s\in\Omega}p_{s}\odot s+\sum_{s\in\Omega}q_{s}\odot s_{\ast}%
-w\odot\overline{e},
\end{align*}
where $p_{s}=y_{s}+v_{s}$, $q_{s}=v_{s}$ and $w=\sum_{s\in\Omega}p_{s}$.
Notice that $0\leq p_{s}\leq2v_{s}=2q_{s}$ and $0\leq w\leq2v$.

Conversely, assume that $T+w\odot\overline{e}=\sum_{s\in\Omega}p_{s}\odot
s+q_{s}\odot s_{\ast}$ for some $\left\{  w,p_{s},q_{s}\right\}
\subseteq\mathfrak{k}$ with $p_{s}\leq2q_{s}$ and $\sum q_{s}=v$. Then
\[
v+w=\left(  T+w\odot\overline{e}\right)  e=\sum_{s}p_{s}+q_{s}=\sum_{s}%
p_{s}+v,
\]
that is, $w=\sum_{s}p_{s}$. Further, we have
\begin{align*}
T+w\odot\overline{e}  &  =\sum_{s}p_{s}\odot\left(  \overline{s_{0}}%
+\overline{e}\right)  +q_{s}\odot\left(  -\overline{s_{0}}+\overline{e}\right)
\\
&  =\sum_{s}\left(  p_{s}-q_{s}\right)  \odot\overline{s_{0}}+\sum_{s}\left(
p_{s}+q_{s}\right)  \odot\overline{e}\\
&  =\sum_{s}y_{s}\odot\overline{s_{0}}+\left(  v+w\right)  \odot\overline{e},
\end{align*}
where $y_{s}=p_{s}-q_{s}$ with $-q_{s}\leq y_{s}=p_{s}-q_{s}\leq q_{s}$. It
follows that $T=\sum_{s}y_{s}\odot\overline{s_{0}}+v\odot\overline{e}$ with
$\left\vert y_{s}\right\vert \leq q_{s}$ and $\sum q_{s}=v$, that is, $T$ is a
nuclear morphism (see Definition \ref{defNuc1} and Remark \ref{remIndex}).
\end{proof}

\begin{corollary}
\label{corSepp}Every unital, separable morphism of spin factors is a nuclear
morphism automatically.
\end{corollary}

\begin{proof}
Let $T:\left(  H,e\right)  \rightarrow\left(  K,v\right)  $, $T=\sum_{t\in
M}q_{t}\odot t$ be a unital, separable morphism given by $M\subseteq S\left(
\mathfrak{c}\right)  $, and $\left\{  q_{t}:t\in M\right\}  \subseteq
\mathfrak{k}$. Based on Krein-Milman Theorem (see Subsection \ref{subsecUc}),
one can assume that $M\subseteq\partial S\left(  \mathfrak{c}\right)  $. By
Proposition \ref{propKom1}, $T$ is a nuclear operator with $v=Te=\sum_{t\in
M}q_{t}$. Put $\Omega=M_{\ast}$ to be a subset of $\partial S\left(
\mathfrak{c}\right)  $ with $t=s_{\ast}$ for $s=t_{\ast}\in\Omega$. It follows
that $T=\sum_{s\in\Omega}q_{s}\odot s_{\ast}$ with $p_{s}=w=0$, $s\in\Omega$
is a nuclear morphism thanks to Proposition \ref{propNucMor}.
\end{proof}

\section{$L^{1}$ and $L^{\infty}$ operator sums of the operator Hilbert system
$\ell^{2}\left(  2\right)  $}

In this section we introduce $L^{\infty}$-operator system sum of some copies
of the operator Hilbert system $\ell^{2}\left(  2\right)  $ as a
noncommutative version of $L^{2}\left(  X,\mu\right)  $ for our positive
Pietsch factorization Theorem \ref{thD}. In a parallel way, we need their
$L^{1}$-sum to represent the max quantization of an operator Hilbert system.

\subsection{The operator system $L^{\infty}\left(  \Omega\right)  $ and its
predual\label{subsecLL}}

Let $\left\{  \ell^{2}\left(  2\right)  _{s}:s\in\Omega\right\}  $ be a family
of some copies of the same operator Hilbert system $\ell^{2}\left(  2\right)
$ considered above in Subsection \ref{subsecll2}. Put
\[
L^{\infty}\left(  \Omega\right)  =%
{\textstyle\bigoplus\limits_{s\in\Omega}^{\infty}}
\ell^{2}\left(  2\right)  _{s}\quad\text{with\quad}M\left(  L^{\infty}\left(
\Omega\right)  \right)  _{+}=%
{\textstyle\bigoplus\limits_{s\in\Omega}^{\infty}}
M\left(  \ell^{2}\left(  2\right)  _{s}\right)  _{+}%
\]
to be the operator system $\infty$-sum of the family with its unital quantum
cone. Every $\mathfrak{\zeta}\in M_{n}\left(  L^{\infty}\left(  \Omega\right)
\right)  $ is identified with $\left(  \mathfrak{\zeta}_{s}\right)  _{s}%
\in\oplus_{s\in\Omega}^{\infty}M_{n}\left(  \ell^{2}\left(  2\right)
_{s}\right)  $ up to the canonical identification. In this case,
$\mathfrak{\zeta}\in M_{n}\left(  L^{\infty}\left(  \Omega\right)  \right)
_{+}$ iff $\mathfrak{\zeta}_{s}\in M_{n}\left(  \ell^{2}\left(  2\right)
_{s}\right)  _{+}$ for all $s\in\Omega$. Notice that each $\mathfrak{\zeta
}_{s}$ from $M_{n}\left(  \ell^{2}\left(  2\right)  _{s}\right)  $ has a
unique decomposition $\mathfrak{\zeta}_{s}=\beta_{s}f_{s}^{\oplus n}%
+\alpha_{s}e_{s}^{\oplus n}$ (see Subsection \ref{subsecll2}) for some scalar
matrices $\beta_{s},\alpha_{s}\in M_{n}$, where $F_{s}=\left\{  f_{s}%
,e_{s}\right\}  $ is a copy of the hermitian basis $F=\left\{  f,e\right\}  $
for $\ell^{2}\left(  2\right)  $. By Proposition \ref{propl2U}, we obtain that
$\mathfrak{\zeta}\in M_{n}\left(  L^{\infty}\left(  \Omega\right)  \right)
_{+}$ iff $\left\vert \beta_{s}\right\vert \leq\alpha_{s}$ for all $s\in
\Omega$. Notice also that $L^{\infty}\left(  \Omega\right)  $ is an operator
space being the $\infty$-sum of the operator Hilbert spaces $\ell^{2}\left(
2\right)  _{s}$ with its matrix norm $\left\Vert \cdot\right\Vert _{\infty}$.

As a Banach space, $L^{\infty}\left(  \Omega\right)  $ has the predual
$L^{1}\left(  \Omega\right)  =%
{\textstyle\bigoplus\limits_{s\in\Omega}^{1}}
\ell^{2}\left(  2\right)  _{s}$ to be the $1$-sum of the copies of $\ell
^{2}\left(  2\right)  $ equipped with the norm $\left\Vert \theta\right\Vert
_{1}=\sum_{s\in\Omega}\left\Vert \theta_{s}\right\Vert _{2}$, that is,
$\left(  L^{1}\left(  \Omega\right)  ,\left\Vert \cdot\right\Vert _{1}\right)
^{\ast}=\left(  L^{\infty}\left(  \Omega\right)  ,\left\Vert \cdot\right\Vert
_{\infty}\right)  $ up to an isometry of the Banach spaces. Actually,
$L^{1}\left(  \Omega\right)  \subseteq L^{\infty}\left(  \Omega\right)  $ is a
non-unital (unless $\Omega$ is finite), $\ast$-subspace, and there is a
canonical embedding $L^{1}\left(  \Omega\right)  \hookrightarrow L^{\infty
}\left(  \Omega\right)  ^{\ast}$ of $L^{1}\left(  \Omega\right)  $ into its
second dual $L^{1}\left(  \Omega\right)  ^{\ast\ast}$ using the dual $\ast
$-pairs $\left(  L^{1}\left(  \Omega\right)  ,L^{\infty}\left(  \Omega\right)
\right)  $ and $\left(  L^{\infty}\left(  \Omega\right)  ,L^{\infty}\left(
\Omega\right)  ^{\ast}\right)  $. An element $\theta\in L^{1}\left(
\Omega\right)  $ is denoted by $\overline{\theta}$ once it is considered to be
an element of $L^{\infty}\left(  \Omega\right)  ^{\ast}$. These dualities are
compatible in the sense of
\begin{equation}
\left\langle \theta,\mathfrak{\zeta}\right\rangle =\sum_{s}\left\langle
\theta_{s},\overline{\mathfrak{\zeta}_{s}}\right\rangle =\sum_{s}\left(
\theta_{s},\mathfrak{\zeta}_{s}\right)  =\sum_{s}\left\langle \mathfrak{\zeta
}_{s},\overline{\theta_{s}}\right\rangle ^{\ast}=\left\langle \mathfrak{\zeta
},\overline{\theta}\right\rangle ^{\ast},\quad\theta\in L^{1}\left(
\Omega\right)  ,\quad\mathfrak{\zeta}\in L^{\infty}\left(  \Omega\right)  ,
\label{barN}%
\end{equation}
where on the left-hand side we deal with the duality of $\left(  L^{1}\left(
\Omega\right)  ,L^{\infty}\left(  \Omega\right)  \right)  $ while on the right
with $\left(  L^{\infty}\left(  \Omega\right)  ,L^{\infty}\left(
\Omega\right)  ^{\ast}\right)  $ using the embedding $L^{1}\left(
\Omega\right)  \hookrightarrow L^{\infty}\left(  \Omega\right)  ^{\ast}$,
$\theta\mapsto\overline{\theta}$. In particular, for every $\theta\in
L^{1}\left(  \Omega\right)  $ its conjugate $\overline{\theta}^{\ast}$ in
$L^{\infty}\left(  \Omega\right)  ^{\ast}$ is reduced to its conjugate
$\theta^{\ast}$ in $L^{\infty}\left(  \Omega\right)  $. Namely, using
(\ref{barN}), we deduce that
\[
\left\langle \mathfrak{\zeta},\overline{\theta}^{\ast}\right\rangle
=\left\langle \mathfrak{\zeta}^{\ast},\overline{\theta}\right\rangle ^{\ast
}=\left\langle \theta,\mathfrak{\zeta}^{\ast}\right\rangle =\left\langle
\theta^{\ast},\mathfrak{\zeta}\right\rangle ^{\ast}=\left\langle
\mathfrak{\zeta},\overline{\theta^{\ast}}\right\rangle ,\quad\mathfrak{\zeta
}\in L^{\infty}\left(  \Omega\right)  ,
\]
that is, $\overline{\theta}^{\ast}=\overline{\theta^{\ast}}$. If $\theta\in
M_{n}\left(  L^{1}\left(  \Omega\right)  \right)  $, then $\theta=\left[
\theta_{ij}\right]  _{i,j}=\left[  \sum_{s}\theta_{ij,s}\right]  _{i,j}%
=\sum_{s}\left[  \theta_{ij,s}\right]  _{i,j}=\sum_{s}\theta_{s}$ with
$\theta_{s}=\left[  \theta_{ij,s}\right]  _{i,j}\in M_{n}\left(  \ell
^{2}\left(  2\right)  _{s}\right)  $. Notice that $\left\Vert \theta
_{s}\right\Vert _{o}\leq\sum_{i,j=1}^{n}\left\Vert \theta_{ij,s}\right\Vert
_{2}$ holds on the operator Hilbert space $\ell^{2}\left(  2\right)  _{s}$
(see Corollary \ref{corll2o}), therefore
\begin{align*}
\left\Vert \theta\right\Vert _{1}  &  =\sum_{s}\left\Vert \theta
_{s}\right\Vert _{o}\leq\sum_{i,j=1}^{n}\sum_{s}\left\Vert \theta
_{ij,s}\right\Vert _{2}=\sum_{i,j=1}^{n}\left\Vert \theta_{ij}\right\Vert
_{1}<\infty\text{,}\\
\max_{i,j}\left\{  \left\Vert \theta_{ij}\right\Vert _{1}\right\}   &
=\max_{i,j}\left\{  \sum_{s}\left\Vert \theta_{ij,s}\right\Vert _{2}\right\}
\leq\sum_{s}\left\Vert \theta_{s}\right\Vert _{o}=\left\Vert \theta\right\Vert
_{1}.
\end{align*}
Thus $\left\Vert \cdot\right\Vert _{1}$ defines a norm on the matrix space
$M\left(  L^{1}\left(  \Omega\right)  \right)  $ extending the original
$1$-norm of $L^{1}\left(  \Omega\right)  $, and it defines the direct product
topology of $M_{n}\left(  L^{1}\left(  \Omega\right)  \right)  $ for every
$n$. But $\left\Vert \cdot\right\Vert _{1}$ is not a matrix norm on $M\left(
L^{1}\left(  \Omega\right)  \right)  $. Recall that $L^{1}\left(
\Omega\right)  $ is an operator space being a subspace of the operator space
dual $L^{\infty}\left(  \Omega\right)  ^{\ast}$.

\begin{lemma}
\label{lemL11}If $\left\Vert \cdot\right\Vert $ is the matrix norm of the
operator space $L^{1}\left(  \Omega\right)  $ then $\left\Vert \cdot
\right\Vert \leq\left\Vert \cdot\right\Vert _{1}$ holds on $M\left(
L^{1}\left(  \Omega\right)  \right)  $, and they are equivalent on every
$M_{n}\left(  L^{1}\left(  \Omega\right)  \right)  $.
\end{lemma}

\begin{proof}
Take $\mathfrak{\zeta}\in\operatorname{ball}M\left(  L^{\infty}\left(
\Omega\right)  \right)  $ and $\theta\in M\left(  L^{1}\left(  \Omega\right)
\right)  $ (thereby $\overline{\theta}\in M\left(  L^{\infty}\left(
\Omega\right)  ^{\ast}\right)  $). Using the quantum duality (see Subsection
\ref{subsecQD}) of the dual $\ast$-pair $\left(  L^{\infty}\left(
\Omega\right)  ,L^{\infty}\left(  \Omega\right)  ^{\ast}\right)  $, we have
\[
\left\langle \left\langle \mathfrak{\zeta},\overline{\theta}\right\rangle
\right\rangle =\left[  \left\langle \mathfrak{\zeta}_{ik},\overline{\theta
}_{jl}\right\rangle \right]  _{\left(  i,j\right)  ,\left(  k,l\right)
}=\left[  \sum_{s}\left\langle \mathfrak{\zeta}_{ik,s},\overline{\theta
}_{jl,s}\right\rangle \right]  _{\left(  i,j\right)  ,\left(  k,l\right)
}=\sum_{s}\left\langle \left\langle \mathfrak{\zeta}_{s},\overline{\theta}%
_{s}\right\rangle \right\rangle .
\]
Based on noncommutative Schwarz inequality \cite[3.5.1]{ER}, we deduce that%
\[
\left\Vert \left\langle \left\langle \mathfrak{\zeta},\overline{\theta
}\right\rangle \right\rangle \right\Vert \leq\sum_{s}\left\Vert \left\langle
\left\langle \mathfrak{\zeta}_{s},\overline{\theta}_{s}\right\rangle
\right\rangle \right\Vert \leq\sum_{s}\left\Vert \mathfrak{\zeta}%
_{s}\right\Vert _{o}\left\Vert \theta_{s}\right\Vert _{o}\leq\sup\left\{
\left\Vert \mathfrak{\zeta}_{s}\right\Vert _{o}\right\}  \sum_{s}\left\Vert
\theta_{s}\right\Vert _{o}=\left\Vert \mathfrak{\zeta}\right\Vert _{\infty
}\left\Vert \theta\right\Vert _{1},
\]
which in turn implies that
\[
\left\Vert \overline{\theta}\right\Vert =\sup\left\Vert \left\langle
\left\langle \operatorname{ball}M\left(  L^{\infty}\left(  \Omega\right)
\right)  ,\overline{\theta}\right\rangle \right\rangle \right\Vert
\leq\left\Vert \theta\right\Vert _{1},
\]
that is, the matrix norm $\left\Vert \cdot\right\Vert $ of $L^{1}\left(
\Omega\right)  $ is dominated by $\left\Vert \cdot\right\Vert _{1}$. But both
norms $\left\Vert \cdot\right\Vert $ and $\left\Vert \cdot\right\Vert _{1}$ on
$M_{n}\left(  L^{1}\left(  \Omega\right)  \right)  $ define the direct product
topology, therefore they are equivalent on $M_{n}\left(  L^{1}\left(
\Omega\right)  \right)  $.
\end{proof}

Based on the $\ast$-inclusion $L^{1}\left(  \Omega\right)  \subseteq
L^{\infty}\left(  \Omega\right)  $, one can equip $L^{1}\left(  \Omega\right)
$ with the quantum cone $M\left(  L^{1}\left(  \Omega\right)  \right)
_{+}=M\left(  L^{1}\left(  \Omega\right)  \right)  _{h}\cap M\left(
L^{\infty}\left(  \Omega\right)  \right)  _{+}$ induced one from $L^{\infty
}\left(  \Omega\right)  $. Thus $\theta\in M\left(  L^{1}\left(
\Omega\right)  \right)  _{+}$ iff $\theta_{s}\in M\left(  \ell^{2}\left(
2\right)  _{s}\right)  _{+}$ for all $s\in\Omega$.

\begin{corollary}
\label{corL11}The quantum cone $M\left(  L^{1}\left(  \Omega\right)  \right)
_{+}$ is $\mathfrak{s}\left(  L^{1}\left(  \Omega\right)  ,L^{\infty}\left(
\Omega\right)  \right)  $-closed.
\end{corollary}

\begin{proof}
Take a sequence $\left\{  \theta^{\left(  k\right)  }\right\}  \subseteq
M_{n}\left(  L^{1}\left(  \Omega\right)  \right)  _{+}$ norm convergent to
$\theta\in M_{n}\left(  L^{1}\left(  \Omega\right)  \right)  $. Since
$\left\Vert \cdot\right\Vert $ is a matrix $\ast$-norm and all involutions are
compatible, we can assume that $\theta\in M_{n}\left(  L^{1}\left(
\Omega\right)  \right)  _{h}$. By Lemma \ref{lemL11}, $\lim_{n}\left\Vert
\theta-\theta^{\left(  k\right)  }\right\Vert _{1}=0$ and $\left\Vert
\theta_{s}-\theta_{s}^{\left(  k\right)  }\right\Vert _{o}\leq\left\Vert
\theta-\theta^{\left(  k\right)  }\right\Vert _{1}$ for all $s\in\Omega$.
Therefore $\theta_{s}=\lim_{n}\theta_{s}^{\left(  k\right)  }$ holds in
$M_{n}\left(  \ell^{2}\left(  2\right)  _{s}\right)  $, and $\theta_{s}\in
M\left(  \ell^{2}\left(  2\right)  _{s}\right)  _{+}$ for each $s\in\Omega$.
It means that $\theta\in M_{n}\left(  L^{1}\left(  \Omega\right)  \right)
_{+}$. By the convexity argument, we conclude that $M_{n}\left(  L^{1}\left(
\Omega\right)  \right)  _{+}$ is weakly closed. But $\sigma\left(
L^{1}\left(  \Omega\right)  ,L^{\infty}\left(  \Omega\right)  \right)  $
admits only one quantization $\mathfrak{s}\left(  L^{1}\left(  \Omega\right)
,L^{\infty}\left(  \Omega\right)  \right)  $ to be a quantum topology on
$L^{1}\left(  \Omega\right)  $ by Theorem \ref{tdos}. Whence $M\left(
L^{1}\left(  \Omega\right)  \right)  _{+}$ is $\mathfrak{s}\left(
L^{1}\left(  \Omega\right)  ,L^{\infty}\left(  \Omega\right)  \right)  $-closed.
\end{proof}

\subsection{The duality of the quantum cones\label{subsecDQC}}

The unital quantum cone $M\left(  L^{\infty}\left(  \Omega\right)  \right)
_{+}$ on $L^{\infty}\left(  \Omega\right)  $ defines the dual quantum cone
$M\left(  L^{\infty}\left(  \Omega\right)  \right)  _{+}^{\boxdot}$ on
$L^{\infty}\left(  \Omega\right)  ^{\ast}$ to be the positive quantum polar
with respect to the dual $\ast$-pair $\left(  L^{\infty}\left(  \Omega\right)
,L^{\infty}\left(  \Omega\right)  ^{\ast}\right)  $ (see Subsection
\ref{subsecInv}). Since $L^{1}\left(  \Omega\right)  $ is included into
$L^{\infty}\left(  \Omega\right)  ^{\ast}$ as $\overline{L^{1}\left(
\Omega\right)  }$, we also have the quantum cone $M\left(  \overline
{L^{1}\left(  \Omega\right)  }\right)  _{h}\cap M\left(  L^{\infty}\left(
\Omega\right)  \right)  _{+}^{\boxdot}$ on $L^{1}\left(  \Omega\right)  $
inherited from $L^{\infty}\left(  \Omega\right)  ^{\ast}$. The following
assertion states that these quantum cones coincide.

\begin{lemma}
\label{lemL1L}The equalities
\[
M\left(  L^{1}\left(  \Omega\right)  \right)  _{+}=M\left(  \overline
{L^{1}\left(  \Omega\right)  }\right)  _{h}\cap M\left(  L^{\infty}\left(
\Omega\right)  \right)  _{+}^{\boxdot}\quad\text{and\quad}M\left(
L^{1}\left(  \Omega\right)  \right)  _{+}^{\boxdot}=M\left(  L^{\infty}\left(
\Omega\right)  \right)  _{+}%
\]
hold, where $M\left(  L^{\infty}\left(  \Omega\right)  \right)  _{+}^{\boxdot
}$ is taken with respect to the dual $\ast$-pair $\left(  L^{\infty}\left(
\Omega\right)  ,L^{\infty}\left(  \Omega\right)  ^{\ast}\right)  $ whereas
$M\left(  L^{1}\left(  \Omega\right)  \right)  _{+}^{\boxdot}$ is taken with
respect to the dual $\ast$-pair $\left(  L^{\infty}\left(  \Omega\right)
^{\ast},L^{\infty}\left(  \Omega\right)  \right)  $.
\end{lemma}

\begin{proof}
We use the self-duality property $M\left(  \overline{\ell^{2}\left(  2\right)
_{s}}\right)  _{+}=M\left(  \ell^{2}\left(  2\right)  _{s}\right)
_{+}^{\boxdot}$ from Proposition \ref{propl2U}. Namely, take $\theta\in
M_{n}\left(  L^{1}\left(  \Omega\right)  \right)  _{+}$ with its unique
decomposition $\theta=\sum_{s}\theta_{s}$, $\theta_{s}\in M_{n}\left(
\ell^{2}\left(  2\right)  _{s}\right)  _{+}$, $s\in\Omega$. If
$\mathfrak{\zeta}\in M\left(  L^{\infty}\left(  \Omega\right)  \right)  _{+}$
then $\mathfrak{\zeta}_{s}\in M\left(  \ell^{2}\left(  2\right)  _{s}\right)
_{+}$, $s\in\Omega$, and $\left\langle \left\langle \mathfrak{\zeta}%
,\overline{\theta}\right\rangle \right\rangle =\sum_{s}\left\langle
\left\langle \mathfrak{\zeta}_{s},\overline{\theta}_{s}\right\rangle
\right\rangle \geq0$, that is, $\left\langle \left\langle M\left(  L^{\infty
}\left(  \Omega\right)  \right)  _{+},\overline{\theta}\right\rangle
\right\rangle \geq0$. It means that $\overline{\theta}\in M\left(  L^{\infty
}\left(  \Omega\right)  \right)  _{+}^{\boxdot}$. Conversely, if
$\overline{\theta}\in M\left(  \overline{L^{1}\left(  \Omega\right)  }\right)
_{h}\cap M\left(  L^{\infty}\left(  \Omega\right)  \right)  _{+}^{\boxdot}$
and $\mathfrak{\zeta}_{s}\in M\left(  \ell^{2}\left(  2\right)  _{s}\right)
_{+}$, then $\left\langle \left\langle \mathfrak{\zeta}_{s},\overline{\theta
}_{s}\right\rangle \right\rangle =\left\langle \left\langle \mathfrak{\zeta
},\overline{\theta}\right\rangle \right\rangle \geq0$ for $\mathfrak{\zeta}\in
M\left(  L^{\infty}\left(  \Omega\right)  \right)  _{+}$ with $\mathfrak{\zeta
}_{t}=0$, $t\neq s$. It follows that $\overline{\theta}_{s}\in M\left(
\ell^{2}\left(  2\right)  _{s}\right)  _{+}^{\boxdot}$ with respect to the
dual $\ast$-pair $\left(  \ell^{2}\left(  2\right)  _{s},\overline{\ell
^{2}\left(  2\right)  _{s}}\right)  $. Hence $\overline{\theta}_{s}\in
M\left(  \overline{\ell^{2}\left(  2\right)  _{s}}\right)  _{+}$ or
$\theta_{s}\in M\left(  \ell^{2}\left(  2\right)  _{s}\right)  _{+}$ for all
$s$. It follows that $\theta\in M\left(  L^{1}\left(  \Omega\right)  \right)
_{h}\cap M\left(  L^{\infty}\left(  \Omega\right)  \right)  _{+}$, which means
that $\theta\in M\left(  L^{1}\left(  \Omega\right)  \right)  _{+}$. Thus, the
equality $M\left(  L^{1}\left(  \Omega\right)  \right)  _{+}=M\left(
\overline{L^{1}\left(  \Omega\right)  }\right)  _{h}\cap M\left(  L^{\infty
}\left(  \Omega\right)  \right)  _{+}^{\boxdot}$ holds.

Now consider the dual $\ast$-pair $\left(  L^{\infty}\left(  \Omega\right)
^{\ast},L^{\infty}\left(  \Omega\right)  \right)  $ and identify $M\left(
L^{1}\left(  \Omega\right)  \right)  _{+}$ with the related quantum cone in
$M\left(  L^{\infty}\left(  \Omega\right)  ^{\ast}\right)  $. If $\theta\in
M\left(  L^{1}\left(  \Omega\right)  \right)  $ and $\mathfrak{\zeta}\in
M\left(  L^{\infty}\left(  \Omega\right)  \right)  $, then
\begin{align*}
\left\langle \left\langle \theta,\zeta\right\rangle \right\rangle  &  =\left[
\left\langle \theta_{ik},\zeta_{jl}\right\rangle \right]  _{\left(
i,j\right)  ,\left(  k,l\right)  }=\left[  \left\langle \zeta_{jl}%
,\overline{\theta_{ik}}\right\rangle ^{\ast}\right]  _{\left(  i,j\right)
,\left(  k,l\right)  }=\left(  \left[  \left\langle \zeta_{ik},\overline
{\theta_{jl}}\right\rangle \right]  _{\left(  i,j\right)  ,\left(  k,l\right)
}\right)  ^{\ast}\\
&  =\left\langle \left\langle \zeta,\overline{\theta}\right\rangle
\right\rangle ^{\ast}=\left\langle \left\langle \zeta^{\ast},\overline
{\theta^{\ast}}\right\rangle \right\rangle
\end{align*}
thanks to (\ref{barN}). In particular, if $\mathfrak{\zeta}\in M\left(
L^{1}\left(  \Omega\right)  \right)  _{+}^{\boxdot}$, then $\mathfrak{\zeta
}\in M\left(  L^{\infty}\left(  \Omega\right)  \right)  _{h}$ and
$\left\langle \left\langle \mathfrak{\zeta},\overline{\theta}\right\rangle
\right\rangle =\left\langle \left\langle \theta^{\ast},\mathfrak{\zeta}^{\ast
}\right\rangle \right\rangle =\left\langle \left\langle \theta,\zeta
\right\rangle \right\rangle \geq0$ for all $\theta\in M\left(  L^{1}\left(
\Omega\right)  \right)  _{+}$, that is, $\left\langle \left\langle
\mathfrak{\zeta},M\left(  L^{1}\left(  \Omega\right)  \right)  _{+}%
\right\rangle \right\rangle \geq0$ holds with respect to $\left(  L^{\infty
}\left(  \Omega\right)  ,L^{\infty}\left(  \Omega\right)  ^{\ast}\right)  $.
As above, we obtain that $\left\langle \left\langle \mathfrak{\zeta}%
_{s},\overline{\theta_{s}}\right\rangle \right\rangle \geq0$ for all
$\theta_{s}\in M\left(  \ell^{2}\left(  2\right)  _{s}\right)  _{+}$, which
means that $\mathfrak{\zeta}_{s}\in M\left(  \ell^{2}\left(  2\right)
_{s}\right)  _{+}$ for all $s\in\Omega$. In particular, $\mathfrak{\zeta}\in
M\left(  L^{\infty}\left(  \Omega\right)  \right)  _{+}$.

Conversely, take $\mathfrak{\zeta}\in M\left(  L^{\infty}\left(
\Omega\right)  \right)  _{+}$. Then $\mathfrak{\zeta}_{s}\geq0$ for all
$s\in\Omega$, which in turn implies that $\left\langle \left\langle
\theta,\mathfrak{\zeta}\right\rangle \right\rangle =\left\langle \left\langle
\mathfrak{\zeta},\overline{\theta}\right\rangle \right\rangle =\sum
_{s}\left\langle \left\langle \mathfrak{\zeta}_{s},\overline{\theta}%
_{s}\right\rangle \right\rangle \geq0$ for all $\theta\in M\left(
L^{1}\left(  \Omega\right)  \right)  _{+}$. It follows that $\left\langle
\left\langle M\left(  L^{1}\left(  \Omega\right)  \right)  _{+}%
,\mathfrak{\zeta}\right\rangle \right\rangle \geq0$, which means that
$\mathfrak{\zeta}\in M\left(  L^{1}\left(  \Omega\right)  \right)
_{+}^{\boxdot}$. Whence $M\left(  L^{1}\left(  \Omega\right)  \right)
_{+}^{\boxdot}=M\left(  L^{\infty}\left(  \Omega\right)  \right)  _{+}$ holds
with respect to $\left(  L^{\infty}\left(  \Omega\right)  ^{\ast},L^{\infty
}\left(  \Omega\right)  \right)  $.
\end{proof}

For brevity we use the notation $M\left(  L^{\infty}\left(  \Omega\right)
^{\ast}\right)  _{+}$ instead of the quantum polar $M\left(  L^{\infty}\left(
\Omega\right)  \right)  _{+}^{\boxdot}$ taken with respect to the dual $\ast
$-pair $\left(  L^{\infty}\left(  \Omega\right)  ,L^{\infty}\left(
\Omega\right)  ^{\ast}\right)  $. The quantum cone $M\left(  L^{\infty}\left(
\Omega\right)  ^{\ast}\right)  _{+}$ represents the quantum positivity on the
dual space $L^{\infty}\left(  \Omega\right)  ^{\ast}$.

\begin{corollary}
\label{corL1L}If $M\left(  L^{1}\left(  \Omega\right)  \right)  _{+}%
^{-^{w^{\ast}}}$ is the $\mathfrak{s}\left(  L^{\infty}\left(  \Omega\right)
^{\ast},L^{\infty}\left(  \Omega\right)  \right)  $-closure of the quantum
cone $M\left(  L^{1}\left(  \Omega\right)  \right)  _{+}$ in $M\left(
L^{\infty}\left(  \Omega\right)  ^{\ast}\right)  $, then
\[
M\left(  L^{1}\left(  \Omega\right)  \right)  _{+}^{-w^{\ast}}=M\left(
L^{\infty}\left(  \Omega\right)  ^{\ast}\right)  _{+}%
\]
holds on $L^{\infty}\left(  \Omega\right)  ^{\ast}$.
\end{corollary}

\begin{proof}
Using the Bipolar Theorem \ref{t1}, we deduce that
\[
M\left(  L^{1}\left(  \Omega\right)  \right)  _{+}^{-w^{\ast}}=M\left(
L^{1}\left(  \Omega\right)  \right)  _{+}^{\boxdot\boxdot}%
\]
with respect to the quantum duality of the pair $\left(  L^{\infty}\left(
\Omega\right)  ^{\ast},L^{\infty}\left(  \Omega\right)  \right)  $. By Lemma
\ref{lemL1L}, $M\left(  L^{1}\left(  \Omega\right)  \right)  _{+}^{\boxdot
}=M\left(  L^{\infty}\left(  \Omega\right)  \right)  _{+}$ holds. But
$M\left(  L^{\infty}\left(  \Omega\right)  ^{\ast}\right)  _{+}=M\left(
L^{\infty}\left(  \Omega\right)  \right)  _{+}^{\boxdot}$ by its proper
definition. The equality follows.
\end{proof}

Notice that every $\theta\in M_{n}\left(  L^{\infty}\left(  \Omega\right)
^{\ast}\right)  _{+}$ is given by a matrix positive mapping $\theta:L^{\infty
}\left(  \Omega\right)  \rightarrow M_{n}$. Based on Corollary \ref{corL1L},
we conclude that $\theta=\mathfrak{s}\left(  L^{\infty}\left(  \Omega\right)
^{\ast},L^{\infty}\left(  \Omega\right)  \right)  $-$\lim_{\lambda}%
\overline{\theta_{\lambda}}$ for a certain net (or filter base) $\left\{
\overline{\theta_{\lambda}}\right\}  \subseteq M_{n}\left(  L^{1}\left(
\Omega\right)  \right)  _{+}$. It follows that $\theta^{\left(  \infty\right)
}\left(  \zeta\right)  =\left\langle \left\langle \mathfrak{\zeta}%
,\theta\right\rangle \right\rangle =\lim_{\lambda}\left\langle \left\langle
\mathfrak{\zeta},\overline{\theta_{\lambda}}\right\rangle \right\rangle
=\lim_{\lambda}\left\langle \left\langle \theta_{\lambda},\mathfrak{\zeta
}\right\rangle \right\rangle $ for all $\mathfrak{\zeta}\in M\left(
L^{\infty}\left(  \Omega\right)  \right)  _{h}$.

\subsection{The local positivity on $L^{\infty}\left(  \Omega\right)  $}

For every finite subset $\mathfrak{n}\subseteq\Omega$ we put $e_{\mathfrak{n}%
}=\sum_{s\in\mathfrak{n}}e_{s}$ to be a positive element of $L^{\infty}\left(
\Omega\right)  $. Notice that $\left\{  e_{\mathfrak{n}}:\mathfrak{n}%
\subseteq\Omega\right\}  $ is an approximate unit for $L^{\infty}\left(
\Omega\right)  $ in the sense of $1_{\Omega}=w$-$\lim_{\mathfrak{n}%
}e_{\mathfrak{n}}$ with respect to the weak topology $\sigma\left(  L^{\infty
}\left(  \Omega\right)  ,L^{\infty}\left(  \Omega\right)  ^{\ast}\right)  $,
where $1_{\Omega}=\left(  e_{s}\right)  _{s}$ is the unit of the operator
system $L^{\infty}\left(  \Omega\right)  $. Actually, for every
$\mathfrak{\zeta}=\left(  \mathfrak{\zeta}_{s}\right)  _{s}\in L^{\infty
}\left(  \Omega\right)  $ the family $\left\{  \mathfrak{\zeta}_{s}\right\}  $
is weakly summable and $\mathfrak{\zeta}=w$-$\sum_{s}\mathfrak{\zeta}_{s}$.
Indeed, first notice that
\[
\left\Vert \sum_{s\in\mathfrak{n}}\epsilon_{s}\mathfrak{\zeta}_{s}\right\Vert
_{\infty}=\sup\left\{  \left\Vert \epsilon_{s}\mathfrak{\zeta}_{s}\right\Vert
_{2}:s\in\mathfrak{n}\right\}  =\sup\left\{  \left\Vert \mathfrak{\zeta}%
_{s}\right\Vert _{2}:s\in\mathfrak{n}\right\}  \leq\left\Vert \mathfrak{\zeta
}\right\Vert _{\infty}%
\]
for all $\epsilon_{s}\in\mathbb{C}$, $\left\vert \epsilon_{s}\right\vert =1$,
$s\in\mathfrak{n}$. Then for every $\gamma\in L^{\infty}\left(  \Omega\right)
^{\ast}$ we have%
\[
\sum_{s\in\mathfrak{n}}\left\vert \left\langle \mathfrak{\zeta}_{s}%
,\gamma\right\rangle \right\vert =\sum_{s\in\mathfrak{n}}\epsilon
_{s}\left\langle \mathfrak{\zeta}_{s},\gamma\right\rangle =\left\langle
\sum_{s\in\mathfrak{n}}\epsilon_{s}\mathfrak{\zeta}_{s},\gamma\right\rangle
\leq\left\Vert \sum_{s\in\mathfrak{n}}\epsilon_{s}\mathfrak{\zeta}%
_{s}\right\Vert _{\infty}\left\Vert \gamma\right\Vert \leq\left\Vert
\mathfrak{\zeta}\right\Vert _{\infty}\left\Vert \gamma\right\Vert
\]
for some $\epsilon_{s}\in\mathbb{C}$, $\left\vert \epsilon_{s}\right\vert =1$,
$s\in\mathfrak{n}$. Hence $\sum_{s}\left\langle \mathfrak{\zeta}_{s}%
,\gamma\right\rangle $ is summable for all $\gamma$, that is, $\mathfrak{\zeta
}=w$-$\sum_{s}\mathfrak{\zeta}_{s}$. In particular, $1_{\Omega}=w$-$\sum
_{s}e_{s}$.

In the following assertion, by a local positivity of an operator $S:L^{\infty
}\left(  \Omega\right)  \rightarrow K$ we mean the positivity of all
restrictions $S|\ell^{2}\left(  2\right)  _{s}$, $s\in\Omega$.

\begin{proposition}
\label{propTech1}Let $\left(  K,v\right)  $ be a spin factor with its unital
cone $\mathfrak{k}$, and let $S:\left(  L^{\infty}\left(  \Omega\right)
,1_{\Omega}\right)  \rightarrow\left(  K,v\right)  $ be a linear $\ast$-map.
The following conditions are equivalent:

$\left(  a\right)  $ $S$ is a positive operator;

$\left(  b\right)  $ $S$ is a locally positive, nuclear operator;

$\left(  c\right)  $ $S:L^{\infty}\left(  \Omega\right)  \rightarrow\left(
K,\max\mathfrak{k}\right)  $ is matrix positive, nuclear operator;

$\left(  d\right)  $ $S$ is a locally positive, absolutely summable map.

In this case, the equality $\sum_{s}S\left(  e_{s}\right)  =v$ holds whenever
$S$ is unital.
\end{proposition}

\begin{proof}
$\left(  a\right)  \Rightarrow\left(  b\right)  $ For brevity we put
$v_{s}=S\left(  e_{s}\right)  $, $s\in\Omega$, $v^{\prime}=S\left(  1_{\Omega
}\right)  $, and first suppose that $S$ is a positive operator. Being a
positive map of the operator systems, $S$ is bounded automatically. In
particular, it is a weakly continuous linear map and $v^{\prime}=S\left(
w\text{-}\sum_{s}e_{s}\right)  =w$-$\sum_{s}v_{s}$. Since $e_{\mathfrak{n}%
}\leq1_{\Omega}$, it follows that $\sum_{s\in\mathfrak{n}}v_{s}=S\left(
e_{\mathfrak{n}}\right)  \leq S\left(  1_{\Omega}\right)  =v^{\prime}$ holds
in $\mathfrak{k}$ for every finite subset $\mathfrak{n}\subseteq\Omega$. Using
Lemma \ref{lemKad1} for the Kadison $\ast$-representation of $\left(
K,\mathfrak{k}\right)  $, we obtain that $\sum_{s\in\mathfrak{n}}v_{s}\left(
\cdot\right)  \leq v^{\prime}\left(  \cdot\right)  $ holds over the compact
(state) space $S\left(  \mathfrak{k}\right)  $. Actually, $\sum_{s}%
v_{s}\left(  \cdot\right)  =v^{\prime}\left(  \cdot\right)  $ holds over
$S\left(  \mathfrak{k}\right)  $. Using Dini's lemma (see \cite[E 1.6.6]%
{Ped}), we conclude that $\sum_{s}v_{s}\left(  \cdot\right)  $ converges
uniformly on $S\left(  \mathfrak{k}\right)  $. Based again on Lemma
\ref{lemKad1}, and (\ref{ens}), we deduce that $\sum_{s}v_{s}$ is summable in
$K$. By Lemma \ref{lemASP}, we conclude that $\sum_{s}v_{s}$ is absolutely
summable in $K$.

Further, the restriction $S|\ell^{2}\left(  2\right)  _{s}$ of $S$ to every
copy $\ell^{2}\left(  2\right)  _{s}$ of $\ell^{2}\left(  2\right)  $ is
positive, that is, $S$ is locally positive automatically. By Proposition
\ref{propll2K}, we obtain that $S|\ell^{2}\left(  2\right)  _{s}=y_{s}%
\odot\overline{f_{s}}+v_{s}\odot\overline{e_{s}}$ holds for some $y_{s}\in
K_{h}$, $v_{s}\in\mathfrak{k}$ with $\left\vert y_{s}\right\vert \leq v_{s}$.
Moreover, by Corollary \ref{coryz}, we have $\left\Vert y_{s}\right\Vert
\leq6\left\Vert v_{s}\right\Vert $ for all $s$. In particular, $\sum
_{s}\left\Vert y_{s}\right\Vert <\infty$. Then for every $\mathfrak{\zeta
}=\left(  \mathfrak{\zeta}_{s}\right)  _{s}\in L^{\infty}\left(
\Omega\right)  $ we have
\begin{align*}
\sum_{s}\left\Vert S\mathfrak{\zeta}_{s}\right\Vert  &  =\sum_{s}\left\Vert
\left(  \mathfrak{\zeta}_{s},f_{s}\right)  y_{s}+\left(  \mathfrak{\zeta}%
_{s},e_{s}\right)  v_{s}\right\Vert \leq\left\Vert \mathfrak{\zeta}\right\Vert
_{\infty}\sum_{s}\left\Vert y_{s}\right\Vert \left\Vert \overline{f_{s}%
}\right\Vert _{2}+\left\Vert v_{s}\right\Vert \left\Vert \overline{e_{s}%
}\right\Vert _{2}\\
&  =\left\Vert \mathfrak{\zeta}\right\Vert _{\infty}\sum_{s}\left\Vert
y_{s}\right\Vert +\left\Vert v_{s}\right\Vert <\infty,
\end{align*}
that is, $\sum_{s}S\mathfrak{\zeta}_{s}$ is absolutely summable in $K$. But,
as we have seen above $\mathfrak{\zeta}=w$-$\sum_{s}\mathfrak{\zeta}_{s}$ in
$L^{\infty}\left(  \Omega\right)  $, and therefore for every $\eta\in K$ we
have
\[
\left\langle \sum_{s}S\mathfrak{\zeta}_{s},\overline{\eta}\right\rangle
=\sum_{s}\left\langle S\mathfrak{\zeta}_{s},\overline{\eta}\right\rangle
=\sum_{s}\left\langle \mathfrak{\zeta}_{s},S^{\ast}\overline{\eta
}\right\rangle =\left\langle w\text{-}\sum_{s}\mathfrak{\zeta}_{s},S^{\ast
}\overline{\eta}\right\rangle =\left\langle \mathfrak{\zeta},S^{\ast}%
\overline{\eta}\right\rangle =\left\langle S\mathfrak{\zeta},\overline{\eta
}\right\rangle ,
\]
that is, $S\mathfrak{\zeta}=\sum_{s}S\mathfrak{\zeta}_{s}$. Hence $S=\sum
_{s}y_{s}\odot\overline{f_{s}}+v_{s}\odot\overline{e_{s}}$ turns out to be a
nuclear operator with $\left\Vert S\right\Vert _{1}\leq\sum_{s}\left\Vert
y_{s}\right\Vert +\left\Vert v_{s}\right\Vert $.

$\left(  b\right)  \Rightarrow\left(  c\right)  $ Now assume that $S$ is a
locally positive, nuclear operator. By Corollary \ref{corconj1}, $S^{\left(
\infty\right)  }$ is a weakly matrix continuous linear map. If
$\mathfrak{\zeta}=\left(  \mathfrak{\zeta}_{s}\right)  _{s}\in M_{n}\left(
L^{\infty}\left(  \Omega\right)  \right)  _{+}$, then $S^{\left(  n\right)
}\left(  \zeta\right)  =S^{\left(  n\right)  }\left(  w\text{-}\sum
_{s}\mathfrak{\zeta}_{s}\right)  =w$-$\sum_{s}S^{\left(  n\right)  }\left(
\mathfrak{\zeta}_{s}\right)  $. But $S|\ell^{2}\left(  2\right)  _{s}:\ell
^{2}\left(  2\right)  _{s}\rightarrow\left(  K,\max\mathfrak{k}\right)  $ is
matrix positive by Proposition \ref{propll2K}. It follows that $S^{\left(
n\right)  }\left(  \zeta\right)  =w$-$\sum_{s}S^{\left(  n\right)  }\left(
\mathfrak{\zeta}_{s}\right)  \in\max\mathfrak{k}$. Hence $S^{\left(
\infty\right)  }\left(  M\left(  L^{\infty}\left(  \Omega\right)  \right)
_{+}\right)  \subseteq\max\mathfrak{k}$, which means that $S$ is matrix positive.

$\left(  c\right)  \Rightarrow\left(  d\right)  $ The fact that a (quasi)
nuclear operator is absolutely summable is the well known fact \cite[3.2.13]%
{AlP} (see also Subsection \ref{subsecPF}).

$\left(  d\right)  \Rightarrow\left(  a\right)  $ Now assume that $S$ is
absolutely summable and all $S|\ell^{2}\left(  2\right)  _{s}$ are positive.
Take $\mathfrak{\zeta}\in L^{\infty}\left(  \Omega\right)  _{+}$. Then
$\mathfrak{\zeta}=w$-$\sum_{s}\mathfrak{\zeta}_{s}$, and
\[
\sum_{s\in\mathfrak{n}}\left\Vert S\mathfrak{\zeta}_{s}\right\Vert \leq
\rho\sup\left\{  \sum_{s\in\mathfrak{n}}\left\vert \left\langle
\mathfrak{\zeta}_{s},\gamma\right\rangle \right\vert :\gamma\in
\operatorname{ball}L^{\infty}\left(  \Omega\right)  ^{\ast}\right\}  \leq
\rho\left\Vert \zeta\right\Vert _{\infty}%
\]
(see Subsection \ref{subsecPF}) holds for some $\rho>0$ and all finite subsets
$\mathfrak{n}\subseteq\Omega$, that is, $\left\{  S\mathfrak{\zeta}_{s}%
:s\in\Omega\right\}  $ is absolutely summable in $K$. Since all $S|\ell
^{2}\left(  2\right)  _{s}$ are positive, it follows that
\[
S\mathfrak{\zeta}=S\left(  w\text{-}\sum_{s}\mathfrak{\zeta}_{s}\right)
=\sum_{s}S\mathfrak{\zeta}_{s}\geq0
\]
holds. Hence $S$ is a positive operator. If $S$ is unital, then $v=S\left(
1_{\Omega}\right)  =S\left(  w\text{-}\sum_{s}e_{s}\right)  =\sum_{s}%
v_{s}=v^{\prime}$, that is, $v=v^{\prime}$.
\end{proof}

\begin{remark}
As we can see from the proof of Proposition \ref{propTech1} that a bounded,
locally positive operator $S:L^{\infty}\left(  \Omega\right)  \rightarrow K$
is positive (and nuclear) automatically.
\end{remark}

\section{The unital measures on the state space\label{secAPPX}}

In this section we introduce the unital measures on the state space of a spin
factor $H$ to associate the positive $L_{2}$-representations for $H$.

\subsection{The unital measures on $X$}

Let $\left(  H,e\right)  $ be a unital, Hilbert $\ast$-space with its state
space $X=S\left(  \mathfrak{c}\right)  $, and let $\mu\in\mathcal{P}\left(
X\right)  $. By Lemma \ref{lemDL11}, $\mu=\delta_{s}+\nu$ holds for a state
$s\in X$ and $\nu\in H^{\perp}\cap\mathcal{M}\left(  X\right)  _{h}$.

\begin{definition}
\label{defKad1}If $\mu\in\mathcal{P}\left(  X\right)  $ with $\kappa^{\ast
}\left(  \mu\right)  =\overline{e}$, then we say that $\mu$ is a unital
measure on $X$. The set of all unital measures on $X$ is denoted by
$\mathcal{U}\left(  X\right)  $.
\end{definition}

In the case of an atomic probability measure $\mu=\sum_{t\in S}c_{t}\delta
_{t}$, $c_{t}\geq0$, $\sum_{t}c_{t}=1$, we have $\mu\in\mathcal{U}\left(
X\right)  $ iff $\sum_{t\in S}c_{t}t_{0}=0$ thanks to (\ref{Atom11}), where
$t_{0}\in\operatorname{ball}H_{h}^{e}$ for $t=\overline{t_{0}}+\overline{e}\in
X$. In particular, $\delta_{e}\in\mathcal{U}\left(  X\right)  $.

\begin{example}
\label{exmpUM32}If $S=F_{0}+e$ with a finite subset $F_{0}\subseteq
\operatorname{ball}H_{h}^{e}$, whose convex hull contains the origin, then
$S=F_{0}+e\subseteq X$ is a finite subset and $\mu=\sum_{t\in S}c_{t}%
\delta_{t}$ is a unital measure on $X$ with its finite support, where
$c_{t}\geq0$, $\sum_{t\in S}c_{t}=1$ and $\sum_{t_{0}\in F_{0}}c_{t}t_{0}=0$
in $H_{h}^{e}$.
\end{example}

Thus $\mathcal{U}\left(  X\right)  =\mathcal{P}\left(  X\right)  \cap\left(
\delta_{e}+H^{\perp}\right)  $, and it is a convex subset of $\mathcal{P}%
\left(  X\right)  $. Moreover,
\[
\mathcal{U}\left(  X\right)  =\mathcal{M}\left(  X\right)  _{+}\cap\left(
\delta_{e}+H^{\perp}\right)  =\mathcal{M}\left(  X\right)  _{+}\cap\left(
\delta_{e}+\left(  H^{\perp}\right)  _{h}\right)
\]
thanks to Corollary \ref{corDL1}.

\subsection{Kadison $L^{2}$-representation and its dual}

Recall that the vector $\ast$-space $L^{1}\left(  X,\mu\right)  $ of $\mu
\in\mathcal{P}\left(  X\right)  $ is identified with the band of
$\mathcal{M}\left(  X\right)  $ generated by $\mu$ (Subsection \ref{subsecARM}%
). In this case, $u=e\left(  \cdot\right)  $ is a unit vector in $L^{1}\left(
X,\mu\right)  $, which represents $\mu$ in $\mathcal{M}\left(  X\right)  $.
The related unital, Hilbert $\ast$-space $\left(  L^{2}\left(  X,\mu\right)
,u\right)  $ is a vector $\ast$-subspace of $L^{1}\left(  X,\mu\right)  $. The
Kadison $\ast$-representation of $H$ and the unital (canonical) linear $\ast
$-map $C\left(  X\right)  \rightarrow L^{2}\left(  X,\mu\right)  $ define a
bounded, unital, linear $\ast$-map $\kappa:H\rightarrow L^{2}\left(
X,\mu\right)  $ called \textit{a Kadison }$L^{2}$\textit{-representation of
}$H$ and denoted again by $\kappa$.

If $\eta\in L^{2}\left(  X,\mu\right)  $ then $\overline{\eta}\in C\left(
X\right)  ^{\ast}=\mathcal{M}\left(  X\right)  $, $\eta^{\ast}\mu
\in\mathcal{M}\left(  X\right)  $ and%
\[
\left\langle h,\overline{\eta}\right\rangle =\left(  h,\eta\right)  =\int
h\left(  t\right)  \eta^{\ast}\left(  t\right)  d\mu=\left\langle h,\eta
^{\ast}\mu\right\rangle
\]
for all $h\in C\left(  X\right)  $, where the inner product is taken in
$L^{2}\left(  X,\mu\right)  $. Thus the dual to $C\left(  X\right)
\rightarrow L^{2}\left(  X,\mu\right)  $ is acting by $\overline{L^{2}\left(
X,\mu\right)  }\rightarrow\mathcal{M}\left(  X\right)  $, $\overline{\eta
}\mapsto\eta^{\ast}\mu$. In particular, we have%
\[
\kappa^{\ast}:\overline{L^{2}\left(  X,\mu\right)  }\rightarrow\overline
{H}\text{ with }\kappa^{\ast}\left(  \overline{\eta}\right)  =\left(
\eta^{\ast}\mu\right)  |H\text{ for all }\eta\in L^{2}\left(  X,\mu\right)  ,
\]
where $H$ is identified with the $\ast$-subspace in $C\left(  X\right)  $
through the Kadison $\ast$-representation of $H$. Thus $\kappa^{\ast
}:\overline{L^{2}\left(  X,\mu\right)  }\rightarrow\overline{H}$ is reduced to
the restriction $\kappa^{\ast}|L^{2}\left(  X,\mu\right)  $ of the exact
(order) quotient mapping $\kappa^{\ast}:\mathcal{M}\left(  X\right)
\rightarrow\overline{H}$ considered above in Corollary \ref{corKad1}.

Now let $\kappa\left(  H\right)  ^{-}$ be the closure of $\kappa\left(
H\right)  $ in $L^{2}\left(  X,\mu\right)  $, and let $P\in\mathcal{B}\left(
L^{2}\left(  X,\mu\right)  \right)  $ be the orthogonal projection onto
$\kappa\left(  H\right)  ^{-}$. Since $\kappa$ is a $\ast$-linear map, it
follows that both $\kappa\left(  H\right)  ^{-}$ and $\kappa\left(  H\right)
^{\perp}$ are $\ast$-subspaces, and $u\in\kappa\left(  H\right)
\subseteq\operatorname{im}\left(  P\right)  $. In particular, $P$ is a unital
linear $\ast$-map. If $\eta\in\kappa\left(  H\right)  ^{\perp}$ for $\eta\in
L^{2}\left(  X,\mu\right)  $, then $\eta\mu\in\mathcal{M}\left(  X\right)  $
and $\left\langle \zeta\left(  \cdot\right)  ,\eta\mu\right\rangle =\left(
\zeta\left(  \cdot\right)  ,\eta\right)  =\left(  \kappa\left(  \zeta\right)
,\eta\right)  =0$ for all $\zeta\in H$, which means that $\eta\mu\in H^{\perp
}$. Hence $L^{2}\left(  X,\mu\right)  \cap H^{\perp}=\kappa\left(  H\right)
^{\perp}$ (up to the canonical identification), where $H^{\perp}$ is the polar
of $H$ in $\mathcal{M}\left(  X\right)  $ (see Corollary \ref{corKad1}). The
orthogonal to $u$ subspace of $\operatorname{im}\left(  P\right)  $ is denoted
by $\operatorname{im}\left(  P\right)  ^{u}$ whereas $\operatorname{im}\left(
P\right)  _{h}^{u}$ denotes the closed real subspace $\operatorname{im}\left(
P\right)  ^{u}\cap L^{2}\left(  X,\mu\right)  _{h}$.

\begin{proposition}
\label{lemUTM11}If $\mu\in\mathcal{P}\left(  X\right)  $ then the Kadison
$L^{2}$\textit{-representation} $\kappa:H\rightarrow L^{2}\left(
X,\mu\right)  $ is a Hilbert-Schmidt operator with $\left\Vert \kappa
\right\Vert _{2}\leq\sqrt{2}$ and $\left\Vert \kappa|H^{e}\right\Vert \leq1$.
The dual operator $\kappa^{\ast}$ is a linear $\ast$-map given by the
following $\overline{H}$-valued integral
\[
\kappa^{\ast}:\overline{L^{2}\left(  X,\mu\right)  }\rightarrow\overline
{H},\quad\kappa^{\ast}\left(  \overline{\eta}\right)  =\overline{\int%
\eta\left(  t\right)  td\mu},\quad\eta\in L^{2}\left(  X,\mu\right)  .
\]
Moreover, the following assertions are equivalent:

$\left(  a\right)  $ $\mu\in\mathcal{U}\left(  X\right)  $;

$\left(  b\right)  $ $\kappa^{\ast}$ is a unital, linear $\ast$-map;

$\left(  c\right)  $ $\kappa\left(  \operatorname{ball}H_{h}^{e}\right)
\subseteq\operatorname{ball}\operatorname{im}\left(  P\right)  _{h}^{u}$.

In this case, we have $\int td\mu=\overline{e}$ and $\operatorname{im}\left(
P\right)  _{h}^{u}=\kappa\left(  H_{h}^{e}\right)  ^{-}$.
\end{proposition}

\begin{proof}
The fact that $\kappa$ is a Hilbert-Schmidt operator is the well known fact
(see below Remark \ref{remIT11}). In the present case, we have
$X=\operatorname{ball}\overline{H_{h}^{e}}+\overline{e}$, and if $F$ is a
(hermitian) Hilbert basis for $H$ containing $e$, then $\kappa=\sum_{f}%
\kappa\left(  f\right)  \odot\overline{f}$ with
\begin{align*}
\left\Vert \kappa\right\Vert _{2}^{2}  &  =\sum_{f}\left\Vert \kappa\left(
f\right)  \right\Vert _{2}^{2}=\sum_{f\neq e}\int\left\vert \left(
f,t\right)  \right\vert ^{2}d\mu+\int\left\vert \left(  e,t\right)
\right\vert ^{2}d\mu=\int\sum_{f\neq e}\left\vert \left(  f,t\right)
\right\vert ^{2}d\mu+1\\
&  \leq\int\left\Vert t_{0}\right\Vert ^{2}d\mu+1\leq2.
\end{align*}
In particular, we have
\[
\left\Vert \kappa\right\Vert _{2}\leq\sqrt{2}\text{\quad and \quad}\sum_{f\neq
e}\left\Vert \kappa\left(  f\right)  \right\Vert _{2}^{2}\leq\int%
_{X}\left\Vert t_{0}\right\Vert ^{2}d\mu\leq\int d\mu=1.
\]
If $\zeta_{0}\in\operatorname{ball}H^{e}$ with its expansion $\zeta_{0}%
=\sum_{f\neq e}\left(  \zeta_{0},f\right)  f$, then
\[
\left\Vert \kappa\left(  \zeta_{0}\right)  \right\Vert _{2}\leq\sum_{f\neq
e}\left\vert \left(  \zeta_{0},f\right)  \right\vert \left\Vert \kappa\left(
f\right)  \right\Vert _{2}\leq\left(  \sum_{f\neq e}\left\vert \left(
\zeta_{0},f\right)  \right\vert ^{2}\right)  ^{1/2}\left(  \sum_{f\neq
e}\left\Vert \kappa\left(  f\right)  \right\Vert _{2}^{2}\right)  ^{1/2}%
\leq\left\Vert \zeta_{0}\right\Vert \leq1,
\]
that is, $\kappa\left(  \zeta_{0}\right)  \in\operatorname{ball}%
\operatorname{im}\left(  P\right)  $. Thus $\left\Vert \kappa|H^{e}\right\Vert
\leq1$.

Further, for the dual operator $\kappa^{\ast}$ we have
\begin{align*}
\left\langle \zeta,\kappa^{\ast}\left(  \overline{\eta}\right)  \right\rangle
&  =\left\langle \zeta,\kappa^{\ast}\left(  \eta^{\ast}\mu\right)
\right\rangle =\left\langle \zeta\left(  \cdot\right)  ,\eta^{\ast}%
\mu\right\rangle =\left(  \zeta\left(  \cdot\right)  ,\eta\right)
=\int\left(  \zeta,t\right)  \eta^{\ast}\left(  t\right)  d\mu=\int\left(
\zeta,\eta\left(  t\right)  t\right)  d\mu\\
&  =\left(  \zeta,\int\eta\left(  t\right)  td\mu\right)  =\left\langle
\zeta,\overline{\int\eta\left(  t\right)  td\mu}\right\rangle ,\quad\zeta
,\eta\in H,
\end{align*}
which means that $\kappa^{\ast}\left(  \overline{\eta}\right)  =\overline
{\int\eta\left(  t\right)  td\mu}$, $\eta\in L^{2}\left(  X,\mu\right)  $. In
particular,
\[
\kappa^{\ast}\left(  \overline{\eta}^{\ast}\right)  =\kappa^{\ast}\left(
\overline{\eta^{\ast}}\right)  =\overline{\int\eta^{\ast}\left(  t\right)
td\mu}=\left(  \overline{\int\eta\left(  t\right)  td\mu}\right)  ^{\ast
}=\kappa^{\ast}\left(  \overline{\eta}\right)  ^{\ast},
\]
for all $\eta\in L^{2}\left(  X,\mu\right)  $, which means that $\kappa^{\ast
}$ is a linear $\ast$-map too.

Now assume that $\mu\in\mathcal{U}\left(  X\right)  $. By Definition
\ref{defKad1}, $\kappa^{\ast}\left(  \mu\right)  =\overline{e}$, and
$\kappa^{\ast}\left(  \overline{u}\right)  =\kappa^{\ast}\left(  u^{\ast}%
\mu\right)  =\int td\mu=\kappa^{\ast}\left(  \mu\right)  =\overline{e}$, that
is, $\kappa^{\ast}:\overline{L^{2}\left(  X,\mu\right)  }\rightarrow
\overline{H}$ is a unital, linear $\ast$-map with $\int td\mu=\overline{e}$,
which proves $\left(  a\right)  \Rightarrow\left(  b\right)  $.

$\left(  b\right)  \Rightarrow\left(  c\right)  $ Suppose that $\kappa^{\ast}$
is a unital, linear $\ast$-map. Take $\zeta_{0}\in H^{e}$ and a (hermitian)
Hilbert basis $F$ for $H$ containing $e$. Then%
\[
\left(  \kappa\left(  \zeta_{0}\right)  ,u\right)  =\int\zeta_{0}\left(
t\right)  d\mu=\left\langle \zeta_{0}\left(  \cdot\right)  ,\mu\right\rangle
=\left\langle \zeta_{0},\kappa^{\ast}\left(  \overline{u}\right)
\right\rangle =\left\langle \zeta_{0}\left(  \cdot\right)  ,\delta
_{e}\right\rangle =\left(  \zeta_{0},e\right)  =0,
\]
that is, $\kappa\left(  \zeta_{0}\right)  \perp u$. Thus $\kappa\left(
H^{e}\right)  \subseteq\operatorname{im}\left(  P\right)  ^{u}$ and
$\kappa\left(  F\backslash\left\{  e\right\}  \right)  \subseteq
\operatorname{im}\left(  P\right)  _{h}^{u}$. Since $\kappa$ is a linear
$\ast$-map and $\left\Vert \kappa|H^{e}\right\Vert \leq1$, we also deduce that
$\kappa\left(  \operatorname{ball}H_{h}^{e}\right)  \subseteq
\operatorname{ball}\operatorname{im}\left(  P\right)  _{h}^{u}$.

$\left(  c\right)  \Rightarrow\left(  a\right)  $ Suppose that the inclusion
above holds. By Lemma \ref{lemDL11}, we have $\mu=\delta_{s}+\nu$ for some
$s\in X$ and $\nu\in H^{\perp}\cap\mathcal{M}\left(  X\right)  _{h}$. But
$s=\overline{\zeta_{0}}+\overline{e}$ for some $\zeta_{0}\in
\operatorname{ball}H_{h}^{e}$. By assumption, $\kappa\left(  \zeta_{0}\right)
\in\operatorname{ball}\operatorname{im}\left(  P\right)  _{h}^{u}$. It follows
that $\zeta_{0}\left(  \cdot\right)  \perp u$ holds in $L^{2}\left(
X,\mu\right)  $, and
\[
\left\Vert \zeta_{0}\right\Vert ^{2}=\left(  \zeta_{0},\zeta_{0}+e\right)
=\left\langle \zeta_{0},s\right\rangle =\zeta_{0}\left(  s\right)
=\left\langle \zeta_{0}\left(  \cdot\right)  ,\delta_{s}\right\rangle
=\left\langle \zeta_{0}\left(  \cdot\right)  ,\mu\right\rangle =\left(
\zeta_{0}\left(  \cdot\right)  ,u\right)  =0,
\]
that is, $\zeta_{0}=0$. Hence $s=e$ or $\mu=\delta_{e}+\nu$, which means that
$\mu\in\mathcal{U}\left(  X\right)  $ (see Definition \ref{defKad1}).

Finally, prove that $\operatorname{im}\left(  P\right)  _{h}^{u}=\kappa\left(
H_{h}^{e}\right)  ^{-}$ whenever $\mu$ is unital. Take $\theta\in
\operatorname{im}\left(  P\right)  _{h}^{u}$. Since $\kappa\left(  H\right)  $
is dense in $\operatorname{im}\left(  P\right)  $ and $\kappa$ is a linear
$\ast$-map, it follows that $\theta=\lim_{n}\zeta_{n}\left(  \cdot\right)  $
for a certain sequence $\left(  \zeta_{n}\right)  _{n}\subseteq H_{h}$. But
$\zeta_{n}\left(  \cdot\right)  =\zeta_{n,0}\left(  \cdot\right)  +r_{n}u$
with $\zeta_{n,0}\left(  \cdot\right)  \perp u$ ($\zeta_{n,0}\in H_{h}^{e}$),
$r_{n}\in\mathbb{R}$, and $\lim_{n}r_{n}=\lim_{n}\left(  \zeta_{n,0}\left(
\cdot\right)  ,u\right)  +r_{n}\left(  u,u\right)  =\lim_{n}\left(  \zeta
_{n}\left(  \cdot\right)  ,u\right)  =\left(  \theta,u\right)  =0$. Hence
$\theta=\lim_{n}\zeta_{n,0}\left(  \cdot\right)  \in\kappa\left(  H_{h}%
^{e}\right)  ^{-}$.
\end{proof}

\begin{remark}
\label{remKad1}Notice also that $\left\Vert \kappa^{\ast}\left(
\overline{\eta}\right)  \right\Vert \leq\int\left\vert \eta\right\vert
\left\Vert t\right\Vert d\mu\leq\sqrt{2}\left\Vert \eta\right\Vert _{1}%
\leq\sqrt{2}\left\Vert \eta\right\Vert _{2}$ for all $\eta\in L^{2}\left(
X,\mu\right)  $. If $\mu\in\mathcal{U}\left(  X\right)  $, then $\left\Vert
\kappa\left(  \zeta\right)  \right\Vert _{2}^{2}=\left\Vert \zeta_{0}\left(
\cdot\right)  +ru\right\Vert _{2}^{2}=\left\Vert \kappa\left(  \zeta
_{0}\right)  \right\Vert _{2}^{2}+r^{2}\leq\left\Vert \zeta_{0}\right\Vert
^{2}+r^{2}=\left\Vert \zeta\right\Vert ^{2}$ for all $\zeta\in H_{h}$ thanks
to Proposition \ref{lemUTM11}. In particular, $\left\Vert \kappa
|H_{h}\right\Vert \leq1$ whenever $\mu$ is unital.
\end{remark}

As above, fix $\mu\in\mathcal{P}\left(  X\right)  $. Put
\[
\mathfrak{c}_{\mu}=\left\{  \zeta\in H_{h}:\left\Vert \zeta_{0}\left(
\cdot\right)  \right\Vert _{2}\leq\left(  \zeta,e\right)  \right\}
\]
to be a new cone in $H$ induced from $L^{2}\left(  X,\mu\right)  $ through the
Kadison $L^{2}$-representation $\kappa$ of $\mu$.

\begin{lemma}
\label{lemUTM2}If $\mu\in\mathcal{U}\left(  X\right)  $ then $\kappa
:H\rightarrow L^{2}\left(  X,\mu\right)  $ is a unital positive mapping in the
sense of $\kappa\left(  \mathfrak{c}\right)  \subseteq L^{2}\left(
X,\mu\right)  _{+}$. In this case, the cone $\mathfrak{c}_{\mu}$ is a unital
cone containing $\mathfrak{c}$, $P$ is a unital positive projection (a
conditional expectation), and the equality
\[
\kappa\left(  \mathfrak{c}_{\mu}\right)  ^{-}=\operatorname{im}\left(
P\right)  \cap L^{2}\left(  X,\mu\right)  _{+}%
\]
holds.
\end{lemma}

\begin{proof}
Take $\zeta=\zeta_{0}+re\in\mathfrak{c}$ with $\zeta_{0}\in H_{h}^{e}$ and
$\left\Vert \zeta_{0}\right\Vert \leq r$ (see Subsection \ref{subsecUc}). Note
that $\kappa\left(  \zeta\right)  =\kappa\left(  \zeta_{0}\right)  +ru$,
$\kappa\left(  \zeta_{0}\right)  =\zeta_{0}\left(  \cdot\right)
\in\operatorname{im}\left(  P\right)  _{h}^{u}$ and $\kappa\left(
\operatorname{ball}H_{h}^{e}\right)  \subseteq\operatorname{ball}%
\operatorname{im}\left(  P\right)  _{h}^{u}$ by virtue of Proposition
\ref{lemUTM11}. Then $\left\Vert \zeta_{0}\left(  \cdot\right)  \right\Vert
_{2}\leq\left\Vert \zeta_{0}\right\Vert \leq r$ , that is, $\zeta
\in\mathfrak{c}_{\mu}$. Thus $\mathfrak{c\subseteq c}_{\mu}$ and
$\mathfrak{c}_{\mu}$ turns out to be a unital cone in $\left(  H,e\right)  $.
Prove that $\kappa\left(  \mathfrak{c}_{\mu}\right)  \subseteq L^{2}\left(
X,\mu\right)  _{+}$. Take $\zeta=\zeta_{0}+re\in\mathfrak{c}_{\mu}$. By
Proposition \ref{lemUTM11}, $\kappa\left(  \zeta_{0}\right)  \perp u$ and
\[
\left\Vert \zeta_{0}\left(  \cdot\right)  \right\Vert _{2}\leq\left(
\zeta,e\right)  =\left\langle \zeta\left(  \cdot\right)  ,\delta
_{e}\right\rangle =\left\langle \zeta\left(  \cdot\right)  ,\mu\right\rangle
=\left(  \zeta\left(  \cdot\right)  ,u\right)  ,
\]
which means that $\kappa\left(  \zeta\right)  \in L^{2}\left(  X,\mu\right)
_{+}$. Thus $\kappa\left(  \mathfrak{c}\right)  \subseteq\kappa\left(
\mathfrak{c}_{\mu}\right)  \subseteq L^{2}\left(  X,\mu\right)  _{+}$ and
$\kappa$ turns out to be a unital positive mapping. If $\eta=\eta_{0}+ru\in
L^{2}\left(  X,\mu\right)  _{+}$ then $P\left(  u\right)  =u$, $P\left(
\eta\right)  =P\left(  \eta_{0}\right)  +ru\in L^{2}\left(  X,\mu\right)
_{h}$, $\left(  P\left(  \eta_{0}\right)  ,u\right)  =\left(  \eta
_{0},u\right)  =0$ in $L^{2}\left(  X,\mu\right)  $, and $\left\Vert P\left(
\eta_{0}\right)  \right\Vert _{2}\leq\left\Vert \eta_{0}\right\Vert _{2}\leq
r$, which means that $P$ is a unital positive projection onto $\kappa\left(
H\right)  ^{-}$.

Finally, prove that $\operatorname{im}\left(  P\right)  \cap L^{2}\left(
X,\mu\right)  _{+}=\kappa\left(  \mathfrak{c}_{\mu}\right)  ^{-}$. Take
$\eta=\eta_{0}+ru\in\operatorname{im}\left(  P\right)  \cap L^{2}\left(
X,\mu\right)  _{+}$ with $\eta_{0}\in\operatorname{im}\left(  P\right)
_{h}^{u}$, $\left\Vert \eta_{0}\right\Vert _{2}\leq r$, and prove that
$\eta\in\kappa\left(  \mathfrak{c}_{\mu}\right)  ^{-}$. Since $\eta=\lim
_{n}\left(  1-n^{-1}\right)  \eta_{0}+ru$, we can assume that $\left\Vert
\eta_{0}\right\Vert _{2}<r$. By Proposition \ref{lemUTM11}, $\eta_{0}\in
\kappa\left(  H_{h}^{e}\right)  ^{-}$, therefore $\eta=\lim_{n}\zeta
_{0,n}\left(  \cdot\right)  +ru$ for some $\left(  \zeta_{0,n}\right)
_{n}\subseteq H_{h}^{e}$ with $\eta_{0}=\lim_{n}\zeta_{0,n}\left(
\cdot\right)  $. But $\lim_{n}\left\Vert \zeta_{0,n}\left(  \cdot\right)
\right\Vert _{2}=\left\Vert \eta_{0}\right\Vert _{2}<r$, therefore we can
assume that $\left\Vert \zeta_{0,n}\left(  \cdot\right)  \right\Vert _{2}<r$
for all $n$. Thus $\zeta_{n}=\zeta_{0,n}+re\in\mathfrak{c}_{\mu}$ and
$\eta=\lim_{n}\zeta_{n}\left(  \cdot\right)  =\lim_{n}\kappa\left(  \zeta
_{n}\right)  \in\kappa\left(  \mathfrak{c}_{\mu}\right)  ^{-}$.
\end{proof}

The state space of $L^{2}\left(  X,\mu\right)  _{+}$ is investigated in the
Appendix Subsection \ref{subsecSSL}.

\subsection{The root space of a unital measure\label{subsecUSL}}

As above, consider the Kadison $L^{2}$-representation $\kappa:H\rightarrow
L^{2}\left(  X,\mu\right)  $ of $\mu\in\mathcal{U}\left(  X\right)  $, which
is a unital, positive map (see Lemma \ref{lemUTM2}). Actually, it defines a
unital positive map into the unital Hilbert $\ast$-subspace $\operatorname{im}%
P$. Based on Proposition \ref{propKom1}, we conclude that $\kappa$ is given by
a unital $\operatorname{im}P$-support $\sigma=\left\{  \sigma_{\chi}:\chi\in
B\right\}  \subseteq H_{h}$, where $B$ is a (hermitian) Hilbert basis for
$\operatorname{im}P$ containing $u$. Thus $\left\{  \sigma_{\chi}:\chi\neq
u\right\}  \subseteq H_{h}^{e}$ and $\left(  \kappa\left(  \zeta\right)
,\chi\right)  =\left(  \zeta\left(  \cdot\right)  ,\chi\right)  =\left(
\zeta,\sigma_{\chi}\right)  $, $\zeta\in H$, $\chi\in B$, which means that
$\sigma_{\chi}=\kappa^{\ast}\left(  \chi\right)  $, $\chi\in B$, or
$\sigma=\kappa^{\ast}\left(  B\right)  $. In particular, $\sigma_{u}%
=\kappa^{\ast}\left(  u\right)  =e$, for $\mu$ is unital.

Put $S=\left\{  \overline{\sigma_{\chi}}+\overline{e}:\chi\neq u\right\}
\cup\left\{  \overline{e}\right\}  $. By Lemma \ref{lemUTM2}, we have
\[
S=\kappa^{\ast}\left(  \left\{  \overline{\chi}+\overline{u}:\chi\neq
u\right\}  \cup\left\{  \overline{u}\right\}  \right)  \subseteq\kappa^{\ast
}\left(  S\left(  L^{2}\left(  X,\mu\right)  _{+}\right)  \right)
\subseteq\kappa^{\ast}\left(  \overline{L^{2}\left(  X,\mu\right)  }%
_{+}\right)  \subseteq\overline{\mathfrak{c}}%
\]
(see also below Theorem \ref{thUTM1} from the Appendix Section \ref{secApp}).
Therefore $S\subseteq X$ and $\left\{  \sigma_{\chi}:\chi\neq u\right\}
\subseteq\operatorname{ball}H_{h}^{e}$. Thus $\sigma\subseteq
\operatorname{ball}H_{h}$, and
\[
\sum_{s\in S\backslash e}\left\langle \zeta_{0}\left(  \cdot\right)
,\delta_{s}\right\rangle ^{2}=\sum_{\chi\neq u}\left(  \zeta_{0},\sigma_{\chi
}\right)  ^{2}\leq\left\Vert \zeta_{0}\right\Vert ^{2},\quad\zeta_{0}\in
H_{h}^{e}%
\]
holds (see Remark \ref{remUHS}). Moreover, taking into account that $\kappa
\in\mathcal{B}^{2}\left(  H,L^{2}\left(  X,\mu\right)  \right)  $ (see
Proposition \ref{lemUTM11}), we conclude that $\sigma$ is of type $2$ (see
Remark \ref{remHSop}) with $\sum_{\chi}\left\Vert \sigma_{\chi}\right\Vert
^{2}=\sum_{\chi}\left\Vert \kappa^{\ast}\chi\right\Vert ^{2}\leq\left\Vert
\kappa\right\Vert _{2}^{2}\leq2$.

Now we define
\[
H\left(  \mu\right)  =\operatorname{im}\left(  \kappa^{\ast}\right)  _{h}%
\]
to be a real subspace in $H_{h}$ called \textit{the root space of }$\mu$.
Since $\kappa^{\ast}=\kappa^{\ast}P$ and $\kappa\left(  H\right)  $ is dense
in $\operatorname{im}\left(  P\right)  $, we conclude that $H\left(
\mu\right)  =\kappa^{\ast}\left(  \operatorname{im}\left(  P\right)
_{h}\right)  $, and $\sigma=\kappa^{\ast}\left(  B\right)  \subseteq H\left(
\mu\right)  $. Actually, $\kappa^{\ast}:\operatorname{im}\left(  P\right)
_{h}\rightarrow H\left(  \mu\right)  $ is injective. Indeed, if $\sum_{\chi\in
B}\alpha_{\chi}\sigma_{\chi}=0$ in $H\left(  \mu\right)  $ for some $\eta
=\sum_{\chi\in B}\alpha_{\chi}\chi\in\operatorname{im}\left(  P\right)  $,
then $0=\left(  \zeta,\sum_{\chi}\alpha_{\chi}\sigma_{\chi}\right)  =\left(
\zeta\left(  \cdot\right)  ,\eta\right)  $ for all $\zeta\in H$, that is,
$\eta\perp\kappa\left(  H\right)  $. It follows that $\eta\perp
\operatorname{im}\left(  P\right)  $, therefore $\eta=0$.

Thus, for every $\zeta\in H\left(  \mu\right)  $ there corresponds a unique
$\zeta^{\prime}\in\operatorname{im}\left(  P\right)  _{h}$ such that
$\zeta=\kappa^{\ast}\left(  \zeta^{\prime}\right)  $. Put
\[
\left\Vert \zeta\right\Vert _{\mu}=\left\Vert \zeta^{\prime}\right\Vert
_{2},\quad\zeta\in H\left(  \mu\right)  ,
\]
to be a norm on $H\left(  \mu\right)  $ such that $\left\Vert \zeta\right\Vert
\leq\left\Vert \kappa^{\ast}\right\Vert \left\Vert \zeta\right\Vert _{\mu}%
\leq\sqrt{2}\left\Vert \zeta\right\Vert _{\mu}$ for all $\zeta\in H\left(
\mu\right)  $ (see Remark \ref{remKad1}).

\begin{lemma}
\label{lemL111}Take $\zeta\in H_{h}$. Then $\zeta\in H\left(  \mu\right)  $
iff $\zeta=\sum_{\chi}\alpha_{\chi}\sigma_{\chi}$ is a sum of an absolutely
convergent series in $H$ for a certain $\alpha=\left(  \alpha_{\chi}\right)
_{\chi}\in\ell^{2}\left(  B\right)  _{h}$. In this case, $\zeta^{\prime}%
=\sum_{\chi}\alpha_{\chi}\chi$ and $\left\Vert \zeta\right\Vert _{\mu
}=\left\Vert \alpha\right\Vert _{2}$.
\end{lemma}

\begin{proof}
Note that $\zeta\in H\left(  \mu\right)  $ iff $\zeta=\kappa^{\ast}\left(
\zeta^{\prime}\right)  $ for some $\zeta^{\prime}\in\operatorname{im}\left(
P\right)  _{h}$. But $\zeta^{\prime}=\sum_{\chi}\alpha_{\chi}\chi$ has a
unique expansion through the basis $B$ such that $\left\Vert \zeta\right\Vert
_{\mu}=\left\Vert \zeta^{\prime}\right\Vert _{2}=\left\Vert \alpha\right\Vert
_{2}$, where $\alpha=\left(  \alpha_{\chi}\right)  _{\chi}\in\ell^{2}\left(
B\right)  _{h}$. It follows that $\zeta=\sum_{\chi}\alpha_{\chi}\sigma_{\chi}$
and%
\begin{align*}
\sum_{\chi}\left\Vert \alpha_{\chi}\sigma_{\chi}\right\Vert  &  =\sum_{\chi
}\left\vert \alpha_{\chi}\right\vert \left\Vert \sigma_{\chi}\right\Vert
\leq\left(  \sum_{\chi}\left\vert \alpha_{\chi}\right\vert ^{2}\right)
^{1/2}\left(  \sum_{\chi}\left\Vert \sigma_{\chi}\right\Vert ^{2}\right)
^{1/2}=\left\Vert \alpha\right\Vert _{2}\left(  \sum_{\chi}\left\Vert
\kappa^{\ast}\chi\right\Vert ^{2}\right)  ^{1/2}\\
&  \leq\left\Vert \alpha\right\Vert _{2}\left\Vert \kappa\right\Vert _{2}%
\leq\sqrt{2}\left\Vert \alpha\right\Vert _{2}<\infty,
\end{align*}
which means that $\zeta$ is a sum of an absolutely convergent series in $H$.
\end{proof}

\subsection{$L^{2}$-factorable maps}

Let $\left(  K,v\right)  $ be another operator Hilbert system with its
hermitian basis $G$ containing $v$ and the unital cone $\mathfrak{k}$. If
$T:\left(  H,e\right)  \rightarrow\left(  K,v\right)  $ is a unital positive
map, then it is given by a unital $K$-support $h\subseteq H_{h}$. Thus
$h=\left\{  h_{g}:g\in G\right\}  \subseteq H_{h}$ is a bounded family with
the property $\left\{  h_{g}:g\neq v\right\}  \subseteq H_{h}^{e}$, $h_{v}%
\in\mathfrak{c}$, $\left(  h_{v},e\right)  =1$, and
\[
\sum_{g\neq v}\left(  \zeta,h_{g}\right)  ^{2}\leq\left(  \zeta,h_{v}\right)
^{2}\quad\text{for all\quad}\zeta\in\mathfrak{c}%
\]
(see Definition \ref{defHsH}). In this case, $T\zeta=\sum_{g}\left(
\zeta,h_{g}\right)  g$, $\zeta\in H$. We say that $T$ is $L^{2}\left(
X,\mu\right)  $\textit{-factorable map} for some $\mu\in\mathcal{P}\left(
X\right)  $ if $T=S\kappa$ for a certain $S\in\mathcal{B}\left(  L^{2}\left(
X,\mu\right)  ,H\right)  $. Taking into account $\kappa\in\mathcal{B}%
^{2}\left(  H,L^{2}\left(  X,\mu\right)  \right)  $, we conclude that
$T=S\kappa\in\mathcal{B}^{2}\left(  H,K\right)  $. Based on Remark
\ref{remHSop}, we obtain that $h$ is of type $2$ automatically.

\begin{lemma}
\label{lemL12}Let $T:\left(  H,e\right)  \rightarrow\left(  K,v\right)  $ be a
unital positive mapping given by a unital $K$-support $h\subseteq H_{h}$, and
let $\mu\in\mathcal{U}\left(  X\right)  $. If $T=S\kappa$ for a positive,
linear map $S:L^{2}\left(  X,\mu\right)  \rightarrow K$, then $h\subseteq
H\left(  \mu\right)  $ and $\sup\left\Vert h\right\Vert _{\mu}<\infty$.
\end{lemma}

\begin{proof}
Since $T=SP\kappa$ and $P$ is a positive projection (see Lemma \ref{lemUTM2}),
we can assume that $S=S_{m}$ for a certain $K$-support $m=\left\{  m_{g}:g\in
G\right\}  $ in $\operatorname{im}\left(  P\right)  $, where $m_{g}\perp u$,
$g\neq v$ and $m_{v}=m_{v}^{u}+u$ with $m_{v}^{u}\in\operatorname{ball}%
\operatorname{im}\left(  P\right)  _{h}^{u}$ (see Proposition \ref{propKom1}).
Then
\[
h_{g}=T^{\ast}g=\kappa^{\ast}S^{\ast}g=\kappa^{\ast}\left(  m_{g}\right)
=\kappa^{\ast}\left(  \sum_{\chi\in B}\left(  m_{g},\chi\right)  \chi\right)
=\sum_{\chi\in B}\left(  m_{g},\chi\right)  \kappa^{\ast}\left(  \chi\right)
=\sum_{\chi\in B}\left(  m_{g},\chi\right)  \sigma_{\chi},
\]
where $B$ is a hermitian Hilbert basis for $\operatorname{im}P$ containing
$u$, and $\sigma=\left\{  \sigma_{\chi}:\chi\in B\right\}  $ is the unital
$\operatorname{im}P$-support for $\kappa$. By Lemma \ref{lemL111}, there is a
unique $h_{g}^{\prime}\in\operatorname{im}\left(  P\right)  _{h}$ such that
$\kappa^{\ast}\left(  h_{g}^{\prime}\right)  =h_{g}$. Notice that
$h_{g}^{\prime}=m_{g}$ and $\left\Vert h_{g}\right\Vert _{\mu}^{2}=\sum_{\chi
}\left(  m_{g},\chi\right)  ^{2}=\left\Vert m_{g}\right\Vert _{2}^{2}<\infty$.
If $g\neq v$ then $h_{g}=\sum_{\chi\neq u}\left(  m_{g},\chi\right)
\sigma_{\chi}\in H\left(  \mu\right)  \cap H_{h}^{e}$, whereas $h_{v}%
=\sum_{\chi\neq u}\left(  m_{v}^{u},\chi\right)  \sigma_{\chi}+e$ (recall that
$\sigma_{u}=e$). Hence $h\subseteq H\left(  \mu\right)  $ and $\sup\left\Vert
h\right\Vert _{\mu}=\sup\left\Vert m\right\Vert _{2}<\infty$.
\end{proof}

Notice that $T$ is $L^{2}\left(  X,\mu\right)  $-factorable iff $\left\Vert
T\zeta\right\Vert \leq C\left\Vert \zeta\left(  \cdot\right)  \right\Vert
_{2}$, $\zeta\in H$ for some positive constant $C$. In particular, $T$
transforms $\left\Vert \cdot\right\Vert _{2}$-bounded sequences from $H$ to
bounded sequences in $K$.

\begin{lemma}
\label{lemL13}Let $T:\left(  H,e\right)  \rightarrow\left(  K,v\right)  $ be a
unital positive mapping given by a unital $K$-support $h\subseteq H_{h}$,
which transforms $\left\Vert \cdot\right\Vert _{2}$-bounded sequences from $H$
to bounded sequences in $K$ for some $\mu\in\mathcal{U}\left(  X\right)  $. If
$h\subseteq H\left(  \mu\right)  $ with $\sup\left\Vert h\right\Vert _{\mu
}<\infty$, then $T=S\kappa$ is $L^{2}$-factorable for a certain unital, linear
map $S:L^{2}\left(  X,\mu\right)  \rightarrow K$.
\end{lemma}

\begin{proof}
Since $h\subseteq H\left(  \mu\right)  $, it follows that $h_{g}=\sum_{\chi
}\alpha_{g,\chi}\sigma_{\chi}$ with $\alpha_{g}=\left(  \alpha_{g,\chi
}\right)  _{\chi}\in\ell^{2}\left(  B\right)  _{h}$, $\left\Vert
h_{g}\right\Vert _{\mu}=\left\Vert \alpha_{g}\right\Vert _{2}$ thanks to Lemma
\ref{lemL111}. Since $\left\{  h_{g}:g\neq u\right\}  \subseteq H_{h}^{e}$ and
$\left(  h_{u},e\right)  =1$, it follows that $\alpha_{g,u}=0$, $g\neq v$, and
$\alpha_{v,u}=1$. Put $m_{g}=\sum_{\chi}\alpha_{g,\chi}\chi\in
\operatorname{im}\left(  P\right)  _{h}$, $g\in G$, and $m=\left\{  m_{g}:g\in
G\right\}  $. Then $m_{g}=h_{g}^{\prime}$ and $\left\Vert h_{g}\right\Vert
_{\mu}=\left\Vert m_{g}\right\Vert _{2}$ for all $g$ (see Lemma \ref{lemL111}%
). Notice that $\left\{  m_{g}:g\neq v\right\}  \subseteq\operatorname{im}%
\left(  P\right)  _{h}^{u}$ and $m_{v}=m_{v}^{u}+u$ with $m_{v}^{u}=\sum
_{\chi\neq u}\alpha_{v,\chi}\chi\in\operatorname{im}\left(  P\right)  _{h}%
^{u}$. Moreover, $\sup\left\Vert m\right\Vert _{2}=\sup\left\{  \left\Vert
\alpha_{g}\right\Vert _{2}:g\in G\right\}  =\sup\left\Vert h\right\Vert _{\mu
}<\infty$, that is, $m$ is a bounded family in $L^{2}\left(  X,\mu\right)
_{h}$ with $\kappa^{\ast}\left(  m\right)  =h$. Take $\theta\in
\operatorname{im}\left(  P\right)  $. Then $\theta=\lim_{n}\zeta_{n}\left(
\cdot\right)  $ for a certain sequence $\left(  \zeta_{n}\right)
_{n}\subseteq H$. Thus $\left(  \zeta_{n}\right)  _{n}$ is a $\left\Vert
\cdot\right\Vert _{2}$-bounded sequence in $H$. By assumption, $\left(
T\zeta_{n}\right)  _{n}$ is a bounded sequence in $K$. Put $S\left(
\theta\right)  =\sum_{g}\left(  \theta,m_{g}\right)  g$ to be an element of
$K$. Using again Lemma \ref{lemL111} and the lowersemicontinuity argument, we
deduce that%
\begin{align*}
\left\Vert S\left(  \theta\right)  \right\Vert ^{2}  &  =\sum_{g}\left\vert
\left(  \theta,m_{g}\right)  \right\vert ^{2}=\sum_{g}\lim_{n}\left\vert
\left(  \zeta_{n}\left(  \cdot\right)  ,m_{g}\right)  \right\vert ^{2}\leq
\lim\inf_{n}\sum_{g}\left\vert \left(  \zeta_{n}\left(  \cdot\right)
,m_{g}\right)  \right\vert ^{2}\\
&  =\lim\inf_{n}\sum_{g}\left\vert \left(  \zeta_{n},h_{g}\right)  \right\vert
^{2}=\lim\inf_{n}\left\Vert T\zeta_{n}\right\Vert ^{2}<\infty.
\end{align*}
For every finite subset $\mathfrak{n}\subseteq G$, the finite rank operator
$S_{\mathfrak{n}}=\sum_{g\in\mathfrak{n}}g\odot\overline{m_{g}}$ is bounded
and $\lim_{\mathfrak{n}}S_{\mathfrak{n}}\left(  \theta\right)  =S\left(
\theta\right)  $ for all $\theta\in\operatorname{im}\left(  P\right)  $. By
the Uniform Boundedness Principle, we obtain that $S\in\mathcal{B}\left(
L^{2}\left(  X,\mu\right)  ,H\right)  $ with $S=SP$. Moreover, $S\left(
\kappa\left(  \zeta\right)  \right)  =\sum_{g}\left(  \zeta\left(
\cdot\right)  ,m_{g}\right)  g=\sum_{g}\left(  \zeta,h_{g}\right)  g=T\left(
\zeta\right)  $ for all $\zeta\in H$.
\end{proof}

Thus, the root space $H\left(  \mu\right)  $ plays a key role in the $L^{2}%
$-factorization problem. Notice that the unital $\ast$-linear map $S$ from
Lemma \ref{lemL13} may not be positive being just $\kappa\left(
\mathfrak{c}\right)  ^{-}$-positive. But that is the case of an exact measure
$\mu$ on $X$ that we introduce below.

\section{Positive $L^{2}$-factorizations}

In this section we analyze Pietsch type factorization for the positive maps
between the spin factors using the classical $L^{2}$-spaces.

\subsection{The exact measures on $X$}

Let $\mu\in\mathcal{U}\left(  X\right)  $. The inclusion $\kappa\left(
\operatorname{ball}H_{h}\right)  ^{-}\subseteq\operatorname{ball}%
\operatorname{im}\left(  P\right)  _{h}$ holds for the Kadison $L^{2}%
$-representation $\kappa:H\rightarrow L^{2}\left(  X,\mu\right)  $ by
Proposition \ref{lemUTM11} (see also Remark \ref{remKad1}).

\begin{definition}
\label{defKad2}A unital measure $\mu$ on $X$ is said to be an exact measure on
$X$ if the reverse inclusion $\operatorname{ball}\operatorname{im}\left(
P\right)  _{h}\subseteq\kappa\left(  \operatorname{ball}H_{h}\right)  ^{-}$ holds.
\end{definition}

Thus $\mu$ is exact iff $\operatorname{ball}\operatorname{im}\left(  P\right)
_{h}=\kappa\left(  \operatorname{ball}H_{h}\right)  ^{-}$, and in this case
$\left\Vert \kappa|H_{h}\right\Vert =1$.

\begin{proposition}
\label{propEXM1}Let $\mu\in\mathcal{U}\left(  X\right)  $. The following
conditions are equivalent:

$\left(  i\right)  $ $\mu$ is exact;

$\left(  ii\right)  $ the inclusion $\operatorname{ball}\operatorname{im}%
\left(  P\right)  _{h}^{u}\subseteq\kappa\left(  \operatorname{ball}H_{h}%
^{e}\right)  ^{-}$ holds;

$\left(  iii\right)  $ the equality $\operatorname{im}\left(  P\right)  \cap
L^{2}\left(  X,\mu\right)  _{+}=\kappa\left(  \mathfrak{c}\right)  ^{-}$ for
the cones holds.

In this case, $\dim\kappa\left(  H\right)  <\infty$, $\left\Vert \kappa^{\ast
}\left(  \eta_{0}\right)  \right\Vert =\left\Vert \eta_{0}\right\Vert _{2}$
for every $\eta_{0}\in\operatorname{im}\left(  P\right)  _{h}^{u}$, and
$\left\Vert s_{0}\right\Vert =\left\Vert s_{0}^{\prime}\right\Vert _{2}$
whenever $s=s_{0}+e$ is a $\mu$-mass in $X$.
\end{proposition}

\begin{proof}
$\left(  i\right)  \Rightarrow\left(  ii\right)  $ Suppose that $\mu$ is
exact. Take $\eta_{0}\in\operatorname{im}\left(  P\right)  _{h}^{u}$ with
$\left\Vert \eta_{0}\right\Vert _{2}<1$. By Definition \ref{defKad2},
$\eta_{0}=\lim_{n}\kappa\left(  \zeta_{n}\right)  $ for a sequence $\left\{
\zeta_{n}\right\}  \subseteq\operatorname{ball}H_{h}$. But $\zeta_{n}%
=\zeta_{n,0}+r_{n}e$ with $\zeta_{n,0}\in\operatorname{ball}H_{h}^{e}$ for all
$n$. Therefore $\eta_{0}=\lim_{n}\zeta_{n}\left(  \cdot\right)  =\lim_{n}%
\zeta_{n,0}\left(  \cdot\right)  +r_{n}u$ with $\left\{  \zeta_{n,0}\left(
\cdot\right)  \right\}  \subseteq\kappa\left(  \operatorname{ball}H_{h}%
^{e}\right)  \subseteq\operatorname{ball}\operatorname{im}\left(  P\right)
_{h}^{u}$ (see Proposition \ref{lemUTM11}) and $\lim r_{n}=\lim_{n}\left(
\zeta_{n}\left(  \cdot\right)  ,u\right)  =\left(  \eta_{0},u\right)  =0$,
that is, $\eta_{0}=\lim_{n}\zeta_{n,0}\left(  \cdot\right)  $ and $\eta_{0}%
\in\kappa\left(  \operatorname{ball}H_{h}^{e}\right)  ^{-}$. Hence
$\operatorname{ball}\operatorname{im}\left(  P\right)  _{h}^{u}\subseteq
\kappa\left(  \operatorname{ball}H_{h}^{e}\right)  ^{-}$.

$\left(  ii\right)  \Rightarrow\left(  i\right)  $ Conversely, suppose that
$\operatorname{ball}\operatorname{im}\left(  P\right)  _{h}^{u}\subseteq
\kappa\left(  \operatorname{ball}H_{h}^{e}\right)  ^{-}$ holds. Then
$\kappa:H_{h}^{e}\rightarrow\operatorname{im}\left(  P\right)  _{h}^{u}$ turns
out to be an open map thanks to the Open Mapping Theorem. But it is a compact
operator by virtue of Proposition \ref{lemUTM11}. It follows that
$\dim\operatorname{im}\left(  P\right)  _{h}^{u}<\infty$, which in turn
implies that $\dim\operatorname{im}\left(  P\right)  <\infty$. Thus
$\operatorname{im}\left(  P\right)  =\kappa\left(  H\right)  ^{-}%
=\kappa\left(  H\right)  $ with $\dim\kappa\left(  H\right)  <\infty$.

To prove the inclusion $\operatorname{ball}\operatorname{im}\left(  P\right)
_{h}\subseteq\kappa\left(  \operatorname{ball}H_{h}\right)  ^{-}$ (see
Definition \ref{defKad2}), we take $\theta\in\operatorname{im}\left(
P\right)  _{h}$ with $\left\Vert \theta\right\Vert _{2}<1$. Since
$\operatorname{im}\left(  P\right)  =\kappa\left(  H\right)  $ and $\kappa$ is
a unital $\ast$-map, we can assume that $\theta=\zeta\left(  \cdot\right)  $
for some $\zeta\in H_{h}$. But $\zeta=\zeta_{0}+re$ with $\zeta_{0}\in
H_{h}^{e}$ and $r\in\mathbb{R}$. It follows that $\theta=\zeta_{0}\left(
\cdot\right)  +ru$ with $\zeta_{0}\left(  \cdot\right)  \in\kappa\left(
H_{h}^{e}\right)  $. Since $\mu$ is unital, it follows that $\kappa\left(
H_{h}^{e}\right)  \subseteq\operatorname{im}\left(  P\right)  _{h}^{u}$ (see
Proposition \ref{lemUTM11}) and $\left\Vert \zeta_{0}\left(  \cdot\right)
\right\Vert _{2}^{2}+r^{2}=\left\Vert \theta\right\Vert _{2}^{2}<1$, that is,
$\zeta_{0}\left(  \cdot\right)  \in\sqrt{1-r^{2}}\operatorname{ball}%
\operatorname{im}\left(  P\right)  _{h}^{u}$. By assumption ($ii$), we have
$\sqrt{1-r^{2}}\operatorname{ball}\operatorname{im}\left(  P\right)  _{h}%
^{u}\subseteq\sqrt{1-r^{2}}\kappa\left(  \operatorname{ball}H_{h}^{e}\right)
^{-}$. In particular, $\zeta_{0}\left(  \cdot\right)  =\lim_{n}\zeta
_{0,n}\left(  \cdot\right)  $ for some sequence $\left(  \zeta_{0,n}\right)
_{n}\subseteq\sqrt{1-r^{2}}\operatorname{ball}H_{h}^{e}$. It follows that
$\theta=\lim_{n}\zeta_{n}\left(  \cdot\right)  $ with $\zeta_{n}=\zeta
_{0,n}+re$. Notice that $\left\Vert \zeta_{n}\right\Vert ^{2}=\left\Vert
\zeta_{0,n}\right\Vert ^{2}+r^{2}\leq1$, that is, $\left\{  \zeta_{n}\left(
\cdot\right)  \right\}  \subseteq\kappa\left(  \operatorname{ball}%
H_{h}\right)  $ and $\theta\in\kappa\left(  \operatorname{ball}H_{h}\right)
^{-}$. Hence $\operatorname{ball}\operatorname{im}\left(  P\right)
_{h}\subseteq\kappa\left(  \operatorname{ball}H_{h}\right)  ^{-}$, which means
that $\mu$ is exact.

$\left(  ii\right)  \Rightarrow\left(  iii\right)  $ Suppose that the
inclusion $\operatorname{ball}\operatorname{im}\left(  P\right)  _{h}%
^{u}\subseteq\kappa\left(  \operatorname{ball}H_{h}^{e}\right)  ^{-}$ holds.
Prove that $\operatorname{im}\left(  P\right)  \cap L^{2}\left(  X,\mu\right)
_{+}=\kappa\left(  \mathfrak{c}\right)  ^{-}$. Based on Lemma \ref{lemUTM2},
it suffices to prove that $\zeta\left(  \cdot\right)  \in\kappa\left(
\mathfrak{c}\right)  ^{-}$ whenever $\zeta\in\mathfrak{c}_{\mu}$. Take
$\zeta=\zeta_{0}+re\in\mathfrak{c}_{\mu}$ with $\zeta_{0}\in H_{h}^{e}$,
$\left\Vert \zeta_{0}\left(  \cdot\right)  \right\Vert _{2}\leq r$. Since
$r^{-1}\zeta_{0}\left(  \cdot\right)  \in\operatorname{ball}\kappa\left(
H_{h}^{e}\right)  $ and $\operatorname{ball}\kappa\left(  H_{h}^{e}\right)
\subseteq\operatorname{ball}\operatorname{im}\left(  P\right)  _{h}%
^{u}\subseteq\kappa\left(  \operatorname{ball}H_{h}^{e}\right)  ^{-}$ (see
Proposition \ref{lemUTM11}), it follows that $r^{-1}\zeta_{0}\left(
\cdot\right)  =\lim_{n}\zeta_{0,n}\left(  \cdot\right)  $ for a sequence
$\left(  \zeta_{0,n}\right)  _{n}\subseteq\operatorname{ball}H_{h}^{e}$. Put
$\zeta_{n}=r\zeta_{0,n}+re$ to be a sequence in $H_{h}$. Then $\zeta_{n}%
\in\mathfrak{c}$, and
\[
\zeta\left(  \cdot\right)  =\zeta_{0}\left(  \cdot\right)  +ru=\lim_{n}%
r\zeta_{0,n}\left(  \cdot\right)  +ru=\lim_{n}\zeta_{n}\left(  \cdot\right)
\in\kappa\left(  \mathfrak{c}\right)  ^{-}%
\]
holds in $L^{2}\left(  X,\mu\right)  $.

$\left(  iii\right)  \Rightarrow\left(  ii\right)  $ Take $\eta_{0}%
\in\operatorname{ball}\operatorname{im}\left(  P\right)  _{h}^{u}$ and put
$\eta=\eta_{0}+u$. Then $\eta\in\operatorname{im}\left(  P\right)  \cap
L^{2}\left(  X,\mu\right)  _{+}$, which in turn implies that $\eta=\lim
_{n}\kappa\left(  \zeta_{n}\right)  $ for a certain sequence $\left\{
\zeta_{n}\right\}  \subseteq\mathfrak{c}$. It follows that $\eta=\lim_{n}%
\zeta_{n,0}\left(  \cdot\right)  +r_{n}u$ with $\zeta_{n,0}\in H_{h}^{e}$,
$\left\Vert \zeta_{n,0}\right\Vert \leq r_{n}=\left(  \zeta_{n},e\right)  $.
Since $\mu$ is unital, we have $\left\{  \zeta_{n,0}\left(  \cdot\right)
\right\}  \subseteq\operatorname{im}\left(  P\right)  _{h}^{u}$ and $1=\left(
\eta,u\right)  =\lim_{n}r_{n}$. Therefore $\eta_{0}=\lim_{n}\zeta_{n,0}\left(
\cdot\right)  =\lim_{n}r_{n}^{-1}\zeta_{n,0}\left(  \cdot\right)  $ with
$\left\Vert r_{n}^{-1}\zeta_{n,0}\right\Vert \leq1$, that is, $\left\{
r_{n}^{-1}\zeta_{n,0}\right\}  \subseteq\operatorname{ball}H_{h}^{e}$, and
$\eta_{0}=\lim_{n}\kappa\left(  r_{n}^{-1}\zeta_{n,0}\right)  \in\kappa\left(
\operatorname{ball}H_{h}^{e}\right)  ^{-}$.

Hence all three conditions are equivalent indeed.

As we have seen above $\kappa$ is a finite rank operator whenever $\mu$ is
exact. Moreover, $\left\Vert \kappa^{\ast}\left(  \eta_{0}\right)  \right\Vert
=\left\Vert \eta_{0}\right\Vert _{2}$ holds for every $\eta_{0}\in
\operatorname{im}\left(  P\right)  _{h}^{u}$. Indeed, taking into account that
$\operatorname{ball}\operatorname{im}\left(  P\right)  _{h}^{u}=\kappa\left(
\operatorname{ball}H_{h}^{e}\right)  ^{-}$, $\left(  \kappa^{\ast}\left(
\eta_{0}\right)  ,e\right)  =\left(  \eta_{0},u\right)  =0$ or $\kappa^{\ast
}\left(  \eta_{0}\right)  \in H_{h}^{e}$, we deduce that
\[
\left\Vert \eta_{0}\right\Vert _{2}=\sup\left\vert \left(  \kappa\left(
\operatorname{ball}H_{h}^{e}\right)  ,\eta_{0}\right)  \right\vert
=\sup\left\vert \left(  \operatorname{ball}H_{h}^{e},\kappa^{\ast}\left(
\eta_{0}\right)  \right)  \right\vert =\left\Vert \kappa^{\ast}\left(
\eta_{0}\right)  \right\Vert ,
\]
that is, $\left\Vert \kappa^{\ast}\left(  \eta_{0}\right)  \right\Vert
=\left\Vert \eta_{0}\right\Vert _{2}$.

Finally, if $s=\overline{s_{0}}+\overline{e}$ is a $\mu$-mass in $X$ (see
below (\ref{SS})), then $s_{0}^{\prime}\in\operatorname{im}\left(  P\right)
_{h}^{u}$ and $\kappa^{\ast}\left(  s_{0}^{\prime}\right)  =\overline{s_{0}}$
(see Subsection \ref{subsecUSL}). Whence $\left\Vert s_{0}\right\Vert
=\left\Vert s_{0}^{\prime}\right\Vert _{2}$.
\end{proof}

Thus an exact measure $\mu$ can be defined in terms of the positivity
condition $\left(  iii\right)  $ of Proposition \ref{propEXM1}. Below we
consider a key example of a unital measure associated to a mass in $X$. As a
trivial example, one can consider the point measure $\mu=\delta_{e}$. In this
case, $L^{2}\left(  X,\mu\right)  =\mathbb{C}$ and the Kadison $L^{2}%
$-representation $\kappa_{e}:H\rightarrow\mathbb{C}$ is the positive
functional $\zeta\mapsto\left(  \zeta,e\right)  $.

In the case of any exact measure $\mu$, we obtain that $\dim\kappa\left(
H\right)  <\infty$ (see Proposition \ref{propEXM1}), and a hermitian basis $B$
for $\operatorname{im}\left(  P\right)  $ is finite, therefore the unital
support $\sigma$ for $\kappa$ is finite. It follows that the root space
$H\left(  \mu\right)  $ (see Subsection \ref{subsecUSL}) is a finite
dimensional real subspace of $H_{h}$.

\subsection{The $\ell_{2}\left(  2\right)  $-representation $\kappa_{s}$ of
$H$\label{subsecl2H}}

As above, let $\left(  H,e\right)  $ be a spin factor, and take $s\in X$ with
$s=\overline{s_{0}}+\overline{e}$, $s\neq\overline{e}$ (or $s_{0}\neq0$).
Recall that $s$ has its symmetric opposite $s_{\ast}=-\overline{s_{0}%
}+\overline{e}$ in $X$ (see Subsection \ref{subsecUc}).

\begin{proposition}
\label{propl2}If $s\in X$, $s\neq\overline{e}$, then
\[
\mu_{s}=2^{-1}\delta_{s}+2^{-1}\delta_{s_{\ast}}%
\]
is a unital measure on $X$, and the mapping%
\[
U_{s}:\left(  L^{2}\left(  X,\mu_{s}\right)  ,u\right)  \rightarrow\left(
\ell_{2}\left(  2\right)  ,e_{s}\right)  ,\quad U_{s}\eta=\left(  \eta\left(
s\right)  /\sqrt{2},\eta\left(  s_{\ast}\right)  /\sqrt{2}\right)
\]
implements a unitary equivalence of the unital Hilbert $\ast$-spaces. In this
case, the Kadison $L^{2}\left(  X,\mu_{s}\right)  $-representation of $H$ is
reduced to
\[
\kappa_{s}:H\rightarrow\ell_{2}\left(  2\right)  ,\quad\kappa_{s}\left(
\zeta\right)  =\left(  \left(  \zeta,s\right)  /\sqrt{2},\left(  \zeta
,s_{\ast}\right)  /\sqrt{2}\right)  ,
\]
which is a unital, positive map of $H$ onto $2$-spin factor $\ell_{2}\left(
2\right)  $. Moreover, $\mu_{s}$ is an exact measure on $X$ if and only if
$s\in\partial X$. In this case, $\kappa_{s}\left(  \mathfrak{c}\right)
=\ell_{2}\left(  2\right)  _{+}$ and $\kappa_{s}=f_{s}\odot\overline{s_{0}%
}+e_{s}\odot\overline{e}$, $\left\vert f_{s}\right\vert \leq e_{s}$ is a
nuclear morphism.
\end{proposition}

\begin{proof}
First, $\mu_{s}\in\mathcal{U}\left(  X\right)  $ by Example \ref{exmpUM32}
(see also Corollary \ref{corUTM2}). Further, we have
\[
\left\Vert U_{s}\eta\right\Vert _{2}=\left(  \left\vert \eta\left(  s\right)
\right\vert ^{2}/2+\left\vert \eta\left(  s_{\ast}\right)  \right\vert
^{2}/2\right)  ^{1/2}=\left(  \int\left\vert \eta\right\vert ^{2}d\mu
_{s}\right)  ^{1/2}=\left\Vert \eta\right\Vert _{2}%
\]
for all $\eta\in L^{2}\left(  X,\mu_{s}\right)  $. Moreover, $U_{s}u=\left(
1/\sqrt{2},1/\sqrt{2}\right)  =e_{s}$ is the unit vector of $2$-spin factor
$\ell_{2}\left(  2\right)  $, and $L^{2}\left(  X,\mu_{s}\right)
^{u}=\mathbb{C}U_{s}^{\ast}f_{s}$ for $f_{s}=\left(  1/\sqrt{2},-1/\sqrt
{2}\right)  \in\ell_{2}\left(  2\right)  $. Thus, $U_{s}$ implements an order
isomorphism of the spin factors. Further, the Kadison $L^{2}$-representation
$\kappa:H\rightarrow L^{2}\left(  X,\mu_{s}\right)  $, $\kappa\left(
\zeta\right)  =\zeta\left(  \cdot\right)  $ is identified with the $\ast
$-representation $\kappa_{s}=U_{s}\kappa$. Notice that
\[
\kappa_{s}:H\rightarrow\ell_{2}\left(  2\right)  ,\quad\kappa_{s}\left(
\zeta\right)  =U_{s}\zeta\left(  \cdot\right)  =\left(  \left(  \zeta
,s\right)  /\sqrt{2},\left(  \zeta,s_{\ast}\right)  /\sqrt{2}\right)  .
\]
If $\zeta_{0}\in H_{h}^{e}$ then $\kappa_{s}\left(  \zeta_{0}\right)  =\left(
\left(  \zeta_{0},s_{0}\right)  /\sqrt{2},-\left(  \zeta_{0},s_{0}\right)
/\sqrt{2}\right)  =\left(  \zeta_{0},s_{0}\right)  f_{s}$. In particular,
$\kappa_{s}\left(  s_{0}\right)  =\left\Vert s_{0}\right\Vert ^{2}f_{s}$ and
$\kappa_{s}\left(  e\right)  =e_{s}$, which in turn implies that $\kappa_{s}$
is onto or $P$ is the identity projection. Notice that $s$ is a $\mu_{s}$-mass
with $\mu_{s}\left(  s\right)  =1/2$, $s^{\prime}=\mu_{s}\left(  s\right)
^{-1}\left[  s\right]  =2\left[  s\right]  $ (see below Corollary
\ref{corUTM1} and (\ref{SS})), and $U_{s}s^{\prime}=\left(  2/\sqrt
{2},0\right)  =f_{s}+e_{s}$. Thus $s^{\prime}=f_{s}+e_{s}$ with $s_{0}%
^{\prime}=f_{s}$. If $\zeta=\zeta_{0}+re\in\mathfrak{c}$ then $\kappa
_{s}\left(  \zeta\right)  =\left(  \zeta_{0},s_{0}\right)  f_{s}+re_{s}$ and
$\left\vert \left(  \zeta_{0},s_{0}\right)  \right\vert \leq\left\Vert
\zeta_{0}\right\Vert \leq r$, that is, $\kappa_{s}\left(  \zeta\right)
\in\ell_{2}\left(  2\right)  _{+}$. Thus $\kappa_{s}:H\rightarrow\ell
_{2}\left(  2\right)  $ is a unital, positive map.

Further, if $\mu_{s}$ is exact, then $\left\Vert s_{0}\right\Vert =\left\Vert
s_{0}^{\prime}\right\Vert _{2}=\left\Vert f_{s}\right\Vert _{2}=1$ by virtue
of Proposition \ref{propEXM1}, that is, $s\in\partial X$. Conversely, assume
that $s\in\partial X$, which means $\left\Vert s_{0}\right\Vert =1$ (see
Subsection \ref{subsecUc}). Then%
\begin{align*}
\kappa_{s}\left(  \operatorname{ball}H_{h}^{e}\right)   &  =\left\{  \left(
\zeta_{0},s_{0}\right)  f_{s}:\left\Vert \zeta_{0}\right\Vert \leq1\right\}
=\left\{  \left(  rs_{0},s_{0}\right)  f_{s}:\left\vert r\right\vert
\leq1\right\}  =\left\{  rf_{s}:\left\vert r\right\vert \leq1\right\} \\
&  =\operatorname{ball}\ell_{2}\left(  2\right)  _{h}^{e_{s}}.
\end{align*}
By Proposition \ref{propEXM1}, we conclude that $\mu_{s}$ is an exact measure
on $X$. In particular, $\kappa_{s}\left(  \mathfrak{c}\right)  ^{-}=\ell
_{2}\left(  2\right)  _{+}$. Actually, $\ell_{2}\left(  2\right)
_{+}\subseteq\kappa_{s}\left(  \mathfrak{c}\right)  $ whenever $\left\Vert
s_{0}\right\Vert =1$. Indeed, take $\eta=\lambda f_{s}+re_{s}\in\ell
_{2}\left(  2\right)  _{+}$, $\lambda,r\in\mathbb{R}$, $\left\vert
\lambda\right\vert \leq r$. Then $\zeta=\lambda s_{0}+re\in\mathfrak{c}$ and
$\kappa_{s}\left(  \zeta\right)  =\left(  \lambda s_{0},s_{0}\right)
f_{s}+re_{s}=\eta$. Hence $\kappa_{s}\left(  \mathfrak{c}\right)  =\ell
_{2}\left(  2\right)  _{+}$.

Finally, notice that $\kappa_{s}\left(  \zeta\right)  =\left(  \left(
\zeta,s\right)  /\sqrt{2},\left(  \zeta,s_{\ast}\right)  /\sqrt{2}\right)
=\left(  \zeta,s_{0}\right)  f_{s}+\left(  \zeta,e\right)  e_{s}$ for every
$\zeta\in H$, which means that $\kappa_{s}=f_{s}\odot\overline{s_{0}}%
+e_{s}\odot\overline{e}$ with $\left\{  \pm f_{s}+e_{s}\right\}  \subseteq
\ell_{2}\left(  2\right)  _{+}$. By Definition \ref{defNuc1}, we conclude that
$\kappa_{s}$ is a nuclear morphism of the spin factors.
\end{proof}

\begin{corollary}
\label{corl2}If $s\in X$, $s\neq\overline{e}$, then the dual to the Kadison
$L^{2}$-representation $\kappa_{s}:H\rightarrow\ell_{2}\left(  2\right)  $ is
reduced to the following unital, positive operator%
\[
\kappa_{s}^{\ast}:\overline{\ell_{2}\left(  2\right)  }\rightarrow\overline
{H},\quad\kappa_{s}^{\ast}\left(  \overline{\lambda}\right)  =\left(
\lambda_{1}s+\lambda_{2}s_{\ast}\right)  /\sqrt{2},\quad\lambda=\left(
\lambda_{1},\lambda_{2}\right)  \in\ell_{2}\left(  2\right)  \text{,}%
\]
with $\kappa_{s}^{\ast}\left(  \overline{f_{s}}\right)  =\overline{s_{0}}$.
Thus $H\left(  \mu_{s}\right)  =\operatorname{span}\left\{  s_{0},e\right\}
_{h}$. If $s\in\partial X$ then $\kappa_{s}:\mathbb{C}s_{0}\rightarrow
\mathbb{C}f_{s}$ is an isometry.
\end{corollary}

\begin{proof}
Take $\zeta\in H$ and $\lambda\in\ell_{2}\left(  2\right)  $. Using
Proposition \ref{propl2}, we derive that
\[
\left\langle \zeta,\kappa_{s}^{\ast}\left(  \overline{\lambda}\right)
\right\rangle =\left\langle \kappa_{s}\left(  \zeta\right)  ,\overline
{\lambda}\right\rangle =\left(  \zeta,s\right)  \lambda_{1}^{\ast}/\sqrt
{2}+\left(  \zeta,s_{\ast}\right)  \lambda_{2}^{\ast}/\sqrt{2}=\left\langle
\zeta,\left(  \lambda_{1}s+\lambda_{2}s_{\ast}\right)  /\sqrt{2}\right\rangle
,
\]
which means that $\kappa_{s}^{\ast}\left(  \overline{\lambda}\right)  =\left(
\lambda_{1}s+\lambda_{2}s_{\ast}\right)  /\sqrt{2}$. Optionally, one can use
Proposition \ref{lemUTM11}. Namely,
\begin{align*}
\kappa_{s}^{\ast}\left(  \overline{\lambda}\right)   &  =\overline{\int\left(
U_{s}^{\ast}\lambda\right)  \left(  t\right)  td\mu}=\left(  U_{s}^{\ast
}\lambda\right)  \left(  s\right)  s\mu\left(  s\right)  +\left(  U_{s}^{\ast
}\lambda\right)  \left(  s_{\ast}\right)  s_{\ast}\mu\left(  s_{\ast}\right)
\\
&  =\lambda_{1}\sqrt{2}s\frac{1}{2}+\lambda_{2}\sqrt{2}s_{\ast}\frac{1}%
{2}=\left(  \lambda_{1}s+\lambda_{2}s_{\ast}\right)  /\sqrt{2}.
\end{align*}
In particular, $\kappa_{s}^{\ast}\left(  \overline{e_{s}}\right)  =\left(
s+s_{\ast}\right)  /2=\overline{e}$ and $\kappa_{s}^{\ast}\left(
\overline{f_{s}}\right)  =\left(  s-s_{\ast}\right)  /2=\overline{s_{0}}$. It
follows that $\kappa_{s}^{\ast}:\overline{\ell_{2}\left(  2\right)
}\rightarrow\overline{H}$ is a unital positive map (see also Theorem
\ref{thUTM1}). Moreover, $H\left(  \mu_{s}\right)  =\operatorname{im}\left(
\kappa^{\ast}\right)  _{h}=\operatorname{span}\left\{  s_{0},e\right\}  _{h}$
(see Subsection \ref{subsecUSL}).

Finally, if $s\in\partial X$, then $\left\Vert s_{0}\right\Vert =1$ and
$\mu_{s}$ is exact by Proposition \ref{propl2}. Moreover, $\kappa_{s}\left(
s_{0}\right)  =f_{s}=s_{0}^{\prime}$ with $\left\Vert s_{0}\right\Vert
=\left\Vert s_{0}^{\prime}\right\Vert _{2}=\left\Vert f_{s}\right\Vert _{2}=1$
(see Proposition \ref{propEXM1}). Thus $\kappa_{s}^{\ast}\left(
\overline{f_{s}}\right)  =\overline{s_{0}}$ with $\left\Vert s_{0}\right\Vert
=\left\Vert f_{s}\right\Vert _{2}$. It means that $\kappa_{s}:\mathbb{C}%
s_{0}\rightarrow\mathbb{C}f_{s}$ is an isometry.
\end{proof}

\begin{corollary}
\label{corl21}If $s\in X$, $s\neq\overline{e}$, then $\kappa_{s}^{\left(
\infty\right)  }\left(  \min\mathfrak{c}\right)  \subseteq\max\ell_{2}\left(
2\right)  _{+}$, that is, $\kappa_{s}:\left(  H,\min\mathfrak{c}\right)
\rightarrow\ell_{2}\left(  2\right)  $ is matrix positive.
\end{corollary}

\begin{proof}
Since $\kappa_{s}$ is a unital, positive map (Corollary \ref{corl2}), it
follows that $\kappa_{s}^{\ast}\left(  S\left(  \ell_{2}\left(  2\right)
_{+}\right)  \right)  \subseteq S\left(  \mathfrak{c}\right)  $ and (see
Subsection \ref{subsecInv})
\begin{align*}
\kappa_{s}^{\left(  \infty\right)  }\left(  \min\mathfrak{c}\right)   &
=\kappa_{s}^{\left(  \infty\right)  }\left(  S\left(  \mathfrak{c}\right)
^{\boxdot}\right)  \subseteq S\left(  \ell_{2}\left(  2\right)  _{+}\right)
^{\boxdot}=\min\ell_{2}\left(  2\right)  _{+}\\
&  =M\left(  \ell_{2}\left(  2\right)  \right)  _{+}=\max\ell_{2}\left(
2\right)  _{+}%
\end{align*}
by Proposition \ref{propl2U}. Let us provide the details. By Proposition
\ref{propl2}, we have $\kappa_{s}\left(  \zeta\right)  =\left(  \zeta
,s_{0}\right)  f_{s}+\left(  \zeta,e\right)  e_{s}$ for every $\zeta\in H$. If
$\zeta=\left[  \zeta_{ij}\right]  _{i,j}\in M_{n}\left(  H\right)  $ then
\[
\kappa_{s}^{\left(  n\right)  }\left(  \zeta\right)  =\left[  \kappa
_{s}\left(  \zeta_{ij}\right)  \right]  _{i,j}=\left[  \left(  \zeta
_{ij},s_{0}\right)  f_{s}+\left(  \zeta_{ij},e\right)  e_{s}\right]
_{i,j}=bf_{s}^{\oplus n}+ae_{s}^{\oplus n}%
\]
holds in $M_{n}\left(  \ell^{2}\left(  2\right)  \right)  $, where
$b=\left\langle \left\langle \zeta,\overline{s_{0}}\right\rangle \right\rangle
$ and $a=\left\langle \left\langle \zeta,\overline{e}\right\rangle
\right\rangle $. Take $\zeta\in\min\mathfrak{c}$. Since $\min\mathfrak{c}%
=S\left(  \mathfrak{c}\right)  ^{\boxdot}$ and $\left\{  s,s_{\ast}%
,\overline{e}\right\}  \subseteq S\left(  \mathfrak{c}\right)  =X$, it follows
that $\left\{  \left\langle \left\langle \zeta,\overline{e}\right\rangle
\right\rangle ,\left\langle \left\langle \zeta,s\right\rangle \right\rangle
,\left\langle \left\langle \zeta,s_{\ast}\right\rangle \right\rangle \right\}
\subseteq M_{+}$, that is, $a\geq0$ and $\left\langle \left\langle \zeta
,\pm\overline{s_{0}}\right\rangle \right\rangle +a\geq0$. But $\zeta\in
M\left(  H\right)  _{h}$, therefore $b\in M_{h}$ and $-a\leq b\leq a$ holds,
that is, $\left\vert b\right\vert \leq a$. By Proposition \ref{propl2U}, we
conclude that $\kappa_{s}^{\left(  n\right)  }\left(  \zeta\right)
=bf_{s}^{\oplus n}+ae_{s}^{\oplus n}\in M\left(  \ell^{2}\left(  2\right)
\right)  _{+}$ and $M\left(  \ell^{2}\left(  2\right)  \right)  _{+}=\max
\ell_{2}\left(  2\right)  _{+}$. Whence $\kappa_{s}^{\left(  \infty\right)
}\left(  \min\mathfrak{c}\right)  \subseteq M\left(  \ell_{2}\left(  2\right)
\right)  _{+}$, and $\kappa_{s}$ is (min-max) matrix positive.
\end{proof}

\subsection{Paulsen-Todorov-Tomforde problem on separability}

It turns out that $\kappa_{s}$ is min-max matrix positive, finite-rank map of
the operator Hilbert systems. It is natural to ask whether it is separable
(see \cite[Problem 6.16]{PaulTT}).

\begin{theorem}
\label{thnonSep}Let $s\in X$, $s\neq\overline{e}$, and let $\kappa
_{s}:H\rightarrow\ell_{2}\left(  2\right)  $ be the related Kadison $L^{2}%
$-representation. If $s\in\partial X$ then $\kappa_{s}:\left(  H,\min
\mathfrak{c}\right)  \rightarrow\left(  \ell_{2}\left(  2\right)  ,\max
\ell_{2}\left(  2\right)  _{+}\right)  $ is a matrix positive, nuclear
morphism, which is not separable.
\end{theorem}

\begin{proof}
The fact that $\kappa_{s}$ is a matrix positive, nuclear morphism was proved
above in Corollary \ref{corl21}. Thus $\kappa_{s}=f_{s}\odot\overline{s_{0}%
}+e_{s}\odot\overline{e}$ with $\left\Vert s_{0}\right\Vert =1$, and assume
that $\kappa_{s}$ is separable, that is, $\kappa_{s}=\sum_{k}\zeta_{k}\odot
t_{k}$ for some $\left\{  \zeta_{k}\right\}  \subseteq\ell_{2}\left(
2\right)  _{+}$ with $\zeta_{k}=\lambda_{k}f_{s}+r_{k}e_{s}$, $\left\vert
\lambda_{k}\right\vert \leq r_{k}$, and $\left\{  t_{k}\right\}  \subseteq X$
(see to the proof of Proposition \ref{propKom1}) with $t_{k}=\overline{t_{k0}%
}+\overline{e}$, $t_{k0}\in\operatorname{ball}H_{h}^{e}$. Since $\kappa_{s}$
is unital, it follows that $e_{s}=\kappa\left(  e\right)  =\sum_{k}\zeta_{k}$,
and $1=\left(  \sum_{k}\zeta_{k},e_{s}\right)  =\sum_{k}\left(  \zeta
_{k},e_{s}\right)  =\sum_{k}r_{k}$. In particular, $\sum_{k}\left\vert
\lambda_{k}\right\vert \leq\sum_{k}r_{k}=1$ and $e_{s}=\sum_{k}\lambda
_{k}f_{s}+e_{s}$, which means that $\sum_{k}\lambda_{k}=0$. Further, taking
into account that $\left\Vert s_{0}\right\Vert =1$, we deduce that
\[
f_{s}=\kappa_{s}\left(  s_{0}\right)  =\sum_{k}\left(  s_{0},t_{k0}\right)
\left(  \lambda_{k}f_{s}+r_{k}e_{s}\right)  =\left(  s_{0},\sum_{k}\lambda
_{k}t_{k0}\right)  f_{s}+\left(  s_{0},\sum_{k}r_{k}t_{k0}\right)  e_{s},
\]
that is, $\left(  s_{0},\sum_{k}\lambda_{k}t_{k0}\right)  =1$ and $\left(
s_{0},\sum_{k}r_{k}t_{k0}\right)  =0$. In particular,
\[
1=\left(  s_{0},\sum_{k}\lambda_{k}t_{k0}\right)  \leq\left\Vert
s_{0}\right\Vert \sum_{k}\left\vert \lambda_{k}\right\vert \left\Vert
t_{k0}\right\Vert \leq\sum_{k}r_{k}\left\Vert t_{k0}\right\Vert \leq\sum
_{k}r_{k}=1,
\]
that is, $\left\Vert t_{k0}\right\Vert =1$ whenever $\lambda_{k}\neq0$,
$k\geq1$.

Put $t_{0}=\sum_{k}\left(  \lambda_{k}+r_{k}\right)  t_{k0}$. Notice that
$\lambda_{k}+r_{k}\geq0$ and $\sum_{k}\left(  \lambda_{k}+r_{k}\right)
=\sum_{k}r_{k}=1$. Moreover, we have
\begin{align*}
1  &  =\left(  s_{0},\sum_{k}\lambda_{k}t_{k0}\right)  =\left(  s_{0},\sum
_{k}\lambda_{k}t_{k0}\right)  +\left(  s_{0},\sum_{k}r_{k}t_{k0}\right)
=\left(  s_{0},t_{0}\right) \\
&  \leq\left\Vert s_{0}\right\Vert \left\Vert t_{0}\right\Vert \leq\left\Vert
t_{0}\right\Vert \leq\sum_{k}\left(  \lambda_{k}+r_{k}\right)  \left\Vert
t_{k0}\right\Vert \leq1,
\end{align*}
that is, $\left\Vert t_{0}\right\Vert =1$. Thus the unit vector $t_{0}$ is an
ideally convex combination of the unit vectors $\left\{  t_{k0}\right\}  $ in
the strictly convex set $\operatorname{ball}H_{h}^{e}$. Since the extremal
boundary $\partial\operatorname{ball}H_{h}^{e}$ consists of the unit vectors,
it follows that $t_{0}=t_{k0}$ for all $k$. In this case, we obtain that
$1=\left(  s_{0},\sum_{k}\lambda_{k}t_{k0}\right)  =\left(  s_{0},\left(
\sum_{k}\lambda_{k}\right)  t_{0}\right)  =0$, a contradiction. Whence
$\kappa_{s}$ can not be a separable morphism.
\end{proof}

Thus, the problem raised in \cite[Problem 6.16]{PaulTT} has a negative
solution even in the case of a finite-rank morphism of the operator systems.

Now let us prove that $\delta_{e}$, $\mu_{s}$, $s\in\partial X$ are only exact
atomic measures with their finite supports.

\begin{proposition}
\label{propEM3}Let $\left(  H,e\right)  $ be a spin factor with its unital
cone $\mathfrak{c}$ and the state space $X$, and let $\mu=\sum_{t\in S}%
c_{t}\delta_{t}$ be a unital, atomic measure with its linearly independent,
finite support $S\subseteq X$ containing at least two elements. Then $\mu$ is
exact if and only if $\mu=\mu_{s}$ for some $s\in\partial X$.
\end{proposition}

\begin{proof}
By Proposition \ref{propl2}, $\mu_{s}$ is exact whenever $s\in\partial X$. In
this case, $S=\left\{  s,s_{\ast}\right\}  $ is a linearly independent pair of
states with $s\in\partial X$ (or $\left\Vert s_{0}\right\Vert =1$).

Consider the case of a linearly independent, finite, support $S=\left\{
t_{i}:1\leq i\leq n\right\}  $ of a unital measure $\mu=\sum_{i=1}^{n}%
c_{i}\delta_{t_{i}}$ with $c_{i}>0$, $\sum_{i=1}^{n}c_{i}=1$, $n\geq3$. Thus
$t_{i}=\overline{t_{i0}}+\overline{e}$ with $\left\{  t_{i0}\right\}
\subseteq\operatorname{ball}H_{h}^{e}$ and $\sum_{i}c_{i}t_{i0}=0$ (see
Example \ref{exmpUM32}). As in Proposition \ref{propl2}, we consider the spin
factor $\left(  \ell_{2}\left(  n\right)  ,e_{\mu}\right)  $ with its unit
$e_{\mu}=\left(  \sqrt{c_{i}}\right)  _{i}$, and the following unital, linear
map
\[
U:\left(  L^{2}\left(  X,\mu\right)  ,u\right)  \longrightarrow\left(
\ell_{2}\left(  n\right)  ,e_{\mu}\right)  ,\quad U\eta=\left(  \eta\left(
t_{i}\right)  \sqrt{c_{i}}\right)  _{i}.
\]
Since $\left\Vert U\eta\right\Vert _{2}^{2}=\sum_{i}\left\vert \eta\left(
t_{i}\right)  \right\vert ^{2}c_{i}=\int\left\vert \eta\right\vert ^{2}%
d\mu=\left\Vert \eta\right\Vert _{2}^{2}$, $\eta\in L^{2}\left(  X,\mu\right)
$, it follows that $U$ is a unitary, and the Kadison $L^{2}$-representation
$\kappa$ of $\mu$ is reduced to the following unital, positive, linear map
\[
\kappa_{\mu}:\left(  H,e\right)  \longrightarrow\left(  \ell_{2}\left(
n\right)  ,e_{\mu}\right)  ,\quad\kappa_{\mu}\left(  \zeta\right)  =\left(
\left\langle \zeta,t_{i}\right\rangle \sqrt{c_{i}}\right)  _{i}.
\]
Since $S$ is a linearly independent set of states, it follows that
$\kappa_{\mu}$ is onto, that is, $P$ is the identity projection. Notice that
for all $\zeta\in H$ and $\lambda\in\ell_{2}\left(  n\right)  $, we have
\[
\left\langle \zeta,\kappa_{\mu}^{\ast}\left(  \overline{\lambda}\right)
\right\rangle =\left\langle \kappa_{\mu}\left(  \zeta\right)  ,\overline
{\lambda}\right\rangle =\sum_{i}\left\langle \zeta,t_{i}\right\rangle
\sqrt{c_{i}}\lambda_{i}^{\ast}=\left\langle \zeta,\sum_{i}\lambda_{i}%
\sqrt{c_{i}}t_{i}\right\rangle ,
\]
that is, $\kappa_{\mu}^{\ast}:\overline{\ell_{2}\left(  n\right)  }%
\rightarrow\overline{H}$ is acting by $\kappa_{\mu}^{\ast}\left(
\overline{\lambda}\right)  =\sum_{i}\lambda_{i}\sqrt{c_{i}}t_{i}$ (see
Corollary \ref{corl2}).

Now we fix the vectors $g=\left(  \sqrt{c_{i}},\ldots,\sqrt{c_{n-1}},\left(
c_{n}-1\right)  /\sqrt{c_{n}}\right)  $ and $f=\left(  \sqrt{c_{2}}%
,-\sqrt{c_{1}},0,\ldots,0\right)  $ from $\ell_{2}\left(  n\right)  _{h}$.
Notice that $\left(  g,e_{\mu}\right)  =\sum_{i=1}^{n-1}c_{i}+c_{n}-1=0$ and
$\left(  f,e_{\mu}\right)  =\left(  g,f\right)  =\sqrt{c_{2}c_{1}}-\sqrt
{c_{1}c_{2}}=0$, that is, $\left\{  g,f\right\}  $ are orthogonal in $\ell
_{2}\left(  n\right)  _{h}^{e_{\mu}}$. Moreover, we have (see Example
\ref{exmpUM32})
\begin{align*}
\kappa_{\mu}^{\ast}\left(  g\right)   &  =\sum_{i=1}^{n-1}c_{i}t_{i}+\left(
c_{n}-1\right)  t_{n}=\sum_{i=1}^{n-1}c_{i}t_{i0}+\left(  c_{n}-1\right)
t_{n0}+\left(  \sum_{i=1}^{n-1}c_{i}+\left(  c_{n}-1\right)  \right)  e\\
&  =\sum_{i=1}^{n}c_{i}t_{i0}-t_{n0}=-t_{n0},\\
\kappa_{\mu}^{\ast}\left(  f\right)   &  =\sqrt{c_{2}c_{1}}t_{1}-\sqrt
{c_{1}c_{2}}t_{2}=\sqrt{c_{1}c_{2}}\left(  t_{10}-t_{20}\right)  ,
\end{align*}
that is, $\kappa_{\mu}^{\ast}\left(  g\right)  =-t_{n0}$, $\kappa_{\mu}^{\ast
}\left(  f\right)  =\sqrt{c_{1}c_{2}}\left(  t_{10}-t_{20}\right)  $ are from
$H_{h}^{e}$.

Now assume that $\mu$ is an exact measure. Using Proposition \ref{propEXM1},
we deduce that
\begin{align*}
\frac{1-c_{n}}{c_{n}}  &  =\left(  1-c_{n}\right)  +\frac{\left(
1-c_{n}\right)  ^{2}}{c_{n}}=\sum_{i=1}^{n-1}c_{i}+\frac{\left(
c_{n}-1\right)  ^{2}}{c_{n}}=\left\Vert g\right\Vert _{2}^{2}=\left\Vert
\kappa_{\mu}^{\ast}\left(  g\right)  \right\Vert ^{2}=\left\Vert
t_{n0}\right\Vert ^{2}\leq1,\\
c_{2}+c_{1}  &  =\left\Vert f\right\Vert _{2}^{2}=\left\Vert \kappa_{\mu
}^{\ast}\left(  f\right)  \right\Vert ^{2}=c_{1}c_{2}\left\Vert t_{10}%
-t_{20}\right\Vert ^{2}.
\end{align*}
In particular, we obtain that $c_{n}\geq1/2$, therefore $\sum_{i=1}^{n-1}%
c_{i}=1-c_{n}\leq1/2$. Taking into account that $n\geq3$, we conclude that
$c_{1}+c_{2}\leq1/2$, thereby $c_{1}<1/2$ and $c_{2}<1/2$. But $\left\{
t_{10},t_{20}\right\}  $ being the elements of the real Hilbert space
$H_{h}^{e}$ satisfy the parallelogram law $\left\Vert t_{10}+t_{20}\right\Vert
^{2}+\left\Vert t_{10}-t_{20}\right\Vert ^{2}=2\left(  \left\Vert
t_{10}\right\Vert ^{2}+\left\Vert t_{20}\right\Vert ^{2}\right)  \leq4$. In
particular, we obtain that
\[
4<\frac{1}{c_{1}}+\frac{1}{c_{2}}=\frac{c_{1}+c_{2}}{c_{1}c_{2}}=\left\Vert
t_{10}-t_{20}\right\Vert ^{2}\leq4,
\]
a contradiction. Hence $n=2$.

In the case of $n=2$, the vector space $\ell_{2}\left(  n\right)  $ has the
orthonormal basis $f=\left(  \sqrt{c_{2}},-\sqrt{c_{1}}\right)  $, $e_{\mu
}=\left(  \sqrt{c_{1}},\sqrt{c_{2}}\right)  $ with $\kappa_{\mu}^{\ast}\left(
f\right)  =\sqrt{c_{1}c_{2}}\left(  t_{10}-t_{20}\right)  $ and $c_{1}%
t_{10}+c_{2}t_{20}=0$. As above, we have $c_{1}c_{2}\left\Vert t_{10}%
-t_{20}\right\Vert ^{2}=\left\Vert f\right\Vert _{2}^{2}=1$, which in turn
implies that
\[
\frac{1}{c_{2}^{2}}\left\Vert t_{10}\right\Vert ^{2}=\left(  1+\frac{c_{1}%
}{c_{2}}\right)  ^{2}\left\Vert t_{10}\right\Vert ^{2}=\left\Vert t_{10}%
+\frac{c_{1}}{c_{2}}t_{10}\right\Vert ^{2}=\left\Vert t_{10}-t_{20}\right\Vert
^{2}=\frac{1}{c_{1}c_{2}},
\]
that is, $c_{2}/c_{1}=\left\Vert t_{10}\right\Vert ^{2}\leq1$ or $c_{2}\leq
c_{1}$. Moreover, we have
\[
\sqrt{\frac{c_{1}}{c_{2}}}=\frac{c_{1}}{c_{2}}\sqrt{\frac{c_{2}}{c_{1}}}%
=\frac{c_{1}}{c_{2}}\left\Vert t_{10}\right\Vert =\left\Vert -\frac{c_{1}%
}{c_{2}}t_{10}\right\Vert =\left\Vert t_{20}\right\Vert \leq1,
\]
that is, $c_{1}\leq c_{2}$. Therefore $c_{1}=c_{2}=1/2$ and $t_{20}=-t_{10}$,
that is, $\mu=\mu_{s}$ with $s=t_{1}$. By Proposition \ref{propl2}, we
conclude that $s\in\partial X$. The rest follows.
\end{proof}

Thus, $\delta_{e}$, $\mu_{s}$, $s\in\partial X$ are only possible exact
measures on the state space $X$ with their finite supports.

\begin{remark}
In the case of a linearly dependent support set $S$, the problem can be
reduced to its linearly independent part $S_{0}$ whenever all vectors have
nonnegative coordinates in the coordinate system generated by $S_{0}$, that
is, belong to the standard cone of $S_{0}$. We skip the details.
\end{remark}

\subsection{Positive $L^{2}$-factorization theorem\label{subsecL2F}}

As above, let $\left(  K,v\right)  $ be another spin factor with its hermitian
basis $G$ containing $v$ and the unital cone $\mathfrak{k}$, and let
$T:\left(  H,e\right)  \rightarrow\left(  K,v\right)  $, $T\zeta=\sum
_{g}\left(  \zeta,h_{g}\right)  g$ be a unital positive map given by a unital
$K$-support $h\subseteq H_{h}$.

\begin{theorem}
\label{propMXO1}Let $\mu$ be an exact measure on the state space $X=S\left(
\mathfrak{c}\right)  $. Then $T$ is factorized $T=S\kappa$ throughout the
Kadison $L^{2}$-representation $\kappa:H\rightarrow L^{2}\left(  X,\mu\right)
$ and a unital, positive map $S:L^{2}\left(  X,\mu\right)  \rightarrow K$ if
and only if $h\subseteq H\left(  \mu\right)  $. In this case, $T$ is of finite
rank automatically.
\end{theorem}

\begin{proof}
If $T$ admits a positive $L^{2}\left(  X,\mu\right)  $-factorization then
$h\subseteq H\left(  \mu\right)  $ thanks to Lemma \ref{lemL12}. Conversely,
assume that the latter inclusion holds. Using Lemma \ref{lemL111} and
Proposition \ref{propEXM1}, we deduce that $\left\Vert h_{g}\right\Vert _{\mu
}=\left\Vert h_{g}^{\prime}\right\Vert _{2}=\left\Vert h_{g}\right\Vert
\leq\sup\left\Vert h\right\Vert <\infty$ for all $g\neq v$. In particular,
$\sup\left\Vert h\right\Vert _{\mu}<\infty$. As in the proof of Lemma
\ref{lemL13}, we have the bounded family $m=\left\{  m_{g}:g\in G\right\}
=h^{\prime}$ in the finite dimensional $\ast$-subspace $\operatorname{im}%
\left(  P\right)  $ with $\kappa^{\ast}\left(  m\right)  =h$. Take $\zeta
\in\mathfrak{c}$. Then
\begin{equation}
\sum_{g\neq v}\left(  \zeta\left(  \cdot\right)  ,m_{g}\right)  ^{2}%
=\sum_{g\neq v}\left(  \zeta,h_{g}\right)  ^{2}\leq\left(  \zeta,h_{v}\right)
^{2}=\left(  \zeta\left(  \cdot\right)  ,m_{v}\right)  ^{2} \label{est1}%
\end{equation}
holds in $L^{2}\left(  X,\mu\right)  $ for all $\zeta\in H$. Now take
$\theta\in L^{2}\left(  X,\mu\right)  _{+}$. Then $P\left(  \theta\right)
\in\operatorname{im}\left(  P\right)  \cap L^{2}\left(  X,\mu\right)  _{+}$.
Taking into account that $\mu$ is exact, we conclude that $\operatorname{im}%
\left(  P\right)  \cap L^{2}\left(  X,\mu\right)  _{+}=\kappa\left(
\mathfrak{c}\right)  ^{-}$ thanks to Proposition \ref{propEXM1}. It follows
that $P\left(  \theta\right)  \in\kappa\left(  \mathfrak{c}\right)  ^{-}$,
thereby $P\left(  \theta\right)  =\lim_{n}\zeta_{n}\left(  \cdot\right)  $ in
$L^{2}\left(  X,\mu\right)  $ for a certain sequence $\left(  \zeta
_{n}\right)  _{n}\subseteq\mathfrak{c}$. Using (\ref{est1}) and the
lowersemicontinuity argument, we deduce that
\begin{align*}
\sum_{g\neq v}\left(  \theta,m_{g}\right)  ^{2}  &  =\sum_{g\neq v}\left(
P\left(  \theta\right)  ,m_{g}\right)  ^{2}=\sum_{g\neq v}\lim_{n}\left(
\zeta_{n}\left(  \cdot\right)  ,m_{g}\right)  ^{2}\leq\lim\inf_{n}\sum_{g\neq
v}\left(  \zeta_{n}\left(  \cdot\right)  ,m_{g}\right)  ^{2}\\
&  \leq\lim\inf_{n}\left(  \zeta_{n}\left(  \cdot\right)  ,m_{v}\right)
^{2}=\left(  \theta,m_{v}\right)  ^{2},
\end{align*}
which means that $m$ is a unital $K$-support in $\left(  L^{2}\left(
X,\mu\right)  ,u\right)  $. By Proposition \ref{propKom1}, $S:L^{2}\left(
X,\mu\right)  \rightarrow K$, $S\left(  \theta\right)  =\sum_{g}\left(
\theta,m_{g}\right)  g$ is a unital positive mapping corresponding to $m$, and
$S\kappa=T$.
\end{proof}

In particular, the assertion of Theorem \ref{propMXO1} is applicable to the
exact atomic measures considered above (see Proposition \ref{propl2}).

\subsection{$1$-spin factorization\label{subsec1f}}

Let us test Theorem \ref{propMXO1} in the case of the exact measure
$\mu=\delta_{e}$. First notice that $\kappa_{e}:H\rightarrow\mathbb{C}$,
$\kappa_{e}\zeta=\left(  \zeta,e\right)  $, $\zeta\in H$ is the Kadison
$L^{2}$-representation with $\kappa_{e}^{\ast}:\overline{\mathbb{C}%
}\rightarrow\overline{H}$, $\kappa_{e}^{\ast}\overline{\lambda}=\lambda
\overline{e}$ and $H\left(  \mu\right)  =\kappa_{e}^{\ast}\mathbb{R=R}e$. If
$T:\left(  H,e\right)  \rightarrow\left(  K,v\right)  $ is a unital, positive,
mapping given by a unital $K$-support $h\subseteq H_{h}$ such that $h\subseteq
H\left(  \mu\right)  $, then $\left\{  h_{g}:g\neq v\right\}  \cup\left\{
h_{v}^{e}\right\}  \subseteq H_{h}^{e}\cap\mathbb{R}e=\left\{  0\right\}  $,
which means that $h_{v}=e$ and $T\zeta=T_{h}\zeta=\left(  \zeta,e\right)  v$.
Thus $T=v\odot\overline{e}$ is the trivial nuclear morphism (see Subsection
\ref{subsecPM11}). The $1$-spin factorization of $T$ from Theorem
\ref{propMXO1} is the following
\[%
\begin{array}
[c]{c}%
\\
\\
H
\end{array}%
\begin{array}
[c]{ccc}
& \mathbb{C} & \\
^{\kappa_{e}}\nearrow &  & \searrow^{S}\\
& \overset{T}{\longrightarrow} &
\end{array}%
\begin{array}
[c]{c}%
\\
\\
K
\end{array}
\]
with $S\lambda=\lambda v$, $\lambda\in\mathbb{C}$. One can easily verify that
$S$ is a unital positive map and $S\kappa_{e}=T$. If $\dim\left(  H\right)
=1$, that is only possible positive $L^{2}$-factorization of $T$.

\subsection{$2$-spin factorization\label{subsec2f}}

Now let us test Theorem \ref{propMXO1} in the case of the exact measure
$\mu_{s}=2^{-1}\delta_{s}+2^{-1}\delta_{s_{\ast}}$ corresponding to a pure
state $s\in\partial X$, that is, $\left\Vert s_{0}\right\Vert =1$. As above,
let $T:\left(  H,e\right)  \rightarrow\left(  K,v\right)  $ be a unital
positive map given by a unital $K$-support $h\subseteq H_{h}$ such that
$h\subseteq H\left(  \mu_{s}\right)  $. Using Corollary \ref{corl2}, we obtain
that $H\left(  \mu_{s}\right)  =\mathbb{R}s_{0}\oplus\mathbb{R}e$, and
$\left\{  h_{g}:g\neq v\right\}  \cup\left\{  h_{v}^{e}\right\}  \subseteq
H\left(  \mu_{s}\right)  \cap H_{h}^{e}=\mathbb{R}s_{0}$ with $h_{v}=h_{v}%
^{e}+e$, $\left\Vert h_{v}^{e}\right\Vert \leq1$. It follows that $h_{g}%
=r_{g}s_{0}$, $g\neq v$, and $h_{v}^{e}=r_{v}s_{0}$ with $\left\vert
r_{v}\right\vert \leq1$.

\begin{lemma}
\label{lemIneqr}The family $h$ with $h\subseteq H\left(  \mu_{s}\right)  $ is
a unital $K$-support iff $\sum_{g\neq v}r_{g}^{2}\leq\left(  1-\left\vert
r_{v}\right\vert \right)  ^{2}$.
\end{lemma}

\begin{proof}
To be certain, let us assume that $r_{v}\geq0$, and prove that the fact that
$h$ is a unital $K$-support is equivalent to
\begin{equation}
\sum_{g\neq v}r_{g}^{2}\leq\left(  1-r_{v}\right)  ^{2}. \label{inn}%
\end{equation}
Indeed, since $\zeta=-s_{0}+e\in\mathfrak{c}$ and $\left\Vert s_{0}\right\Vert
=1$, we can use the inequality from Definition \ref{defHsH}. Namely, we have%
\[
\sum_{g\neq v}r_{g}^{2}=\sum_{g\neq v}\left(  -s_{0},r_{g}s_{0}\right)
^{2}=\sum_{g\neq v}\left(  \zeta,h_{g}\right)  ^{2}\leq\left(  \zeta
,h_{v}\right)  ^{2}=\left(  \zeta,r_{v}s_{0}+e\right)  ^{2}=\left(
-r_{v}+1\right)  ^{2},
\]
that is, (\ref{inn}) holds. Conversely, take $\zeta=\zeta_{0}+\lambda
e\in\mathfrak{c}$ with $\left\Vert \zeta_{0}\right\Vert \leq\lambda$. Then
$\left(  \zeta,h_{v}\right)  =r_{v}\left(  \zeta_{0},s_{0}\right)  +\lambda$
with $\left\vert r_{v}\left(  \zeta_{0},s_{0}\right)  \right\vert
\leq\left\vert \left(  \zeta_{0},s_{0}\right)  \right\vert \leq\left\Vert
\zeta_{0}\right\Vert \left\Vert s_{0}\right\Vert \leq\lambda$, that is,
$\left(  \zeta,h_{v}\right)  \geq0$. Actually,
\[
\left(  \zeta_{0},s_{0}\right)  r_{v}+\lambda\geq\left\vert \left(  \zeta
_{0},s_{0}\right)  \right\vert \left(  1-r_{v}\right)
\]
holds. Indeed, if $\left(  \zeta_{0},s_{0}\right)  \geq0$ then $\left(
\zeta_{0},s_{0}\right)  r_{v}+\lambda\geq\left(  \zeta_{0},s_{0}\right)
\left(  r_{v}+1\right)  \geq\left(  \zeta_{0},s_{0}\right)  \left(
1-r_{v}\right)  $. If $\left(  \zeta_{0},s_{0}\right)  \leq0$, then $-\left(
\left(  \zeta_{0},s_{0}\right)  r_{v}+\lambda\right)  \leq-\left(  \zeta
_{0},s_{0}\right)  r_{v}+\left(  \zeta_{0},s_{0}\right)  $, which in turn
implies that $\left(  \zeta_{0},s_{0}\right)  r_{v}+\lambda\geq-\left(
\zeta_{0},s_{0}\right)  \left(  1-r_{v}\right)  =\left\vert \left(  \zeta
_{0},s_{0}\right)  \right\vert \left(  1-r_{v}\right)  $. It follows using
(\ref{inn}) that
\[
\left(  \zeta,h_{v}\right)  ^{2}=\left(  r_{v}\left(  \zeta_{0},s_{0}\right)
+\lambda\right)  ^{2}\geq\left(  \left\vert \left(  \zeta_{0},s_{0}\right)
\right\vert \left(  1-r_{v}\right)  \right)  ^{2}\geq\sum_{g\neq v}r_{g}%
^{2}\left(  \zeta_{0},s_{0}\right)  ^{2}=\sum_{g\neq v}\left(  \zeta
,h_{g}\right)  ^{2},
\]
that is, $h$ is a unital $K$-support. In the case of a negative $r_{v}$ one
needs to use $s_{0}+e$.
\end{proof}

Further, taking into account that $T\zeta=T_{h}\zeta=\sum_{g}\left(
\zeta,h_{g}\right)  g$, we deduce that
\[
T\zeta=\sum_{g\neq v}r_{g}\left(  \zeta,s_{0}\right)  g+\left(  r_{v}\left(
\zeta,s_{0}\right)  +\left(  \zeta,e\right)  \right)  v=\left(  \zeta
,s_{0}\right)  y+\left(  \zeta,e\right)  v,
\]
where $y=\sum_{g}r_{g}g\in K$ with $\left\Vert y\right\Vert ^{2}=\sum_{g}%
r_{g}^{2}\leq\left(  1-\left\vert r_{v}\right\vert \right)  ^{2}+r_{v}^{2}$
(see Lemma \ref{lemIneqr}). Thus $T=y\odot\overline{s_{0}}+v\odot\overline{e}$
is a finite-rank operator. In this case, $\pm y+v=T\left(  \pm s_{0}+e\right)
\geq0$, which means that $\left\vert y\right\vert \leq v$. Thus
\[
T:\left(  H,e\right)  \rightarrow\left(  K,v\right)  ,\quad T=y\odot
\overline{s_{0}}+v\odot\overline{e}\text{,\quad}\left\vert y\right\vert \leq
v
\]
is nuclear morphism (see Definition \ref{defNuc1}). By Theorem \ref{propMXO1},
$T$ has the following $2$-spin positive factorization $T=S\kappa_{s}$, that
is, the diagram
\[%
\begin{array}
[c]{c}%
\\
\\
H
\end{array}%
\begin{array}
[c]{ccc}
& \ell^{2}\left(  2\right)  & \\
^{\kappa_{s}}\nearrow &  & \searrow^{S}\\
& \overset{T}{\longrightarrow} &
\end{array}%
\begin{array}
[c]{c}%
\\
\\
K
\end{array}
\]
commutes for a positive $S$. One can easily verify that
\begin{equation}
S:\ell^{2}\left(  2\right)  \rightarrow K,\quad S=y\odot\overline{f_{s}%
}+v\odot\overline{e_{s}},\quad\left\vert y\right\vert \leq v \label{Ss}%
\end{equation}
that is, $S\left(  \lambda\right)  =\frac{\lambda_{1}}{\sqrt{2}}\left(
v+y\right)  +\frac{\lambda_{2}}{\sqrt{2}}\left(  v-y\right)  $ for all
$\lambda=\left(  \lambda_{1},\lambda_{2}\right)  \in\ell^{2}\left(  2\right)
$. Indeed, using Proposition \ref{propl2}, we have
\[
S\kappa_{s}\zeta=S\left(  \frac{\left(  \zeta,s\right)  }{\sqrt{2}}%
,\frac{\left(  \zeta,s_{\ast}\right)  }{\sqrt{2}}\right)  =\frac{\left(
\zeta,s\right)  }{2}\left(  v+y\right)  +\frac{\left(  \zeta,s_{\ast}\right)
}{2}\left(  v-y\right)  =\left(  \zeta,s_{0}\right)  y+\left(  \zeta,e\right)
v=T\zeta
\]
for all $\zeta\in H$. Using Proposition \ref{propll2K}, we can see that $S$ is
a nuclear (min-max) morphism being a positive factor of $T$. Moreover,
$T:\left(  H,\min\mathfrak{c}\right)  \rightarrow\left(  K,\min\mathfrak{k}%
\right)  $ is matrix positive by Theorem \ref{thnonSep}.

\section{The min and max representations of a spin factor}

In this section we prove the representation theorems for the min and max
quantizations of a spin factor using $2$-spin factors as the building blocks,
and prove the central result on the positive Pietsch factorization of a
nuclear morphism.

\subsection{The min-representation of $\left(  H,e\right)  $}

As above, let $\left(  H,e\right)  $ be a spin factor with its unital cone
$\mathfrak{c}$ and the state space $X=S\left(  \mathfrak{c}\right)  $, and let
us consider the operator system $L^{\infty}\left(  \Omega\right)  $ to be the
operator $\infty$-sum of the operator Hilbert systems $\ell^{2}\left(
2\right)  _{s}$, $s\in\Omega$ for a (nonempty) subset $\Omega\subseteq\partial
X$ (see Subsection \ref{subsecLL}). In the case of $\dim\left(  H\right)  =1$,
we have $\partial X=\varnothing$ (or $X=\left\{  e\right\}  $), and it is
convenient to put $L^{\infty}\left(  \Omega\right)  =\mathbb{C}$. If
$\dim\left(  H\right)  >1$, then $\partial X\neq\varnothing$ and
$e\notin\partial X$. For every $s\in\Omega$ we have the exact measure $\mu
_{s}$ on $X$ (see Proposition \ref{propl2}) with $L^{2}\left(  X,\mu
_{s}\right)  =\ell^{2}\left(  2\right)  _{s}$ (we use the index $s$ to specify
$\mu_{s}$) and the related Kadison $L^{2}$-representation $\kappa
_{s}:H\rightarrow\ell^{2}\left(  2\right)  _{s}$. We define their $\infty
$-sum
\[
\kappa_{\Omega}:H\longrightarrow L^{\infty}\left(  \Omega\right)  ,\quad
\kappa_{\Omega}=%
{\textstyle\bigoplus\limits_{s\in\Omega}^{\infty}}
\kappa_{s}%
\]
to be a unital, linear, $\ast$-representation of $H$.

\begin{theorem}
\label{thHSl2}The representation $\kappa_{\Omega}:\left(  H,\min
\mathfrak{c}\right)  \rightarrow L^{\infty}\left(  \Omega\right)  $ is a
unital, matrix positive map. The representation $\kappa_{\Omega}$ implements a
matrix isometric and matrix order isomorphism of $M\left(  H,\min
\mathfrak{c}\right)  $ onto $M\left(  \operatorname{im}\kappa_{\Omega}\right)
\cap M\left(  L^{\infty}\left(  \Omega\right)  \right)  _{+}$ whenever
$\Omega\subseteq\partial X$ is an essential subset. Thus, we have
\[
\left\Vert \kappa_{\Omega}^{\left(  \infty\right)  }\left(  \zeta\right)
\right\Vert =\left\Vert \zeta\right\Vert _{\min},\zeta\in M\left(  H\right)
\text{,\quad and\quad}\kappa_{\Omega}^{\left(  \infty\right)  }\left(
\min\mathfrak{c}\right)  =M\left(  \operatorname{im}\kappa_{\Omega}\right)
\cap M\left(  L^{\infty}\left(  \Omega\right)  \right)  _{+}.
\]
In particular, $\left\Vert \kappa_{\Omega}\left(  \zeta\right)  \right\Vert
=\left\Vert \zeta\right\Vert _{e}$ for all $\zeta\in H$.
\end{theorem}

\begin{proof}
Take $\zeta=\left[  \zeta_{ij}\right]  _{i,j}\in M_{n}\left(  H\right)  $.
Then $\kappa_{\Omega}^{\left(  \infty\right)  }\left(  \zeta\right)  \in
M_{n}\left(  L^{\infty}\left(  \Omega\right)  \right)  $ and we have
\begin{align*}
\kappa_{\Omega}^{\left(  \infty\right)  }\left(  \zeta\right)   &  =\left(
\kappa_{s}^{\left(  \infty\right)  }\left(  \zeta\right)  \right)
_{s}=\left(  \left[  \left\langle \zeta_{ij,},s\right\rangle /\sqrt
{2},\left\langle \zeta_{ij,},s_{\ast}\right\rangle /\sqrt{2}\right]
_{i,j}\right)  _{s}=\left(  \left[  \left\langle \zeta_{ij,},s_{0}%
\right\rangle f_{s}+\left\langle \zeta_{ij,},e\right\rangle e_{s}\right]
_{i,j}\right)  _{s}\\
&  =\left(  \left\langle \left\langle \zeta,\overline{s_{0}}\right\rangle
\right\rangle f_{s}^{\oplus n}+\left\langle \left\langle \zeta,\overline
{e}\right\rangle \right\rangle e_{s}^{\oplus n}\right)  _{s}.
\end{align*}
Since $\kappa_{s}^{\left(  \infty\right)  }\left(  \min\mathfrak{c}\right)
\subseteq M\left(  \ell^{2}\left(  2\right)  _{s}\right)  _{+}$ (see Corollary
\ref{corl21}) for every $s\in\partial X$, it follows that $\kappa_{\Omega
}^{\left(  \infty\right)  }\left(  \min\mathfrak{c}\right)  \subseteq M\left(
L^{\infty}\left(  \Omega\right)  \right)  _{+}$, that is, $\kappa_{\Omega}$ is
a matrix positive map for any subset $\Omega\subseteq\partial X$.

Now assume that $\Omega\subseteq\partial X$ is an essential subset, that is,
$\Omega_{\ast}=\Omega$ and $\operatorname{co}\left(  \Omega\right)  ^{-}=X$ is
the $\sigma\left(  \overline{H},H\right)  $-closure (see Subsection
\ref{subsecUc}). It follows (see Subsection \ref{subsecll2}) that
\begin{align*}
\left\Vert \kappa_{\Omega}^{\left(  \infty\right)  }\left(  \zeta\right)
\right\Vert  &  =\sup\left\{  \max\left\Vert \left\langle \left\langle
\zeta,\overline{e}\right\rangle \right\rangle \pm\left\langle \left\langle
\zeta,\overline{s_{0}}\right\rangle \right\rangle \right\Vert :s\in
\Omega\right\}  =\sup\left\{  \left\Vert \left\langle \zeta,s\right\rangle
\right\Vert :s\in\Omega\right\} \\
&  =\sup\left\Vert \left\langle \zeta,\operatorname{co}\Omega\right\rangle
\right\Vert =\sup\left\Vert \left\langle \zeta,X\right\rangle \right\Vert
=\left\Vert \zeta\right\Vert _{\min},
\end{align*}
that is, $\kappa_{\Omega}$ is a matrix isometry.

Finally, assume that $\kappa_{\Omega}^{\left(  \infty\right)  }\left(
\zeta\right)  \in M_{n}\left(  L^{\infty}\left(  \Omega\right)  \right)  _{+}$
for some $\zeta\in M_{n}\left(  H\right)  $, which can be assumed to be
hermitian. Then $\left\langle \left\langle \zeta,e\right\rangle \right\rangle
\geq0$, and $-\left\langle \left\langle \zeta,\overline{e}\right\rangle
\right\rangle \leq\left\langle \left\langle \zeta,\overline{s_{0}%
}\right\rangle \right\rangle \leq\left\langle \left\langle \zeta,\overline
{e}\right\rangle \right\rangle $ holds for all $s\in\Omega$ (see Subsection
\ref{subsecLL}). It follows that $\left\langle \left\langle \zeta
,s\right\rangle \right\rangle \geq0$ for all $s\in\Omega$, which means that
$\zeta\in\Omega^{\boxdot}$ in $M\left(  H\right)  _{h}$. But $\min
\mathfrak{c}=X^{\boxdot}$ and $\operatorname{co}\left(  \Omega\right)  ^{-}%
=X$, therefore $\min\mathfrak{c}=\Omega^{\boxdot}$. Whence $\zeta\in
\min\mathfrak{c}$.
\end{proof}

In particular, $\kappa_{\partial X}$ turns out to be a matrix isometry and
matrix order isomorphism onto its range thanks to Theorem \ref{thHSl2} applied
to the essential set $\Omega=\partial X$.

\subsection{The max-representation of $\left(  H,e\right)  $}

Now consider the predual $L^{1}\left(  \Omega\right)  $ of the Banach space
$L^{\infty}\left(  \Omega\right)  $ for a nonempty subset $\Omega
\subseteq\partial X$. Then
\[
\kappa_{\Omega}^{\ast}:\overline{L^{1}\left(  \Omega\right)  }\longrightarrow
\overline{H},\quad\kappa_{\Omega}^{\ast}=\sum_{s\in\Omega}\kappa_{s}^{\ast}%
\]
is the dual operator to $\kappa_{\Omega}$ being restricted to $L^{1}\left(
\Omega\right)  $. Recall that $L^{1}\left(  \Omega\right)  $ is a $\ast
$-subspace (denoted by $L^{1}\left(  \Omega\right)  $) of $L^{\infty}\left(
\Omega\right)  ^{\ast}$ (see Subsection \ref{subsecDQC}), and
\[
\left\langle \zeta,\kappa_{\Omega}^{\ast}\overline{\theta}\right\rangle
=\left\langle \kappa_{\Omega}\zeta,\overline{\theta}\right\rangle
=\left\langle \left(  \kappa_{s}\left(  \zeta\right)  \right)  _{s}%
,\overline{\theta}\right\rangle =\sum_{s}\left\langle \kappa_{s}\left(
\zeta\right)  ,\overline{\theta_{s}}\right\rangle =\sum_{s}\left\langle
\zeta,\kappa_{s}^{\ast}\left(  \overline{\theta_{s}}\right)  \right\rangle
\]
holds for all $\zeta\in H$. By the Uniform Boundedness Principle, we deduce
that $\kappa_{\Omega}^{\ast}\overline{\theta}=\sum_{s\in\Omega}\kappa
_{s}^{\ast}\left(  \overline{\theta}\right)  $, which justifies the notation
$\kappa_{\Omega}^{\ast}=\sum_{s\in\Omega}\kappa_{s}^{\ast}$. In particular, we
have \
\[
\left(  \kappa_{\Omega}^{\ast}\right)  ^{\left(  \infty\right)  }\left(
\overline{\theta}\right)  =\left[  \kappa_{\Omega}^{\ast}\overline{\theta
_{ij}}\right]  _{i,j}=\left[  \sum_{s\in\Omega}\left(  \kappa_{s}^{\ast
}\right)  ^{\left(  \infty\right)  }\left(  \overline{\theta_{ij}}\right)
\right]  _{i,j}=\sum_{s\in\Omega}\left(  \kappa_{s}^{\ast}\right)  ^{\left(
\infty\right)  }\left(  \overline{\theta}\right)
\]
for all $\theta\in M\left(  L^{1}\left(  \Omega\right)  \right)  $. Recall
that $L^{1}\left(  \Omega\right)  $ has the matrix positivity $M\left(
L^{1}\left(  \Omega\right)  \right)  _{+}$ given by the quantum cone induced
from $M\left(  L^{\infty}\left(  \Omega\right)  \right)  _{+}$ (see Lemma
\ref{lemL1L}).

\begin{lemma}
\label{lemmax1}The mapping $\kappa_{\Omega}^{\ast}:\overline{L^{1}\left(
\Omega\right)  }\rightarrow\overline{H}$ is matrix positive in the following
sense
\[
\left(  \kappa_{\Omega}^{\ast}\right)  ^{\left(  \infty\right)  }\left(
M\left(  L^{1}\left(  \Omega\right)  \right)  _{+}\right)  \subseteq
\max\overline{\mathfrak{c}}.
\]

\end{lemma}

\begin{proof}
By Corollary \ref{corl21}, we obtain that $\kappa_{s}^{\left(  \infty\right)
}\left(  \min\mathfrak{c}\right)  \subseteq M\left(  \ell_{2}\left(  2\right)
\right)  _{+}$ holds for every $s$. Using Proposition \ref{propl2U} and the
min-max duality (\ref{mmd}), we deduce that
\[
\left(  \kappa_{s}^{\ast}\right)  ^{\left(  \infty\right)  }\left(  M\left(
\overline{\ell_{2}\left(  2\right)  }\right)  _{+}\right)  =\left(  \kappa
_{s}^{\ast}\right)  ^{\left(  \infty\right)  }\left(  M\left(  \ell^{2}\left(
2\right)  \right)  _{+}^{\boxdot}\right)  \subseteq\left(  \min\mathfrak{c}%
\right)  ^{\boxdot}=\max\overline{\mathfrak{c}}.
\]
In particular, we have
\begin{align*}
\left(  \kappa_{\Omega}^{\ast}\right)  ^{\left(  \infty\right)  }\left(
M\left(  L^{1}\left(  \Omega\right)  \right)  _{+}\right)   &  =\left(
\kappa_{\Omega}^{\ast}\right)  ^{\left(  \infty\right)  }\left(  M\left(
L^{1}\left(  \Omega\right)  \right)  _{h}\cap%
{\textstyle\bigoplus\limits_{s\in\Omega}^{\infty}}
M\left(  \overline{\ell^{2}\left(  2\right)  _{s}}\right)  _{+}\right) \\
&  \subseteq\sum_{s\in\Omega}\left(  \kappa_{s}^{\ast}\right)  ^{\left(
\infty\right)  }\left(  M\left(  \overline{\ell_{2}\left(  2\right)  }\right)
_{+}\right)  \subseteq\max\overline{\mathfrak{c}},
\end{align*}
for $\max\overline{\mathfrak{c}}$ is an $\mathfrak{s}\left(  H,\overline
{H}\right)  $-closed (see Theorem \ref{tdos}), quantum cone on $\overline{H}$.
\end{proof}

Now we can prove the following max corepresentation theorem for $\left(
H,e\right)  $.

\begin{theorem}
\label{thmaxT}If $\Omega\subseteq\partial X$ is an essential subset, then the
$\ast$-representation $\kappa_{\Omega}^{\ast}:L^{1}\left(  \Omega\right)
\rightarrow\left(  \overline{H},\max\overline{\mathfrak{c}}\right)  $ is a
quotient morphism in the sense of
\[
\left(  \kappa_{\Omega}^{\ast}\right)  ^{\left(  \infty\right)  }\left(
M\left(  L^{1}\left(  \Omega\right)  \right)  _{+}\right)  ^{-}=\max
\overline{\mathfrak{c}},
\]
where the closure stands for the $\mathfrak{s}\left(  \overline{H},H\right)
$-closure on $\overline{H}$.
\end{theorem}

\begin{proof}
By Lemma \ref{lemmax1}, we only need to prove the inclusion $\max
\overline{\mathfrak{c}}\subseteq\left(  \kappa_{\Omega}^{\ast}\right)
^{\left(  \infty\right)  }\left(  M\left(  L^{1}\left(  \Omega\right)
\right)  _{+}\right)  ^{-}$. Take $\overline{\zeta}\in M_{n}\left(
\overline{H}\right)  \cap\max\overline{\mathfrak{c}}$. Taking into account
that $\max\overline{\mathfrak{c}}=\left(  \min\mathfrak{c}\right)  ^{\boxdot}$
(see \ref{mmd}), we conclude that $\zeta:H\rightarrow M_{n}$ is a min-matrix
positive map, that is, $\zeta^{\left(  \infty\right)  }\left(  \min
\mathfrak{c}\right)  \subseteq M\left(  M_{n}\right)  _{+}$. By the
min-representation Theorem \ref{thHSl2}, $\left(  H,\min\mathfrak{c}\right)  $
is identified with an operator subsystem of $L^{\infty}\left(  \Omega\right)
$. By Arveson-Hahn-Banach Theorem \cite[5.1.7]{ER}, we conclude that $\zeta$
has a matrix positive extension $\theta:L^{\infty}\left(  \Omega\right)
\rightarrow M_{n}$. Thus $\overline{\theta}\in M_{n}\left(  L^{\infty}\left(
\Omega\right)  ^{\ast}\right)  _{+}$ and $\overline{\zeta}=\left(
\kappa_{\Omega}^{\ast}\right)  ^{\left(  \infty\right)  }\left(
\overline{\theta}\right)  $. By Corollary \ref{corL1L}, we deduce that
$\overline{\theta}\in M_{n}\left(  L^{1}\left(  \Omega\right)  \right)
_{+}^{-w^{\ast}}$, that is, $\theta=\mathfrak{s}\left(  L^{\infty}\left(
\Omega\right)  ^{\ast},L^{\infty}\left(  \Omega\right)  \right)  $%
-$\lim_{\lambda}\theta_{\lambda}$ for a certain net $\left\{  \theta_{\lambda
}\right\}  \subseteq M_{n}\left(  L^{1}\left(  \Omega\right)  \right)  _{+}$.
But $\kappa_{\Omega}^{\ast}:L^{\infty}\left(  \Omega\right)  ^{\ast
}\rightarrow\overline{H}$ being the dual to $\kappa_{\Omega}$ is a
weak$^{\ast}$ continuous linear map. Using Corollary \ref{corconj1}, we obtain
that $\left(  \kappa_{\Omega}^{\ast}\right)  ^{\left(  \infty\right)
}:M\left(  L^{\infty}\left(  \Omega\right)  ^{\ast}\right)  \rightarrow
M\left(  \overline{H}\right)  $ is continuous in the related weak quantum
topologies. It follows that
\[
\overline{\zeta}=\left(  \kappa_{\Omega}^{\ast}\right)  ^{\left(
\infty\right)  }\left(  \overline{\theta}\right)  =\mathfrak{s}\left(
\overline{H},H\right)  \text{-}\lim_{\lambda}\left(  \kappa_{\Omega}^{\ast
}\right)  ^{\left(  \infty\right)  }\left(  \overline{\theta_{\lambda}%
}\right)  .
\]
But $\left\{  \left(  \kappa_{\Omega}^{\ast}\right)  ^{\left(  \infty\right)
}\left(  \overline{\theta_{\lambda}}\right)  \right\}  \subseteq\left(
\kappa_{\Omega}^{\ast}\right)  ^{\left(  \infty\right)  }\left(  M\left(
L^{1}\left(  \Omega\right)  \right)  _{+}\right)  $, therefore $\overline
{\zeta}\in\left(  \kappa_{\Omega}^{\ast}\right)  ^{\left(  \infty\right)
}\left(  M\left(  L^{1}\left(  \Omega\right)  \right)  _{+}\right)  ^{-}$.
Whence $\kappa_{\Omega}^{\ast}:L^{1}\left(  \Omega\right)  \rightarrow\left(
\overline{H},\max\overline{\mathfrak{c}}\right)  $ is a quotient morphism.
\end{proof}

Thus $\max\overline{\mathfrak{c}}$ can be realized as the quotient of
$L^{1}\left(  \partial X\right)  $ whereas $\min\mathfrak{c}$ comes from the
operator system $L^{\infty}\left(  \partial X\right)  $. Both $L^{1}\left(
\partial X\right)  $ and $L^{\infty}\left(  \partial X\right)  $ have the same
building blocks $\ell^{2}\left(  2\right)  _{s}$, $s\in\partial X$. For the
quotients of operator systems in the non-unital case, we refer the reader to
the recent works \cite{Jia} and \cite{R}.

\subsection{Noncommutative order factorization of Pietsch}

Now we can prove the following central result on the factorization.

\begin{theorem}
\label{thD}Let $T:\left(  H,e\right)  \rightarrow\left(  K,v\right)  $ be a
unital, positive map of the spin factors. Then $T$ admits the following matrix
positive factorization%
\[%
\begin{array}
[c]{c}%
\\
\\
\left(  H,\min\mathfrak{c}\right)
\end{array}%
\begin{array}
[c]{ccc}
& L^{\infty}\left(  \Omega\right)  & \\
^{\kappa_{\Omega}}\nearrow &  & \searrow^{S}\\
& \overset{T}{\longrightarrow} &
\end{array}%
\begin{array}
[c]{c}%
\\
\\
\left(  K,\max\mathfrak{k}\right)
\end{array}
\]
for a subset $\Omega\subseteq\partial S\left(  \mathfrak{c}\right)  $ and a
(matrix) positive operator $S:L^{\infty}\left(  \Omega\right)  \rightarrow K$
if and only if $T$ is a nuclear morphism. In particular, a nuclear morphism
$T$ is min-max matrix positive, and it is separable if and only if so is its
positive factor $S$.
\end{theorem}

\begin{proof}
First, if $T=v\odot\overline{e}$ is the trivial nuclear morphism, then we put
$\Omega=\varnothing$, $L^{\infty}\left(  \Omega\right)  =\mathbb{C}$, and the
factorization follows from Theorem \ref{propMXO1} (see Subsection
\ref{subsec1f}).

Now assume that $T$ is a nontrivial, nuclear morphism. Based on Remark
\ref{remIndex}, we conclude that $T=\sum_{s\in\Omega}y_{s}\odot\overline
{s_{0}}+v\odot\overline{e}$ for a subset $\Omega\subseteq\partial S\left(
\mathfrak{c}\right)  $, and $\left\{  y_{s}:s\in\Omega\right\}  \subseteq
K_{h}$ with $\left\vert y_{s}\right\vert \leq v_{s}$ and $\sum_{s\in\Omega
}v_{s}=v$. For every $s\in\Omega$ we put $T_{s}=y_{s}\odot\overline{s_{0}%
}+v_{s}\odot\overline{e}$ to be a 2-rank operator from $H$ to $K$, and also
put
\[
S_{s}:\ell^{2}\left(  2\right)  _{s}\rightarrow K,\quad S_{s}=y_{s}%
\odot\overline{f_{s}}+v_{s}\odot\overline{e_{s}}%
\]
to be a (non-unital) linear $\ast$-map such that $S_{s}\left(  \lambda\right)
=\frac{\lambda_{1}}{\sqrt{2}}\left(  v_{s}+y_{s}\right)  +\frac{\lambda_{2}%
}{\sqrt{2}}\left(  v_{s}-y_{s}\right)  $ for all $\lambda=\left(  \lambda
_{1},\lambda_{s}\right)  \in\ell^{2}\left(  2\right)  _{s}$ (see (\ref{Ss})).
Notice that
\begin{equation}
S_{s}\kappa_{s}\zeta=\frac{\left\langle \zeta,s\right\rangle }{2}\left(
v_{s}+y_{s}\right)  +\frac{\left\langle \zeta,s_{\ast}\right\rangle }%
{2}\left(  v_{s}-y_{s}\right)  =\left(  \zeta,s_{0}\right)  y_{s}+\left(
\zeta,e\right)  v_{s}=T_{s}\zeta, \label{SkT}%
\end{equation}
that is, $S_{s}\kappa_{s}=T_{s}$ (see Subsection \ref{subsec2f}). Taking into
account that $\left\vert y_{s}\right\vert \leq v_{s}$, we deduce that $S_{s}$
is positive by Proposition \ref{propll2K}. In particular, $T_{s}$ is positive.

Further, we put $S\eta=\sum_{s\in\Omega}S_{s}\eta_{s}$ for every $\eta=\left(
\eta_{s}\right)  _{s}\in L^{\infty}\left(  \Omega\right)  $. Since $\left\vert
y_{s}\right\vert \leq v_{s}$ and $\left\Vert y_{s}\right\Vert \leq6\left\Vert
v_{s}\right\Vert $ (see Corollary \ref{coryz}), $s\in S$, and $\sum
_{s\in\Omega}\left\Vert v_{s}\right\Vert <\infty$ (see Lemma \ref{lemASP}), it
follows that
\[
S=\sum_{s\in\Omega}y_{s}\odot\overline{f_{s}}+v_{s}\odot\overline{e_{s}}%
,\quad\left\Vert S\right\Vert _{1}\leq\sum_{s\in\Omega}\left\Vert
y_{s}\right\Vert \left\Vert \overline{f_{s}}\right\Vert +\left\Vert
v_{s}\right\Vert \left\Vert \overline{e_{s}}\right\Vert \leq7\sum_{s\in\Omega
}\left\Vert v_{s}\right\Vert ,
\]
that is, $S$ is a nuclear operator. But $S|\ell^{2}\left(  2\right)
_{s}=S_{s}$ is positive for every $s$, which means that $S$ is a locally
positive, nuclear operator. By Proposition \ref{propTech1}, we conclude that
$S$ is a positive map. Moreover,
\[
S\kappa_{\Omega}=\left(  \sum_{s\in\Omega}S_{s}\right)
{\textstyle\bigoplus\limits_{s\in\Omega}^{\infty}}
\kappa_{s}=\sum_{s\in\Omega}S_{s}\kappa_{s}=\sum_{s\in\Omega}T_{s}=T,
\]
that is, $T=S\kappa_{\Omega}$.

Conversely, assume that $T$ admits a factorization for a positive operator
$S:L^{\infty}\left(  \Omega\right)  \rightarrow K$. By Proposition
\ref{propTech1}, we conclude that $S$ is a locally positive, nuclear operator.
By Proposition \ref{propll2K}, we obtain that $S|\ell^{2}\left(  2\right)
_{s}=y_{s}\odot\overline{f_{s}}+v_{s}\odot\overline{e_{s}}$ with $\left\vert
y_{s}\right\vert \leq v_{s}$ for every $s$. It follows that $S=\sum
_{s\in\Omega}y_{s}\odot\overline{f_{s}}+v_{s}\odot\overline{e_{s}}$ with
$\left\vert y_{s}\right\vert \leq v_{s}$ and $\sum_{s\in\Omega}v_{s}=v$. As
above, we deduce that%
\[
T=S\kappa_{\Omega}=\sum_{s\in\Omega}y_{s}\odot\overline{s_{0}}+v_{s}%
\odot\overline{e}=\sum_{s\in\Omega}y_{s}\odot\overline{s_{0}}+v\odot
\overline{e}.
\]
Based again on Remark \ref{remIndex}, we conclude that $T$ is a nuclear morphism.

Finally, consider the case of a separable morphism $T$. Based on Corollary
\ref{corSepp} (see to the proof), we obtain that $y_{s}=-v_{s}$, $s\in\Omega$
and
\[
T=\sum_{s\in\Omega}v_{s}\odot-\overline{s_{0}}+v_{s}\odot\overline{e}%
=\sum_{s\in\Omega}v_{s}\odot s_{\ast}.
\]
In this case, we have $S=\sum_{s\in\Omega}\left(  -v_{s}\right)
\odot\overline{f_{s}}+v_{s}\odot\overline{e_{s}}=\sum_{s\in\Omega}v_{s}%
\odot\left(  -\overline{f_{s}}+\overline{e_{s}}\right)  $, that is, $S$ is a
separable morphism too. Conversely, if $S$ is a separable morphism then so is
$S|\ell^{2}\left(  2\right)  _{s}$ for each $s$. Moreover, $S|\ell^{2}\left(
2\right)  _{s}=y_{s}\odot\overline{f_{s}}+v_{s}\odot\overline{e_{s}}$ with
$\left\vert y_{s}\right\vert \leq v_{s}$ being a positive operator (see
Proposition \ref{propll2K}). Using again Corollary \ref{corSepp}, we conclude
that $y_{s}=-v_{s}$ and $S|\ell^{2}\left(  2\right)  _{s}=v_{s}\odot\left(
-\overline{f_{s}}+\overline{e_{s}}\right)  $. By Proposition \ref{propTech1},
we deduce that $S=\sum_{s}v_{s}\odot\left(  -\overline{f_{s}}+\overline{e_{s}%
}\right)  $ is a nuclear morphism. Moreover, as in (\ref{SkT}), we have
\[
S\kappa_{\Omega}\zeta=\sum_{s}\frac{\left\langle \zeta,s_{\ast}\right\rangle
}{2}\left(  2v_{s}\right)  =\sum_{s}\left(  v_{s}\odot s_{\ast}\right)
\left(  \zeta\right)
\]
for all $\zeta\in H$, that is, $T=\sum_{s}\left(  v_{s}\odot s_{\ast}\right)
$ is a separable morphism.

Finally, notice that $S:L^{\infty}\left(  \Omega\right)  \rightarrow\left(
K,\max\mathfrak{k}\right)  $ is matrix positive automatically by Proposition
\ref{propTech1}. Moreover, $\kappa_{\Omega}:\left(  H,\min\mathfrak{c}\right)
\rightarrow L^{\infty}\left(  \Omega\right)  $ is matrix positive by virtue of
Theorem \ref{thHSl2}. Whence $T=S\kappa_{\Omega}:\left(  H,\min\mathfrak{c}%
\right)  \rightarrow\left(  K,\max\mathfrak{k}\right)  $ is matrix positive.
\end{proof}

In the case of a singleton $\Omega=\left\{  s\right\}  \subseteq\partial
S\left(  \mathfrak{c}\right)  $ the factorization Theorem \ref{thD} is reduced
to one of Theorem \ref{propMXO1} applied to the case of the exact measure
$\mu_{s}$ on $S\left(  \mathfrak{c}\right)  $ (see Proposition \ref{propl2}).

\begin{corollary}
If $T:\ell^{2}\left(  m+1\right)  \rightarrow\left(  K,v\right)  $ is any
unital, positive map then
\[
T^{\left(  \infty\right)  }\left(  \min\mathfrak{c}\right)  \subseteq
\max\mathfrak{k}-\left\{  v\right\}  ^{c}.
\]

\end{corollary}

\begin{proof}
In the case of $H=\ell^{2}\left(  m+1\right)  $, we have $T=mN-\left(
m-1\right)  \left(  v\odot\overline{e}\right)  $ for a nuclear morphism $N$
thanks to Lemma \ref{lemNuc12}. By Theorem \ref{thD}, we obtain that
$N^{\left(  \infty\right)  }\left(  \min\mathfrak{c}\right)  \subseteq
\max\mathfrak{k}$. If $\zeta\in M_{n}\left(  H\right)  \cap\min\mathfrak{c}$
then $\left\langle \left\langle \zeta,\overline{e}\right\rangle \right\rangle
\geq0$ and $\left(  m-1\right)  \left\langle \left\langle \zeta,\overline
{e}\right\rangle \right\rangle v^{\oplus n}=\left(  m-1\right)  \left\langle
\left\langle \zeta,\overline{e}\right\rangle \right\rangle ^{1/2}v^{\oplus
n}\left\langle \left\langle \zeta,\overline{e}\right\rangle \right\rangle
^{1/2}\in\left\{  v\right\}  ^{c}$. It follows that $T^{\left(  \infty\right)
}\left(  \min\mathfrak{c}\right)  \subseteq N^{\left(  \infty\right)  }\left(
\min\mathfrak{c}\right)  -\left\{  v\right\}  ^{c}\subseteq\max\mathfrak{k}%
-\left\{  v\right\}  ^{c}$.
\end{proof}

Not every unital positve map on a finite dimensional spin factor is a nuclear
morphism though it is a nuclear operator.

\textbf{Example. }The identity operator $I:\ell^{2}\left(  m+1\right)
\rightarrow\ell^{2}\left(  m+1\right)  $ being a unital, positive map is not a
nuclear morphism once $m\geq2$. Indeed, if it were a nuclear morphism then
\[
\min\ell^{2}\left(  m+1\right)  _{+}=I^{\left(  \infty\right)  }\left(
\min\ell^{2}\left(  m+1\right)  _{+}\right)  \subseteq\max\ell^{2}\left(
m+1\right)  _{+}\subseteq\min\ell^{2}\left(  m+1\right)  _{+},
\]
that is, $\min\ell^{2}\left(  m+1\right)  _{+}=\max\ell^{2}\left(  m+1\right)
_{+}$. But $\ell^{2}\left(  m+1\right)  $ has the quantum order $M\left(
\ell^{2}\left(  m+1\right)  \right)  _{+}$ corresponding to the operator
Hilbert space $\ell^{2}\left(  m+1\right)  $ with
\[
\mathcal{S}\left(  M\left(  \ell^{2}\left(  m+1\right)  \right)  _{+}\right)
=\overline{M\left(  \ell^{2}\left(  m\right)  \right)  _{h}\cap
\operatorname{ball}\left\Vert \cdot\right\Vert _{o}}+\overline{\mathfrak{e}}%
\]
(see \cite{Dohs} and Corollary \ref{corll2o}). Notice that
$\operatorname{ball}M\left(  \ell^{2}\left(  m\right)  \right)  =\mathcal{S}%
\left(  M\left(  \ell^{2}\left(  m+1\right)  \right)  _{+}\right)  ^{\odot
}\cap M\left(  \ell^{2}\left(  m\right)  \right)  $. It follows that $\min
\ell^{2}\left(  m\right)  =\max\ell^{2}\left(  m\right)  $ over the spin
factor $\ell^{2}\left(  m\right)  $ (see also \cite{DSbM}). That is possible
only if $m\leq1$, a contradiction.

\textbf{Concluding Remark. }Notice that a nuclear morphism $T:\left(
H,e\right)  \rightarrow\left(  K,v\right)  $ turns out to be min-max-matrix
positive map, whereas it may not be separable by Theorem \ref{thnonSep}.
Actually, $T+w\odot\overline{e}$ is a separable morphism for some
$w\in\mathfrak{k}$ by Proposition \ref{propNucMor}, and every separable
morphism is min-max-matrix positive \cite{PaulTT}. Wheather the min-max
positive maps of the spin factors are exactly nuclear morphisms or not remains unclear.

\section{Appendix\label{secApp}}

In this section we provide the paper with some material from the theory of A.
Pietsch on absolutely summable maps with their factorizations, and analyze the
spin factor $L^{2}\left(  X,\mu\right)  $ corresponding to a probability
measure $\mu$.

\subsection{The band generated by a Radon measure\label{subsecARM}}

Let $X$ be a compact topological space. It is well known \cite[Ch. V]{BourInt}
that $\mathcal{M}\left(  X\right)  _{h}$ is a Dedekind complete vector lattice
with its lattice operations $\vee$ (sup) and $\wedge$ (inf). A real vector
subspace $V\subseteq\mathcal{M}\left(  X\right)  _{h}$ is said to be a
Dedekind closed subspace if it contains $\vee S$ and $\wedge S$ for every
$S\subseteq V$. A vector subspace $I\subseteq\mathcal{M}\left(  X\right)
_{h}$ is said to be \textit{an ideal of} $\mathcal{M}\left(  X\right)  _{h}$
if $\left\vert \lambda\right\vert \leq\left\vert \mu\right\vert $ for
$\lambda\in\mathcal{M}\left(  X\right)  _{h}$ and $\mu\in I$ implies that
$\lambda\in I$. In this case, $\left\vert \mu\right\vert ,\mu_{+},\mu_{-}\in
I$ whenever $\mu\in I$, and $I$ turns out to be a vector sublattice. A subset
$S\subseteq\mathcal{M}\left(  X\right)  _{h}$ generates an ideal to be the
smallest ideal of $\mathcal{M}\left(  X\right)  _{h}$ containing $S$. A
Dedekind closed ideal is called \textit{a band. }The band in $\mathcal{M}%
\left(  X\right)  _{h}$ generated by a singleton $\left\{  \mu\right\}  $ is
denoted by $I_{\mu}\left(  X\right)  $. It turns out that $I_{\mu}\left(
X\right)  =I_{\left\vert \mu\right\vert }\left(  X\right)  $, and $\lambda
\in\mathcal{M}\left(  X\right)  _{+}$ belongs to $I_{\mu}\left(  X\right)  $
iff $\lambda=\vee\left\{  \lambda\wedge n\left\vert \mu\right\vert
:n\in\mathbb{N}\right\}  $.

The $L^{p}$-spaces corresponding to a Radon measure $\mu\in\mathcal{M}\left(
X\right)  _{+}$ are denoted by $L^{p}\left(  X,\mu\right)  $, $1\leq
p\leq\infty$, which are vector $\ast$-spaces. The Banach space $L^{1}\left(
X,\mu\right)  $ is identified with the band $I_{\mu}\left(  X\right)  $ of
$\mathcal{M}\left(  X\right)  $ through the isometry $L^{1}\left(
X,\mu\right)  \rightarrow\mathcal{M}\left(  X\right)  $, $\eta\mapsto\eta\mu$,
where $\left\langle h,\eta\mu\right\rangle =\int h\left(  t\right)
\eta\left(  t\right)  d\mu$ for all $h\in C\left(  X\right)  $. That is the
well known Lebesgue-Nikodym theorem \cite[Ch.V, 5.5, Theorem 2]{BourInt}.

If $\mu\in\mathcal{M}\left(  X\right)  $ then $\left\langle h,\left\vert
\mu\right\vert \right\rangle =\vee\left\{  \left\langle w,\mu\right\rangle
:w\in C\left(  X\right)  ,\left\vert w\right\vert \leq h\right\}  $, $h\in
C\left(  X\right)  _{+}$ defines the measure $\left\vert \mu\right\vert
\in\mathcal{M}\left(  X\right)  _{+}$ such that the polar decomposition
$\mu=u\left\vert \mu\right\vert $ holds for a Borel function $u$ on $X$ such
that $\left\vert u\right\vert =1$ for $\left\vert \mu\right\vert $-almost everywhere.

Fix $\mu\in\mathcal{M}\left(  X\right)  _{+}$. Recall that a point $s\in X$ is
said to be\textit{ a }$\mu$\textit{-mass }if $\mu\left(  s\right)  >0$. Notice
that $s$ is a unique mass with respect to $\delta_{s}$.

\begin{lemma}
\label{lematom1}A point $s\in X$ is a $\mu$-mass iff $\delta_{s}\in I_{\mu
}\left(  X\right)  $. In this case $\delta_{s}=s^{\prime}\mu$ with $s^{\prime
}\in L^{2}\left(  X,\mu\right)  $. In this case, $s^{\prime}=\mu\left(
s\right)  ^{-1}\left[  s\right]  $.
\end{lemma}

\begin{proof}
First assume that $s$ is a $\mu$-mass. Take a Borel set $N\subseteq X$ such
that $\mu\left(  N\right)  =0$. Then $s\notin N$, which in turn implies that
$\delta_{s}\left(  N\right)  =0$. Hence $\delta_{s}$ is absolutely continuous
with respect to $\mu$. By Lebesgue-Nikodym theorem, $\delta_{s}=s^{\prime}%
\mu\in I_{\mu}\left(  X\right)  $, $s^{\prime}\left(  t\right)  \geq0$ for
$\mu$-almost all $t\in X$, and $s^{\prime}\in L^{1}\left(  X,\mu\right)  $.
But $s^{\prime}\left(  s\right)  =\left\langle s^{\prime},\delta
_{s}\right\rangle =\left\langle s^{\prime},s^{\prime}\mu\right\rangle
=\int\left(  s^{\prime}\right)  ^{2}d\mu$, that is, $s^{\prime}\in
L^{2}\left(  X,\mu\right)  $. Conversely, suppose that $\delta_{s}\in I_{\mu
}\left(  X\right)  $. Since $\left\{  s\right\}  $ is a Borel set, the
condition $\mu\left(  s\right)  =0$ would imply that $\delta_{s}\left(
s\right)  =0$, a contradiction.

Actually, $s^{\prime}=\mu\left(  s\right)  ^{-1}\left[  s\right]  $. Indeed,
$\mu\left(  s\right)  ^{-1}\left[  s\right]  $ is a Borel function from
$L^{2}\left(  X,\mu\right)  $ and
\[
\left\langle h,\left(  \mu\left(  s\right)  ^{-1}\left[  s\right]  \right)
\mu\right\rangle =\mu\left(  s\right)  ^{-1}\int h\left[  s\right]  d\mu
=\mu\left(  s\right)  ^{-1}\int h\left(  s\right)  \left[  s\right]
d\mu=h\left(  s\right)  =\left\langle h,\delta_{s}\right\rangle
\]
for all $h\in C\left(  X\right)  $, which means that $s^{\prime}=\mu\left(
s\right)  ^{-1}\left[  s\right]  $.
\end{proof}

\begin{remark}
Notice that $s^{\prime}=\dfrac{d\delta_{s}}{d\mu}$ is the Radon-Nikodym
derivative of $\delta_{s}$ with respect to $\mu$.
\end{remark}

Now assume that $\mu\sim\mu^{\prime}$ in $\mathcal{P}\left(  X\right)  $, that
is, $I_{\mu}\left(  X\right)  =I_{\mu^{\prime}}\left(  X\right)  $ for the
related bands. By Lebesgue-Nikodym Theorem, $\mu^{\prime}=k\mu$ for some $k\in
L^{1}\left(  X,\mu\right)  $ such that $k\left(  t\right)  >0$ for $\mu
$-almost all $t\in X$ and $\int k\left(  t\right)  d\mu=1$. In this case,
$k^{-1}\in L^{1}\left(  X,\mu^{\prime}\right)  $ or $k^{-1/2}\in L^{2}\left(
X,\mu^{\prime}\right)  $. Moreover, $L^{2}\left(  X,\mu\right)  $ is
identified with $L^{2}\left(  X,\mu^{\prime}\right)  $ along with the unitary
$\ast$-map $U:L^{2}\left(  X,\mu\right)  \rightarrow L^{2}\left(
X,\mu^{\prime}\right)  $, $U\left(  \eta\right)  =\eta/\sqrt{k}$. Namely,%
\[
\left(  U\eta_{1},U\eta_{2}\right)  ^{\prime}=\int\eta_{1}\left(  t\right)
\eta_{2}^{\ast}\left(  t\right)  k\left(  t\right)  ^{-1}d\mu^{\prime}%
=\int\eta_{1}\left(  t\right)  \eta_{2}^{\ast}\left(  t\right)  d\mu=\left(
\eta_{1},\eta_{2}\right)
\]
for all $\eta_{i}\in L^{2}\left(  X,\mu\right)  $, $i=1,2$. Note that
$u^{\prime}=u/\sqrt{k}$ is a unit vector in $L^{2}\left(  X,\mu^{\prime
}\right)  $, and we have the related unital cone $L^{2}\left(  X,\mu^{\prime
}\right)  _{+}$ (see Subsection \ref{subsecL1XM}). If $\eta\in L^{2}\left(
X,\mu\right)  _{+}$ then $U\left(  \eta\right)  \in L^{2}\left(  X,\mu
^{\prime}\right)  _{h}$ and
\begin{align*}
\left\Vert U\left(  \eta\right)  \right\Vert _{2}^{\prime}  &  =\left\Vert
\eta\right\Vert _{2}\leq\sqrt{2}\left(  \eta,u\right)  =\sqrt{2}\int%
\eta\left(  t\right)  d\mu=\sqrt{2}\int\left(  \eta/\sqrt{k}\right)  \left(
t\right)  \left(  1/\sqrt{k}\right)  \left(  t\right)  d\mu^{\prime}\\
&  =\sqrt{2}\left(  U\left(  \eta\right)  ,u^{\prime}\right)  ^{\prime},
\end{align*}
which means that $U\left(  \eta\right)  \in L^{2}\left(  X,\mu^{\prime
}\right)  _{+}$. Thus $UL^{2}\left(  X,\mu\right)  _{+}=L^{2}\left(
X,\mu^{\prime}\right)  _{+}$ or $U$ is an order isomorphism of the related
unital Hilbert $\ast$-spaces. In this case, $U\iota:C\left(  X\right)
\rightarrow L^{2}\left(  X,\mu^{\prime}\right)  $, $\left(  U\iota\right)
\left(  1\right)  =1/\sqrt{k}$ is not the canonical mapping that corresponds
to $\mu^{\prime}$.

\subsection{The factorization of Pietsch\label{subsecPF}}

Let $V$ be a Hausdorff, polynormed (or locally convex) space. A family
$\left(  v_{i}\right)  _{i\in I}$ in $V$ is said to be an absolutely summable
if $\sum_{i\in I}\left\Vert v_{i}\right\Vert <\infty$ for every continuous
seminorm $\left\Vert \cdot\right\Vert $ on $V$. A continuous mapping
$T:V\rightarrow W$ of the polynormed spaces is called an absolutely summable
if $\left(  Tv_{i}\right)  _{i\in I}$ is absolutely summable in $W$ for every
summable family $\left(  v_{i}\right)  _{i\in I}$ in $V$, that is, $T$
transforms summable families from $V$ to absolutely summable ones in $W$. A
linear mapping $T:V\rightarrow W$ between normed spaces $V$ and $W$ is
absolutely summable iff there exists a positive $\rho$ such that
\[
\sum_{\mathfrak{n}}\left\Vert Tv_{n}\right\Vert \leq\rho\sup\left\{
\sum_{\mathfrak{n}}\left\vert \left\langle v_{n},a\right\rangle \right\vert
:a\in\operatorname{ball}V^{\ast}\right\}
\]
holds for all finite families $\left(  v_{n}\right)  _{n\in\mathfrak{n}}$ in
$V$ \cite[Proposition 2.2.1]{AlP}. Put $\pi\left(  T\right)  =\inf\left\{
\rho\right\}  $ to be a norm in the space $\mathcal{A}\left(  V,W\right)  $ of
all absolutely summable maps between $V$ and $W$. If $W$ is complete then
$\mathcal{A}\left(  V,W\right)  $ equipped with the $\pi$-norm is a Banach space.

Now let $T\in\mathcal{B}\left(  V,W\right)  $ (the space of all bounded linear
operators from $V$ to $W$) and let $X\subseteq\operatorname{ball}V^{\ast}$ be
an essential subset in the sense of $\left\Vert \zeta\right\Vert
=\sup\left\vert \left\langle \zeta,X\right\rangle \right\vert $ for all
$\zeta\in V$, that is, the Kadison representation $V\rightarrow C\left(
X\right)  $, $\zeta\mapsto\left\langle \zeta,\cdot\right\rangle $ is an
isometry onto its image. The known result of A. Pietsch \cite[Theorem
2.3.3]{AlP} asserts that $T\in\mathcal{A}\left(  V,W\right)  $ iff there
exists $\mu\in\mathcal{M}\left(  X\right)  _{+}$ such that $\left\Vert
T\zeta\right\Vert \leq\int_{X}\left\vert \left\langle \zeta,t\right\rangle
\right\vert d\mu\left(  t\right)  $ for all $\zeta\in V$. In this case,
$\pi\left(  T\right)  =\min\left\{  \mu\left(  X\right)  \right\}  $ over all
$\mu\in\mathcal{M}\left(  X\right)  _{+}$ with the just indicated property. In
particular, $T\in\mathcal{A}\left(  C\left(  X\right)  ,W\right)  $ iff
$\left\Vert Tv\right\Vert \leq\int_{X}\left\vert v\left(  t\right)
\right\vert d\mu\left(  t\right)  $, $v\in C\left(  X\right)  $ for a certain
$\mu\in\mathcal{M}\left(  X\right)  _{+}$. For the Hilbert spaces $H$ and $K$
we have $\mathcal{A}\left(  H,K\right)  =\mathcal{B}^{2}\left(  H,K\right)  $
and $\left\Vert T\right\Vert _{2}\leq\pi\left(  T\right)  \leq\sqrt
{3}\left\Vert T\right\Vert _{2}$.

\begin{remark}
\label{remIT11}If $T\in\mathcal{B}\left(  H,C\left(  X\right)  \right)  $ then
$\iota T\in\mathcal{B}^{2}\left(  H,L^{2}\left(  X,\mu\right)  \right)  $ for
every $\mu\in\mathcal{M}\left(  X\right)  _{+}$, where $\iota:C\left(
X\right)  \rightarrow L^{2}\left(  X,\mu\right)  $ is the canonical map.
Indeed, if $F$ is a Hilbert basis for $H$, then we have%
\[
\sum_{f\in F}\left\vert \left(  Tf\right)  \left(  t\right)  \right\vert
^{2}=\sum_{f\in F}\left\vert \left\langle Tf,\delta_{t}\right\rangle
\right\vert ^{2}=\sum_{f\in F}\left\vert \left\langle f,T^{\ast}\delta
_{t}\right\rangle \right\vert ^{2}\leq\left\Vert T^{\ast}\delta_{t}\right\Vert
^{2}\leq\left\Vert T^{\ast}\right\Vert ^{2}=\left\Vert T\right\Vert ^{2}%
\]
for all $t\in X$. It follows that $\left\Vert \iota T\right\Vert _{2}^{2}%
=\sum_{f}\left\Vert \left(  \iota T\right)  f\right\Vert _{2}^{2}=\sum_{f}%
\int\left\vert \left(  Tf\right)  \left(  t\right)  \right\vert ^{2}d\mu
\leq\left\Vert T\right\Vert ^{2}\int1<\infty$.
\end{remark}

In the case of a Radon measure $\mu$ on an essential subset $X\subseteq
\operatorname{ball}V^{\ast}$, we have also the Kadison $L^{2}$-representation
\[
\kappa:V\longrightarrow L^{2}\left(  X,\mu\right)  ,\quad\kappa\left(
\zeta\right)  =\left\langle \zeta,\cdot\right\rangle ,\quad\left\Vert
\kappa\left(  \zeta\right)  \right\Vert _{2}^{2}=\int\left\vert \left\langle
\zeta,t\right\rangle \right\vert ^{2}d\mu\left(  t\right)  \leq\left\Vert
\zeta\right\Vert ^{2}\mu\left(  X\right)  ,
\]
which is a contraction whenever $\mu\in\mathcal{P}\left(  X\right)  $. Notice
that $\kappa$ is composed by the Kadison representation of $V$ in $C\left(
X\right)  $, and the canonical representation $\iota:C\left(  X\right)
\rightarrow L^{2}\left(  X,\mu\right)  $ of $\mu$. Using Remark \ref{remIT11},
we conclude that $\kappa\in\mathcal{B}^{2}\left(  H,L^{2}\left(  X,\mu\right)
\right)  $ with $\left\Vert \kappa\right\Vert _{2}\leq\left\Vert
\kappa\right\Vert $ whenever $V=H$ is a Hilbert space with an an essential
subset $X\subseteq\operatorname{ball}\overline{H}$ and $\mu\in\mathcal{P}%
\left(  X\right)  $, where $\overline{H}$ is the conjugate Hilbert space to
$H$. Moreover, if $S\in\mathcal{B}^{2}\left(  L^{2}\left(  X,\mu\right)
,K\right)  $ for another Hilbert space $K$ and $\mu\in\mathcal{P}\left(
X\right)  $, then $S\kappa\in\mathcal{B}^{1}\left(  H,K\right)  $ with
$\left\Vert S\kappa\right\Vert _{1}\leq\left\Vert S\right\Vert _{2}$ (see
\cite[3.3.3 Proposition 2]{AlP}).

The following Pietsch factorization theorem \cite[3.3.4]{AlP} characterizes
the absolutely summable maps between normed spaces.

\begin{proposition}
\label{propAlP2}Let $V$ be a normed spaces, $W$ a Banach space, $T\in
\mathcal{A}\left(  V,W\right)  $ and let $X\subseteq\operatorname{ball}%
V^{\ast}$ be an essential subset. There exists $\mu\in\mathcal{P}\left(
X\right)  $ such that $T=S\kappa$, that is, the following diagram
\[%
\begin{array}
[c]{c}%
\\
\\
V
\end{array}%
\begin{array}
[c]{ccc}
& L^{2}\left(  X,\mu\right)  & \\
^{\kappa}\nearrow &  & \searrow^{S}\\
& \overset{T}{\longrightarrow} &
\end{array}%
\begin{array}
[c]{c}%
\\
\\
W
\end{array}
\]
commutes with $\left\Vert S\right\Vert \leq\pi\left(  T\right)  $.
\end{proposition}

The operator $S$ can be chosen to be minimal, in the sense of $S=SP$, where
$P$ is the projection onto the closure $\kappa\left(  V\right)  ^{-}$ of the
subspace $\kappa\left(  V\right)  $. In the case of $T\in\mathcal{B}\left(
H,K\right)  $ for the Hilbert spaces $H$ and $K$, we obtain that
$T\in\mathcal{B}^{2}\left(  H,K\right)  $ iff $T=S\kappa$ for some $\mu
\in\mathcal{P}\left(  X\right)  $ thanks to Proposition \ref{propAlP2} and
Remark \ref{remIT11}, where $X\subseteq\operatorname{ball}\overline{H}$ is an
essential subset. Moreover, $T\in\mathcal{B}^{1}\left(  H,K\right)  $ iff
$S\in\mathcal{B}^{2}\left(  L^{2}\left(  X,\mu\right)  ,K\right)  $ and
$\kappa\in\mathcal{B}^{2}\left(  H,L^{2}\left(  X,\mu\right)  \right)  $.

The statement of Proposition \ref{propAlP2} is known as the factorization of
A. Pietsch. Based on Proposition \ref{propAlP2}, one can prove that a
superposition of two absolutely summable maps turns out to be a nuclear
operator (see \cite[3.3.5]{AlP}).

\subsection{The state space of $L^{2}\left(  X,\mu\right)  _{+}$%
\label{subsecSSL}}

As above in Section \ref{secAPPX}, let $\left(  H,e\right)  $ be a unital,
Hilbert $\ast$-space with its state space $X=S\left(  \mathfrak{c}\right)  $,
and fix $\mu\in\mathcal{P}\left(  X\right)  $. The description of the state
space of the cone $L^{2}\left(  X,\mu\right)  _{+}$ in terms of the measured
state space $\widetilde{X}$ considered above in Subsection \ref{subsecHCS} is
provided in the following assertion. Recall that $\widetilde{X}=\left(
\kappa^{\ast}\right)  ^{-1}\left(  X\right)  $ for the dual mapping
$\kappa^{\ast}:\mathcal{M}\left(  X\right)  \rightarrow\overline{H}$.

\begin{theorem}
\label{thUTM1}If $\mu\in\mathcal{U}\left(  X\right)  $ then
\[
S\left(  L^{2}\left(  X,\mu\right)  _{+}\right)  =\widetilde{X}\cap\sqrt
{2}\operatorname{ball}\overline{L^{2}\left(  X,\mu\right)  }_{h}.
\]
In particular, $\kappa^{\ast}\left(  \overline{L^{2}\left(  X,\mu\right)
}_{+}\right)  \subseteq\overline{\mathfrak{c}}$, which means that
$\kappa^{\ast}:\overline{L^{2}\left(  X,\mu\right)  }\rightarrow\overline{H}$
is a unital, positive mapping.
\end{theorem}

\begin{proof}
By Lemma \ref{lemUTM2}, the Kadison $L^{2}$-representation $\kappa
:H\rightarrow L^{2}\left(  X,\mu\right)  $ of $\mu$ is a unital, positive
mapping. This fact in turn implies that $\kappa^{\ast}\left(  S\left(
L^{2}\left(  X,\mu\right)  _{+}\right)  \right)  \subseteq X$. Let us show the
details of that inclusion. Take a state $\overline{\eta}=\overline{\eta_{0}%
}+\overline{u}\in S\left(  L^{2}\left(  X,\mu\right)  _{+}\right)  $ of the
unital cone $L^{2}\left(  X,\mu\right)  _{+}$, where $\eta_{0}\in
\operatorname{ball}$ $L^{2}\left(  X,\mu\right)  _{h}^{u}$. Notice that
$\left\Vert \eta\right\Vert _{2}=\left(  \left\Vert \eta_{0}\right\Vert
_{2}^{2}+\left\Vert u\right\Vert _{2}^{2}\right)  ^{1/2}\leq\sqrt{2}$.
Further, $\kappa^{\ast}\left(  \overline{\eta}\right)  =\kappa^{\ast}\left(
\eta^{\ast}\mu\right)  =\kappa^{\ast}\left(  \eta\mu\right)  =\left(  \left(
\eta_{0}+u\right)  \mu\right)  |H$, which means that
\[
\left\langle \zeta,\kappa^{\ast}\left(  \overline{\eta}\right)  \right\rangle
=\left\langle \zeta\left(  \cdot\right)  ,\left(  \eta_{0}+u\right)
\mu\right\rangle =\left\langle \zeta\left(  \cdot\right)  ,\eta_{0}%
\mu\right\rangle +\left\langle \zeta\left(  \cdot\right)  ,\mu\right\rangle
=\left\langle \zeta\left(  \cdot\right)  ,\eta_{0}\mu\right\rangle +\left(
\zeta,e\right)
\]
for all $\zeta\in H$. But $\eta_{0}\mu|H$ is a hermitian linear functional on
$H$ such that
\[
\left\Vert \eta_{0}\mu|H\right\Vert \leq\left\Vert \eta_{0}\mu\right\Vert
=\left\Vert \eta_{0}\right\Vert _{1}=\int\left\vert \eta_{0}\right\vert
d\mu\leq\left(  \int d\mu\right)  ^{1/2}\left\Vert \eta_{0}\right\Vert
_{2}\leq1.
\]
It follows that the functional $\eta_{0}\mu|H$ is given by a hermitian vector
$s_{0}\in H_{h}$ such that $\left\langle \zeta\left(  \cdot\right)  ,\eta
_{0}\mu\right\rangle =\left(  \zeta,s_{0}\right)  $, and we put $s_{\eta
}=\overline{s_{0}}+\overline{e}$. But $\left(  e,s_{0}\right)  =\left\langle
e\left(  \cdot\right)  ,\eta_{0}\mu\right\rangle =\int\eta_{0}d\mu=\left(
u,\eta_{0}\right)  =0$, that is, $s_{0}\in\operatorname{ball}H_{h}^{e}$.
Consequently, $s_{\eta}\in X$ and $\left\langle \zeta,\kappa^{\ast}\left(
\eta\right)  \right\rangle =\left\langle \zeta,s_{\eta}\right\rangle $ for all
$\zeta\in H$, which means that $s_{\eta}=\kappa^{\ast}\left(  \overline{\eta
}\right)  \in X$. In particular,
\[
S\left(  L^{2}\left(  X,\mu\right)  _{+}\right)  \subseteq\left(  \kappa
^{\ast}\right)  ^{-1}\left(  X\right)  \cap\sqrt{2}\operatorname{ball}%
\overline{L^{2}\left(  X,\mu\right)  }_{h}=\widetilde{X}\cap\sqrt
{2}\operatorname{ball}\overline{L^{2}\left(  X,\mu\right)  }_{h}.
\]

Conversely, suppose $\kappa^{\ast}\left(  \overline{\eta}\right)  =s\in X$ for
some $\eta\in L^{2}\left(  X,\mu\right)  _{h}$ with $\left\Vert \eta
\right\Vert _{2}\leq\sqrt{2}$. Prove that $\overline{\eta}\in S\left(
L^{2}\left(  X,\mu\right)  _{+}\right)  $. Taking into account that
$\ker\left(  \kappa^{\ast}\right)  =\kappa\left(  H\right)  ^{\perp}$, we can
also assume that $\eta\in\kappa\left(  H\right)  _{h}^{-}$ or $\eta\in\left(
\operatorname{im}P\right)  _{h}$. Then $\eta=\lim_{n}\kappa\left(  \zeta
_{0,n}\right)  +r_{n}u$ for some $\zeta_{0,n}\in H_{h}^{e}$ and $r_{n}%
\in\mathbb{R}$. By Proposition \ref{lemUTM11}, we have $\left\{  \kappa\left(
\zeta_{0,n}\right)  \right\}  \subseteq\kappa\left(  H_{h}^{e}\right)
\subseteq\operatorname{im}\left(  P\right)  _{h}^{u}$ (recall that $\mu$ is
unital), and
\begin{align*}
\lim_{n}r_{n}  &  =\lim_{n}\left(  \kappa\left(  \zeta_{0,n}\right)
+r_{n}u,u\right)  =\left(  \eta,u\right)  =\int\eta d\mu=\left\langle e\left(
\cdot\right)  ,\eta\mu\right\rangle \\
&  =\left\langle \kappa\left(  e\right)  ,\eta\mu\right\rangle =\left\langle
e,\kappa^{\ast}\left(  \eta\mu\right)  \right\rangle =\left\langle
e,\kappa^{\ast}\left(  \overline{\eta}\right)  \right\rangle =\left\langle
e,s\right\rangle =\left(  e,s\right)  =1.
\end{align*}
It follows that $\eta=\eta_{0}+u$ with $\eta_{0}=\lim_{n}\kappa\left(
\zeta_{0,n}\right)  \in\kappa\left(  H_{h}^{e}\right)  ^{-}=\operatorname{im}%
\left(  P\right)  _{h}^{u}$ (see Proposition \ref{lemUTM11}), and $\left\Vert
\eta_{0}\right\Vert _{2}^{2}+1=\left\Vert \eta\right\Vert _{2}^{2}\leq2$,
which means that $\eta_{0}\in\operatorname{ball}$ $L^{2}\left(  X,\mu\right)
_{h}^{u}$. Whence $\overline{\eta}=\overline{\eta_{0}}+\overline{u}\in
S\left(  L^{2}\left(  X,\mu\right)  _{+}\right)  $ and $s=s_{\eta}$. Hence
$S\left(  L^{2}\left(  X,\mu\right)  _{+}\right)  =\widetilde{X}\cap\sqrt
{2}\operatorname{ball}\overline{L^{2}\left(  X,\mu\right)  }_{h}$.

Finally, prove that $\kappa^{\ast}:\overline{L^{2}\left(  X,\mu\right)
}\rightarrow\overline{H}$ is positive either. Since $\kappa^{\ast}$ is unital
and $S\left(  L^{2}\left(  X,\mu\right)  _{+}\right)  \subseteq\widetilde{X}%
=\left(  \kappa^{\ast}\right)  ^{-1}\left(  X\right)  $, it follows (see
Subsection \ref{subsecUc}) that
\[
\kappa^{\ast}\left(  \overline{L^{2}\left(  X,\mu\right)  }_{+}\right)
=\kappa^{\ast}\left(  \mathbb{R}_{+}S\left(  L^{2}\left(  X,\mu\right)
_{+}\right)  \right)  \subseteq\mathbb{R}_{+}\kappa^{\ast}\left(  S\left(
L^{2}\left(  X,\mu\right)  _{+}\right)  \right)  \subseteq\mathbb{R}%
_{+}X=\overline{\mathfrak{c}}\text{,}%
\]
that is, $\kappa^{\ast}\left(  \overline{L^{2}\left(  X,\mu\right)  }%
_{+}\right)  \subseteq\overline{\mathfrak{c}}$. It means that $\kappa^{\ast}$
is positive.
\end{proof}

\begin{remark}
\label{remUTM1}As follows from the proof of Theorem \ref{thUTM1}, if
$\kappa^{\ast}\left(  \overline{\eta}\right)  =s\in X$ for some $\eta\in
L^{2}\left(  X,\mu\right)  _{h}$, then $\eta=\eta_{0}+u$ with $\eta_{0}%
\in\operatorname{im}\left(  P\right)  _{h}^{u}$. In particular, $\kappa^{\ast
}\left(  \eta_{0}\right)  =\overline{s_{0}}$ for $s=\overline{s_{0}}%
+\overline{e}$ with $s_{0}\in\operatorname{ball}H_{h}^{e}$.
\end{remark}

Recall that a point $s\in X$ is called a $\mu$-mass if $\mu\left(  s\right)
>0$ (see Subsection \ref{subsecARM}).

\begin{corollary}
\label{corUTM1}Let $\mu\in\mathcal{U}\left(  X\right)  $ and let $s$ be a
$\mu$-mass in $X$ with $\mu\left(  s\right)  \geq1/2$. Then $s$ is given by a
certain state $\overline{\eta}$ of $L^{2}\left(  X,\mu\right)  _{+}$, that is,
$s=\kappa^{\ast}\left(  \overline{\eta}\right)  $ for $\overline{\eta}\in
S\left(  L^{2}\left(  X,\mu\right)  _{+}\right)  $.
\end{corollary}

\begin{proof}
By Lemma \ref{lematom1}, $\delta_{s}=s^{\prime}\mu$ for the Radon-Nikodym
derivative $s^{\prime}=\mu\left(  s\right)  ^{-1}\left[  s\right]  \in
L^{2}\left(  X,\mu\right)  _{h}$ of $\delta_{s}$. Actually, $s^{\prime}\in
L^{2}\left(  X,\mu\right)  _{+}$ by Proposition \ref{propL2P}. Further, we
have $\kappa^{\ast}\left(  s^{\prime}\mu\right)  =\kappa^{\ast}\left(
\delta_{s}\right)  =s$ (see (\ref{Atom11})), which means that $s^{\prime}%
\mu\in\widetilde{X}$. But $\left\Vert s^{\prime}\right\Vert _{2}=\mu\left(
s\right)  ^{-1/2}\leq\sqrt{2}$, that is, $s^{\prime}\mu\in\widetilde{X}%
\cap\sqrt{2}\operatorname{ball}L^{2}\left(  X,\mu\right)  _{h}$. By Theorem
\ref{thUTM1}, we conclude that $s^{\prime}\mu\in S\left(  L^{2}\left(
X,\mu\right)  _{+}\right)  $, and the result follows.
\end{proof}

In the case of any $\mu$-mass $s$ in $X$ with $s=\overline{s_{0}}+\overline
{e}$, we have $s^{\prime}=\mu\left(  s\right)  ^{-1}\left[  s\right]  \in
L^{2}\left(  X,\mu\right)  _{h}$, $\left(  s^{\prime},u\right)  =\int
s^{\prime}d\mu=1$, and $s^{\prime}=Ps^{\prime}+\left(  1-P\right)  s^{\prime
}=s_{0}^{\prime}+u+\left(  1-P\right)  s^{\prime}$ with $s_{0}^{\prime}%
\in\operatorname{im}\left(  P\right)  _{h}^{u}$. It follows that%
\begin{equation}
s=\kappa^{\ast}\left(  s^{\prime}\mu\right)  =\kappa^{\ast}\left(  s^{\prime
}\right)  =\kappa^{\ast}\left(  s_{0}^{\prime}\right)  +\kappa^{\ast}\left(
u\right)  =\kappa^{\ast}\left(  s_{0}^{\prime}\right)  +\overline{e}
\label{SS}%
\end{equation}
(see Remark \ref{remUTM1}), which in turn implies that $\kappa^{\ast}\left(
s_{0}^{\prime}\right)  =\overline{s_{0}}\in\operatorname{ball}\overline{H}%
_{h}^{e}$.

\begin{corollary}
\label{corUTM21}Let $\mu\in\mathcal{U}\left(  X\right)  $ and let
$s=\overline{s_{0}}+\overline{e}$ be a $\mu$-mass in $X$. Then
\[
\mu\left(  s\right)  ^{1/2}\left\Vert s_{0}\right\Vert ^{2}\leq\left\Vert
s_{0}\left(  \cdot\right)  \right\Vert _{2}\leq\left\Vert s_{0}\right\Vert
\leq\left\Vert s_{0}^{\prime}\right\Vert _{2}\leq\left(  \mu\left(  s\right)
^{-1}-1\right)  ^{1/2}.
\]
In particular, $\mu\left(  s\right)  \leq\left(  1+\left\Vert s_{0}\right\Vert
^{2}\right)  ^{-1}$, and $\mu\left(  s\right)  \leq1/2$ whenever $\left\Vert
s_{0}\right\Vert =1$.
\end{corollary}

\begin{proof}
As in the proof of Corollary \ref{corUTM1} (see also (\ref{SS})), we have
\[
\mu\left(  s\right)  ^{-1}=\left\Vert s^{\prime}\right\Vert _{2}%
^{2}=\left\Vert s_{0}^{\prime}\right\Vert _{2}^{2}+1+\left\Vert \left(
1-P\right)  s^{\prime}\right\Vert _{2}^{2}\geq\left\Vert s_{0}^{\prime
}\right\Vert _{2}^{2}+1,
\]
that is, $\left\Vert s_{0}^{\prime}\right\Vert _{2}\leq\left(  \mu\left(
s\right)  ^{-1}-1\right)  ^{1/2}$. But $s_{0}^{\prime}\in\operatorname{im}%
\left(  P\right)  _{h}^{u}$, $\overline{s_{0}}=\kappa^{\ast}\left(
\overline{s_{0}^{\prime}}\right)  \in\overline{H}_{h}^{e}$ (see (\ref{SS})),
and $\kappa\left(  \operatorname{ball}H_{h}^{e}\right)  \subseteq
\operatorname{ball}\operatorname{im}\left(  P\right)  _{h}^{u}$ thanks to
Proposition \ref{lemUTM11}. It follows that
\[
\left\Vert s_{0}\right\Vert =\sup\left\vert \left\langle \operatorname{ball}%
H_{h}^{e},\kappa^{\ast}\left(  \overline{s_{0}^{\prime}}\right)  \right\rangle
\right\vert =\sup\left\vert \left\langle \kappa\left(  \operatorname{ball}%
H_{h}^{e}\right)  ,s_{0}^{\prime}\right\rangle \right\vert \leq\sup\left\vert
\left(  \operatorname{ball}\operatorname{im}\left(  P\right)  _{h}^{u}%
,s_{0}^{\prime}\right)  \right\vert =\left\Vert s_{0}^{\prime}\right\Vert
_{2},
\]
that is, $\left\Vert s_{0}\right\Vert \leq\left\Vert s_{0}^{\prime}\right\Vert
_{2}$. Using again Proposition \ref{lemUTM11}, we deduce that
\[
\mu\left(  s\right)  ^{1/2}\left\Vert s_{0}\right\Vert ^{2}=\left(  \mu\left(
s\right)  \left(  s_{0},s_{0}\right)  ^{2}\right)  ^{1/2}\leq\left(
\int\left\vert \left(  s_{0},t\right)  \right\vert ^{2}d\mu\right)
^{1/2}=\left\Vert s_{0}\left(  \cdot\right)  \right\Vert _{2}\leq\left\Vert
s_{0}\right\Vert .
\]
Hence $\mu\left(  s\right)  ^{1/2}\left\Vert s_{0}\right\Vert ^{2}%
\leq\left\Vert s_{0}\left(  \cdot\right)  \right\Vert _{2}\leq\left\Vert
s_{0}\right\Vert \leq\left\Vert s_{0}^{\prime}\right\Vert _{2}\leq\left(
\mu\left(  s\right)  ^{-1}-1\right)  ^{1/2}$. In particular, $\left\Vert
s_{0}\right\Vert ^{2}+1\leq\mu\left(  s\right)  ^{-1}$ or $\mu\left(
s\right)  \leq\left(  1+\left\Vert s_{0}\right\Vert ^{2}\right)  ^{-1}$.
\end{proof}

Thus, the $\mu$-mass points $s\in X$ with $\mu\left(  s\right)  \geq1/2$ are
located close to the center $\overline{e}$ of $X$.

\begin{corollary}
\label{corUTM2}For every $\lambda\in\widetilde{X}$ there corresponds $\mu
\in\mathcal{U}\left(  X\right)  $ such that $\lambda\in\widetilde{X}\cap
\sqrt{2}\operatorname{ball}L^{2}\left(  X,\mu\right)  _{h}$ modulo $H^{\perp}$.
\end{corollary}

\begin{proof}
The assertion is trivial for $\dim\left(  H\right)  \leq1$. Suppose that
$\dim\left(  H\right)  \geq2$. Take $\lambda\in\widetilde{X}$ with
$s=\kappa^{\ast}\left(  \lambda\right)  \in X$. Notice that $s=\overline
{s_{0}}+\overline{e}$ for $\overline{s_{0}}\in\operatorname{ball}\overline
{H}_{h}^{e}$. Consider the involution map over $X$ (see Subsection
\ref{subsecUc}), and take $s_{\ast}=-\overline{s_{0}}+\overline{e}$ to be
another point of $X$ symmetric to $s$. Then $\mu=2^{-1}\delta_{s}+2^{-1}%
\delta_{s_{\ast}}$ is a unital measure on $X$ (see Example \ref{exmpUM32}),
that is, $\mu\in\mathcal{U}\left(  X\right)  $ with $\mu\left(  s\right)
=1/2$. By Corollary \ref{corUTM1}, we have $s=\kappa^{\ast}\left(
\overline{\eta}\right)  $ for a certain $\overline{\eta}\in S\left(
L^{2}\left(  X,\mu\right)  _{+}\right)  $. Then $\eta\mu\in\widetilde{X}%
\cap\sqrt{2}\operatorname{ball}\overline{L^{2}\left(  X,\mu\right)  }_{h}$
thanks to Theorem \ref{thUTM1}, and $\kappa^{\ast}\left(  \eta\mu\right)  =s$.
Whence $\kappa^{\ast}\left(  \lambda-\eta\mu\right)  =0$ or $\lambda-\eta
\mu\in H^{\perp}$.
\end{proof}

\subsection{The mass functions on the state space}

As above for every $s\in X$ we use the notation $s=\overline{s_{0}}%
+\overline{e}$ with $\overline{s_{0}}\in\operatorname{ball}\overline{H}%
_{h}^{e}$. Let $S\subseteq X$ be a subset. By \textit{a} \textit{probabilistic
mass on }$S$ we mean a summable function $m:S\rightarrow\mathbb{R}_{+}$ such
that
\[
\sum_{s\in S}m\left(  s\right)  \leq1\quad\text{and\quad}\left\Vert \sum_{s\in
S}m\left(  s\right)  s_{0}\right\Vert \leq1-\sum_{s\in S}m\left(  s\right)  .
\]
In this case, $S$ is called \textit{a concentration set} \textit{of a mass
}$m$. Note that the series $\sum_{s\in S}m\left(  s\right)  s_{0}$ in $H$
converges absolutely, for $\sum_{s\in S}\left\Vert m\left(  s\right)
s_{0}\right\Vert \leq\sum_{s\in S}m\left(  s\right)  \leq1$. The function
$m=0$ is a mass on each subset $S$ automatically. Basically, we deal with a
nontrivial mass $m$ on $S$, in this case, we say that $m$ is \textit{a
positive mass on }$S$.

\begin{proposition}
\label{lemConcM1}A subset $S\subseteq X$ is a concentration set of a positive
mass $m$ if and only if there is $\mu\in\mathcal{U}\left(  X\right)  $ such
that $\mu:S\rightarrow\mathbb{R}_{+}$, $s\mapsto\mu\left(  s\right)  $ is a
nonzero function. In this case, $\mu$ itself defines a mass on $S$ such that
$\mu\geq m$.
\end{proposition}

\begin{proof}
First assume $\mu\in\mathcal{U}\left(  X\right)  $ such that $\mu
:S\rightarrow\mathbb{R}_{+}$, $s\mapsto\mu\left(  s\right)  $ is a nontrivial
function. Since $\mu\in\mathcal{P}\left(  X\right)  $, it follows that
$\sum_{s\in S}\mu\left(  s\right)  =\sup\left\{  \mu\left(  F\right)
:F\subseteq S\right\}  \leq\mu\left(  X\right)  =1$, where $F$ is running over
all finite subsets of $S$. Moreover, $\left\{  \mu\left(  s\right)  \delta
_{s}:s\in S\right\}  $ is a summable family in $\mathcal{M}\left(  X\right)
$, and $\mu=\sum_{s\in S}\mu\left(  s\right)  \delta_{s}+\nu$ for some $\nu
\in\mathcal{M}\left(  X\right)  _{+}$ \cite[Ch. 5, 5.10, Proposition
15]{BourInt}. Notice that (see Definition \ref{defKad1})
\begin{align*}
\left(  \zeta,e\right)   &  =\left\langle \zeta,\overline{e}\right\rangle
=\left\langle \zeta\left(  \cdot\right)  ,\mu\right\rangle =\left\langle
\zeta\left(  \cdot\right)  ,\sum_{s\in S}\mu\left(  s\right)  \delta
_{s}\right\rangle +\left\langle \zeta\left(  \cdot\right)  ,\nu\right\rangle
=\sum_{s\in S}\mu\left(  s\right)  \zeta\left(  s\right)  +\left\langle
\zeta\left(  \cdot\right)  ,\nu\right\rangle \\
&  =\sum_{s\in S}\mu\left(  s\right)  \left(  \zeta,s_{0}\right)  +\sum_{s\in
S}\mu\left(  s\right)  \left(  \zeta,e\right)  +\left\langle \zeta\left(
\cdot\right)  ,\nu\right\rangle
\end{align*}
holds for all $\zeta\in H$. Put
\[
\eta=-\sum_{s\in S}\mu\left(  s\right)  s_{0}+\left(  1-\sum_{s\in S}%
\mu\left(  s\right)  \right)  e
\]
to be a vector from $H_{h}$. Then
\[
\left\langle \zeta,\overline{\eta}\right\rangle =\left(  \zeta,\eta\right)
=-\sum_{s\in S}\mu\left(  s\right)  \left(  \zeta,s_{0}\right)  +\left(
\zeta,e\right)  -\sum_{s\in S}\mu\left(  s\right)  \left(  \zeta,e\right)
=\left\langle \zeta\left(  \cdot\right)  ,\nu\right\rangle
\]
for all $\zeta\in H$. It follows that $\kappa^{\ast}\left(  \nu\right)
=\overline{\eta}$. But $\nu\geq0$, and $\kappa^{\ast}:\mathcal{M}\left(
X\right)  \rightarrow\overline{H}$ is positive by Corollary \ref{corKad1}.
Therefore $\overline{\eta}\in\overline{\mathfrak{c}}$ or $\eta\in\mathfrak{c}%
$. Since $-\sum_{s\in S}\mu\left(  s\right)  s_{0}\in H_{h}^{e}$, we deduce
that $\left\Vert \sum_{s\in S}\mu\left(  s\right)  s_{0}\right\Vert \leq
1-\sum_{s\in S}\mu\left(  s\right)  $. It means that $\mu$ is a
probabilistic\textit{ }mass on $S$, that is, $m=\mu$.

Conversely, suppose that $m$ is a positive mass on $S$. As above, we put%
\[
\eta=-\sum_{s\in S}m\left(  s\right)  s_{0}+\left(  1-\sum_{s\in S}m\left(
s\right)  \right)  e.
\]
By its very definition of the cone $\mathfrak{c}$, we have $\eta
\in\mathfrak{c}$. In particular, $\overline{\eta}$ defines a positive
functional on $H$. But $H$ is identified with a function system on $X$ through
the Kadison $\ast$-representation $H\hookrightarrow C\left(  X\right)  $, and
$\overline{\eta}$ is a completely positive functional on the commutative
operator system $H$ \cite[5.1.3]{ER}. By Arveson-Hanh-Banach Theorem
\cite[5.1.7]{ER}, $\overline{\eta}$ admits a completely positive extension
$\nu:C\left(  X\right)  \rightarrow\mathbb{C}$, which defines a positive
measure on $X$. Optionally, one can use Krein-Rutman Theorem (see
\cite[5.5.4]{Sh}) to have a positive extension $\nu$ of $\overline{\eta}$. Put
$\mu=\sum_{s\in S}m\left(  s\right)  \delta_{s}+\nu\in\mathcal{M}\left(
X\right)  _{+}$. Then
\[
\left\langle \zeta\left(  \cdot\right)  ,\mu\right\rangle =\sum_{s\in
S}m\left(  s\right)  \left(  \zeta,s\right)  +\left(  \zeta,\eta\right)
=\sum_{s\in S}m\left(  s\right)  \left(  \zeta,s_{0}\right)  +\sum_{s\in
S}m\left(  s\right)  \left(  \zeta,e\right)  +\left(  \zeta,\eta\right)
=\left\langle \zeta\left(  \cdot\right)  ,\overline{e}\right\rangle
\]
for all $\zeta\in H$. In particular, $\mu\left(  X\right)  =\left\langle
e\left(  \cdot\right)  ,\mu\right\rangle =\left(  e,e\right)  =1$. By
Definition \ref{defKad1}, $\mu$ is a unital measure on $X$. Finally,
$\mu\left(  s\right)  =m\left(  s\right)  +\nu\left(  s\right)  \geq m\left(
s\right)  $, $s\in S$ (see \cite[Ch. 5, 3.5, Corollary 1]{BourInt}).
\end{proof}

Thus the presence of $\mu$-mass points in $X$ is related to a mass function.
Notice that if $m=0$ the assertion of Proposition \ref{lemConcM1} follows too
with any unital measure $\mu$ on $X$.

\end{document}